\documentclass[10pt]{article}

\usepackage{etex}
\usepackage[margin={1.2in}]{geometry}
\usepackage[titletoc]{appendix}

\usepackage{amsmath,blkarray,booktabs,bigstrut}

\usepackage{enumerate}

\usepackage{tikz,eso-pic}
\usepackage{tikz-3dplot}

\usepackage{tikz}
\usetikzlibrary{matrix}

\usepackage{eucal}
\usepackage{mathrsfs}
\usepackage{stmaryrd}

\usepackage{hyperref} 

\usepackage{rotating}

\usepackage{longtable}

\usepackage[sc]{mathpazo}
\usepackage{courier}

\usepackage[utf8]{inputenc}
\usepackage[T1]{fontenc}

\usepackage[english]{babel}
\usepackage{blindtext}

\usepackage{amsmath}

\usepackage{microtype}

\usepackage{amsmath}
\usepackage{amssymb}
\usepackage{amsthm}
\usepackage{color}
\usepackage{latexsym,extarrows}

\usepackage[all]{xy}
\usepackage{graphicx}
\usepackage{subcaption}

\usepackage{shuffle}

\usepackage[stable,multiple]{footmisc}

\RequirePackage[font=small,format=plain,labelfont=bf,textfont=it]{caption}
\makeatletter
\newsavebox{\@brx}
\newcommand{\llangle}[1][]{\savebox{\@brx}{\(\m@th{#1\langle}\)}%
  \mathopen{\copy\@brx\kern-0.5\wd\@brx\usebox{\@brx}}}
\newcommand{\rrangle}[1][]{\savebox{\@brx}{\(\m@th{#1\rangle}\)}%
  \mathclose{\copy\@brx\kern-0.5\wd\@brx\usebox{\@brx}}}
\makeatother

\def\e#1\e{\begin{equation}#1\end{equation}}
\def\ea#1\ea{\begin{align}#1\end{align}}

\theoremstyle{plain}
\newtheorem{thm}{Theorem}[section]
\newtheorem{lem}[thm]{Lemma}
\newtheorem{prop}[thm]{Proposition}
\newtheorem{cor}[thm]{Corollary}
\theoremstyle{definition}
\newtheorem{dfn}[thm]{Definition}
\newtheorem{ex}[thm]{Example}
\newtheorem{rem}[thm]{Remark}
\newtheorem{convention}[thm]{Convention}

\newcommand{\op}{\operatorname}
\newcommand{\C}{\mathbb{C}}
\newcommand{\N}{\mathbb{N}}

\newcommand{\Q}{\mathbb{Q}}
\newcommand{\Z}{\mathbb{Z}}

\newcommand{\im}{\op{im}}

\newcommand{\OO}{{\mathcal O}}

\DeclareMathOperator{\Res}{Res}

\def\XXint#1#2#3{{\setbox0=\hbox{$#1{#2#3}{\int}$}
\vcenter{\hbox{$#2#3$}}\kern-.5\wd0}}

\numberwithin{equation}{section}

\makeatletter
\newcommand{\subjclass}[2][2010]{%
  \let\@oldtitle\@title%
  \gdef\@title{\@oldtitle\footnotetext{#1 \emph{Mathematics Subject Classification.} #2}}%
}
\newcommand{\keywords}[1]{%
  \let\@@oldtitle\@title%
  \gdef\@title{\@@oldtitle\footnotetext{\emph{Key words and phrases.} #1.}}%
}
\makeatother

\makeatletter
\let\orig@afterheading\@afterheading
\def\@afterheading{%
   \@afterindenttrue
  \orig@afterheading}
\makeatother

\newcommand{\cl}{\mathcal{L}}
\newcommand{\cm}{\mathcal{M}}

\newcommand{\cR}{\mathcal{R}}
\newcommand{\cu}{\mathcal{U}}

\newcommand{\fD}{\mathfrak{D}}
\newcommand{\fd}{\mathfrak{d}}

\newcommand{\fS}{\mathfrak{S}}
\newcommand{\fs}{\mathfrak{s}}
\newcommand{\fW}{\mathfrak{W}}

\newcommand{\cyc}{\mathrm{cyc}}
\newcommand{\dcyc}{\mathrm{D}_{\cyc}}
\newcommand{\End}{\op{End}}
\newcommand{\even}{\mathrm{even}}
\newcommand{\Fay}{\op{Fay}}

\newcommand{\Hilb}{\op{Hilb}}
\newcommand{\id}{\op{id}}
\newcommand{\sgn}{\op{sgn}}

\newcommand{\sA}{\mathsf{A}}
\newcommand{\se}{\mathsf{e}}

\begin{document}
	\title{\bf On the linearized Fay relations satisfied by elliptic multiple zeta values
	}
	\author{Jin Cao, Yizhou Li, and Jie Zhou}
	\date{}
	\maketitle	
	\begin{abstract}
		We study the linearized Fay relations satisfied by the $A$-cycle elliptic multiple zeta values.
		We prove that under the Chevalley decomposition and base change, the linearized Fay operator
		is identified with the random-to-top operator on the coinvariant regular representation. 
		We then prove the 
		freeness of the kernel using the spectral decomposition of the random-to-top operator, and compute 
		its Hilbert series by relating the kernel to the  
		graded derangement representation and constructing its resolution. 		
	\end{abstract}
	\setcounter{tocdepth}{1} \tableofcontents

	\section*{Introduction}
\addcontentsline{toc}{section}{Introduction}

Fay's trisecant identity for the Kronecker theta function
is a key identity in the proof of flatness of the universal
KZB connection \cite{Calaque:2009}.
The corresponding iterated integrals supply a collection of 
identities satisfied by the elliptic multi-zeta values (eMZVs) \cite{Levin:2007, Brown:2011, Enriquez:2014, Brodel:2015, Brodel:2016, Enriquez:2016, Brown:2017, Lochak:2021, Schneps:2023}, 
which provides an important tool to study relations among multi-zeta values after taking the nodal curve limit.

The focus of the present work is the kernel space of linearized Fay relations. In a future work, we wish to pursue the ultimate and more ambitious goal, that is, to advance the study of relations among elliptic multi-zeta values and multi-zeta values by combining our results with other relations such as double shuffle relations.\\
 
We start with the observation that the linearized Fay operator can be formulated using the group algebra $\mathbb{C}[\mathfrak S_n]$ (see Appendix \ref{secFayrelationappendix}), where $\mathfrak S_n$ is the symmetric group of degree $n$. This provides a  key point for our study of the corresponding graded spaces of polynomial solutions.

Let $n\geq 2$ and $R=\mathbb{C}[x_1,\ldots,x_n]$, with $\mathfrak S_n$ acting by
permutation of the variables. Set
\begin{equation}
 h=\prod_{i=1}^{n-1}(x_i-x_{i+1})\,,
 \qquad
 \mathfrak{s}_n=1+\sum_{k=2}^n(1\,2\,\cdots\,k)
 \in\mathbb{C}[\mathfrak S_n]\,.
\end{equation}
The generating series of length-$(n-1)$ $A$-cycle eMZVs
is annihilated by the linearized Fay operator $ \mathfrak{s}_n$, see Appendix \ref{secFayrelationappendix}. The corresponding Fay space consists of the polynomials $f\in R$ such that $\mathfrak{s}_n(h^{-1}f)=0$. Our first result describes its structure over the invariant ring $R^{\mathfrak S_n}$.

\begin{thm}[Theorem~\ref{thmfreenessofkernel}]\label{thm:intro-freeness}
The Fay space 
\[
 \ker\bigl(\mathfrak{s}_n\circ h^{-1}|_R\bigr)
 =\{f\in R:\mathfrak{s}_n(h^{-1}f)=0\}
\]
is a finitely generated free $R^{\mathfrak S_n}$-module.
\end{thm}

Theorem~\ref{thmfreenessofkernel} in fact establishes a more general freeness
statement for the eigenspaces of $\mathfrak{s}_n$ on any free
$\mathfrak{s}_n$-stable $R^{\mathfrak S_n}$-lattice, together with their compatibility
with reduction modulo the ideal $R^{\mathfrak S_n}_+$ of positive-degree invariants.
The statement above follows
by applying it to the stable lattice $h^{-1}R$.
The crucial point is that the spectral idempotents of the random-to-top
operator make these eigenspaces direct summands. The Quillen--Suslin theorem then gives their freeness.

We next determine the Hilbert series of the Fay space, and of its
intersection with the space cut out by the parity relation which concretely reads \begin{equation} \label{eqnparity}
	(h^{-1}f)(-t_{N},\cdots, -t_{1})=(-1)^{N}	(h^{-1}f)(t_{1},\cdots, t_{N})\,,\quad N:=n-1\,,
\end{equation}
 where $t_i=x_i-x_{i+1},i=1,\dots,n-1.$
 Both of these relations follow from the symmetry of the KZB connection, see Appendix \ref{sec:fay-identity}. A resolution of the Fay kernel relates this calculation to the graded derangement representation. Incorporating the reversal involution into the resolution gives the corresponding parity refinement. These results
also hold on the reflection representation, whose polynomial ring is
$S=\mathbb{C}[t_1,\ldots,t_{n-1}]\subseteq R$, where $t_i = x_i- x_{i+1}$ for $1 \leq i \leq n-1$.

To state the formulas, let $\mathfrak{D}_n$ be the set of derangements
in $\mathfrak S_n$, and write
\begin{equation}
 d_n(q)=\sum_{\sigma\in\mathfrak{D}_n}q^{\mathrm{maj}(\sigma)},
 \qquad
 \bar d_n(q)=\sum_{\sigma\in\mathfrak{D}_n}
       \mathrm{sgn}(\sigma)q^{\mathrm{maj}(\sigma)}\,,
 \qquad
 (q;q)_n=\prod_{i=1}^n(1-q^i)\,,
\end{equation}
where $\mathrm{maj}(\sigma)$ is the sum of the descent positions of
$\sigma$. Let $\widetilde{\omega}_{0}\in \mathfrak S_n$ be the longest permutation, acting on
$S$ by $\widetilde{\omega}_0(t_i)=-t_{n-i}$. For $\mu\in\{\pm1\}$, we employ
the notation
\begin{equation}
 \ker_{\mu}(\mathfrak{s}_n h^{-1})|_S
 =\ker(\mathfrak{s}_n h^{-1})|_S\cap\ker(\widetilde{\omega}_{0}-\mu)|_S\,.
\end{equation}
Since $\widetilde{\omega}_{0}(h)=(-1)^{n-1}h$, the parity relation on $h^{-1}f$ is
equivalent to $\widetilde{\omega}_{0}(f)=f$. Thus the $\mu=1$ space gives precisely the
polynomial solution space satisfying both the Fay and parity relations.

\begin{thm}[Corollary~\ref{corformulaforHilbertseriesdeltarestriction}]
\label{thm:intro-hilbert}
With the ordinary total-degree grading on $S$, one has
\begin{align*}
 \mathrm{Hilb}\bigl(\ker(\mathfrak{s}_n h^{-1})|_S;q\bigr)
 &=\frac{q^{-1}(1-q)d_n(q)}{(q;q)_n}\,,\\
 \mathrm{Hilb}\bigl(\ker_{\mu}(\mathfrak{s}_n h^{-1})|_S;q\bigr)
 &=\frac{q^{-1}(1-q)}{2(q;q)_n}
   \left(d_n(q)+(-1)^{n-1}\mu\bar d_n(q)\right)\,.
\end{align*}
In particular, the second formula with $\mu=1$ gives the Hilbert series
of the intersection of the Fay and parity solution spaces.
\end{thm}

Finally, we impose the linearized shuffle relation as well. Its
interaction with the Fay relation requires further analysis, since the
symmetric group actions describing the two relations are different:
$\mathfrak S_n$ acts through the reflection representation in Fay, whereas
$\mathfrak{S}_{n-1}$ permutes the simple root coordinates in shuffle. We carry out
this calculation explicitly for $n=4$.

\begin{thm}[Lemma~\ref{lemHilbertseriesFayparityshufflen=4}]
\label{thm:intro-n4}
For $n=4$, let $K_{4,\mathrm{even}}$ be the space of polynomials
$f\in S$ satisfying $\mathfrak{s}_4(h^{-1}f)=0$ and $\widetilde{\omega}_0(f)=f$,
together with the linearized shuffle relations
\[
 f(t_1,t_2,t_3)+f(t_2,t_1,t_{3})+f(t_2,t_3,t_1)=0\,,\quad 
  f(t_1,t_2,t_3)+f(t_1,t_3,t_2)+f(t_3,t_1,t_2)=0\,.
\]
Then the common solution space of the linearized Fay, parity, and
linearized shuffle relations has Hilbert series
\[
 \mathrm{Hilb}(K_{4,\mathrm{even}};q)
 =\frac{2q^2+q^4}{(1-q^2)(1-q^4)(1-q^6)}\,,
\]
where the grading is the ordinary total degree in $t_1,t_2,t_3$.
\end{thm}

The parity and shuffle relations force this common solution space to
be concentrated in even degrees. The displayed series determines its
dimension in every degree.

	\subsection*{Relation to other works}
Linearized Fay relations are studied from various perspectives in the literature, e.g.,
 \cite{Brodel:2015, Brodel:2016, Brown:2017, Lochak:2021, Schneps:2023}.
 The main difference between the present work and these works lies in the 
group algebra model we employ. This allows us to fully determine 
the Hilbert space of the solution space, by combining representation-theoretic and module-theoretic structures.

\subsection*{Organization of the work}

Section \ref{secpreliminaries} reviews some basic facts about the coinvariant algebra, as well as the random-to-top shuffle operator and its spectral decomposition properties.

In Section \ref{secfreeness}, we 
first relate the linearized Fay operator via  Chevalley decomposition and base change to the random-to-top operator $\mathfrak{s}$ on the coinvariant regular representation. 
We then prove the 
freeness of  $\ker (\mathfrak{s}_n\circ h^{-1}|_{R})$  based on the spectral decomposition of the random-to-top operator.

In Section \ref{secHilbertseries}, we compute the Hilbert series of $\ker (\mathfrak{s}_n\circ h^{-1}|_{R})$, by establishing its resolution via free $R^{\mathfrak S_n}$-modules whose technical construction is 
relegated to Appendix 	\ref{secresolutionofkernel}.

Section \ref{secsymmetryofFay} studies the symmetry of the linearized Fay operator, and the  Hilbert series of the joint kernel of the linearized Fay and parity operators (whose derivations are provided 
in  Appendix \ref{sec:fay-identity}).

Section \ref{secrestrictiontoreflectionrepresentation} generalizes the results in Sections \ref{secfreeness}--\ref{secsymmetryofFay} to the smaller polynomial ring $S\subseteq R$, to whose completion the generating series of $A$-cycle eMZVs belong after multiplied by $h$.

Section \ref{seccombininglinearizedshuffle} concludes with 
 some examples and preliminary discussions on the joint kernel of linearized Fay, parity, and linearized shuffle.
 
	\subsection*{Acknowledgments}

 This work was supported by the National Key Research and Development	Program of China (No. 2022YFA1007100). The work of J. Cao was also supported by the following grants: the University of Science and Technology Beijing Foundation (Grant No. 00007886) and the Fundamental Research Funds for the Central Universities, FRF-BRA-26-007 (Grant No. 06108368). The work of Y. Li was also supported by the Qilin Competition of Qiuzhen College.

 	\subsection*{AI disclosure}
    
The main mathematical ideas and the initial draft of this paper were
developed by the authors before the rise of AI in mathematics. AI tools were used to
assist working out the example for the $n=4$ case in Section \ref{secn=4example},
reviewing technical
details for consistency and accuracy, and  proofreading earlier versions of this paper. The authors take full responsibility for the content and correctness of this paper.

	\section*{Notation and conventions}\label{sec: notations}
	
	\begin{itemize}
		\item 
	
	Let $S$ be a set.
We identify a length-$|S|$ injective word (that is, a word without repetitions) in the alphabet $S$ with an element in the symmetric group $\mathfrak{S}_{S}$ written in the one-line notation.
	\item 

For an element $\sigma$ in the symmetric group $\mathfrak{S}_{n}$, its standard cycle decomposition takes the form $\sigma=\sigma_{1}\cdots\sigma_{\ell}$, where  the minimal element in $\sigma_{k}$ appears
	leftmost and these elements increase  as $k$ increases.
	For the cycle $\sigma_{k}$, denote by $\mathrm{supp}(\sigma_{k})$ its underlying set. 
We use the same notation to denote the corresponding sequence or  length-$|\sigma_{k}|$ injective word 
on the alphabet $\mathrm{supp}(\sigma_{k})$.
\item Unless stated otherwise, an action of $\mathfrak{S}_{n}$ means a \emph{left} action. A left action is equivalent to a right action via  inversion.
\end{itemize}

	\section{Preliminaries}
	\label{secpreliminaries}
	

We collect some basic facts about the coinvariant algebra, as well as the random-to-top shuffle operator and its spectral properties.

	\subsection{Coinvariant algebra as a graded regular representation}
	Let $\mathfrak S_n$ act on $R=\mathbb{C}[x_{1},\cdots,x_{n}]$ by permuting variables
	\[
	\sigma x_{i}=x_{\sigma(i)}\,,\quad i=1,2,\cdots,n\,, \quad \sigma\in \mathfrak S_n\,.
	\]
By the fundamental theorem of symmetric polynomials, one has
	\[
	R^{\mathfrak S_n}=\mathbb C[\mathsf{e}_1,\ldots, \mathsf{e}_n]\,,\quad 
	\]
	where $\mathsf{e}_{i},i=1,2,\cdots,n$ are the elementary symmetric functions.
	Set 
	\[
	\mathfrak{m}=R^{\mathfrak S_n}_{+}=(\mathsf{e}_{1},\cdots, \mathsf{e}_{n})\subseteq	 R^{\mathfrak S_n}\,,\quad 
	K=\operatorname{Frac}(R^{\mathfrak S_n})\,,
	\qquad
	R_{K}=R\otimes_{R^{\mathfrak S_n}}K\,,\quad 
	L=\operatorname{Frac}(R)\,.
	\]

By the Chevalley--Shephard--Todd theorem and the homogeneous
freeness result \cite[Theorems~4.1 and~3.10]{S:1979},
$R$ is a free $R^{\mathfrak S_n}$-module of rank $n!$.
Furthermore, the coinvariant algebra $C:=R/\mathfrak m R$
is isomorphic \cite[Corollary~4.10]{S:1979} to the regular representation
$\mathbb C[\mathfrak S_n]$
\begin{equation}\label{eqncoinvariantalgebraasregularpresentation}
		C\cong \mathbb{C}[\mathfrak S_n]\,.
	\end{equation}
    
By the graded Nakayama lemma, a homogeneous basis of $C$ can be lifted to a homogeneous $R^{\mathfrak S_n}$-basis of 
$R$, giving an isomorphism $R\cong R^{\mathfrak S_n}\otimes _{\mathbb{C}}C$ as graded $R^{\mathfrak S_n}$-modules. 			
Since $\mathbb{C}[\mathfrak S_n]$ is semisimple, one can choose a graded $\mathfrak S_n$-equivariant section for $R\rightarrow C$ and thus regard $C$ as a subspace of $R$, such that one has Chevalley's isomorphism of graded $R^{\mathfrak S_n}$- and $\mathfrak S_n$-modules
\begin{equation}\label{eqnharmonicdecomposition}
	R\cong R^{\mathfrak S_n}\otimes_{\mathbb{C}}C\,.
\end{equation}
Throughout this work, we fix once and for all such an isomorphism.
For example, one can do this using the space of harmonic polynomials that 
provides a $\mathfrak S_n$-module complement of $\mathfrak{m}R$ inside $R$.\\

The Wedderburn decomposition gives the $\mathbb{C}[\mathfrak S_n]$-bimodule decomposition
\begin{equation}\label{eqnWedderburndecomposition}
\mathbb{C}[\mathfrak S_n]\cong \bigoplus_{\lambda\vdash n} V_{\lambda}\otimes V_{\lambda}^{*}\,,
\end{equation}
where $V_{\lambda}$ is the irreducible representation of $\mathfrak{S}_{n}$ determined by the partition $\lambda\vdash n$.
The left regular action corresponds to the action on  $V_{\lambda}$, while the right regular action corresponds to the action on $V_{\lambda}^{*}$.

The Lusztig--Stanley theorem \cite{S:1979} endows \(\mathbb{C}[\mathfrak{S}_{n}]\) with a grading and promotes the isomorphism \eqref{eqncoinvariantalgebraasregularpresentation} to an isomorphism of graded regular representations. For this graded coinvariant regular representation, one has
\begin{equation}
\label{eqnLusztig-Stanleydecomposition}
C\cong \bigoplus_{\lambda\vdash n} V_{\lambda}\otimes M_{\lambda}\,,
\end{equation}
The graded multiplicity  space $ M_{\lambda}$ has Hilbert series \cite[Proposition~4.11]{S:1979}
\begin{equation}\label{eqnHilbertseriesinLusztig-Stanleydecomposition}
\mathrm{Hilb}(M_{\lambda};q)=\sum_{T\in \mathrm{SYT}(\lambda)}q^{\mathrm{maj}(T)}:=f_{\lambda}(q)\,,
\end{equation}
where $\mathrm{SYT}(\lambda)$ stands for standard Young tableaux associated to the Young diagram corresponding to $\lambda$, and $\mathrm{maj}$ is the major index.
Equivalently, the graded Frobenius character of $C$ is given by 
\begin{equation}\label{eqnLusztig-StanleygradedFrobenius}
\mathrm{gr}\mathrm{ch}(C, q)=\sum_{\lambda\vdash n} f_{\lambda}(q)s_{\lambda}\,,
\end{equation}
where $s_{\lambda}=\mathrm{ch}(V_{\lambda})$ is the Schur function.
A higher Specht basis $F_P^Q$ of the graded regular representation  is indexed by pairs $(P,Q)$ of
standard Young tableaux of the same shape
\cite{ATY:1997}, with 
$
\deg F_{P}^{Q}$ given by the so-called cocharge of $Q$. The first  tableau $P$ records the irreducible representation, while the second one $Q$ records the graded multiplicity.

\subsection{Spectral decomposition for the random-to-top shuffle operator}

We next review some properties of the random-to-top shuffle operator, which plays a central role in our study of the linearized Fay operator.

	\begin{dfn}
Introduce the following notation for elements in $\mathfrak S_n$
	\begin{equation}\label{eqndfnofsigi}
	s_{i}=(i,i+1)\,,\quad 
	g_{i}=s_{1}s_{2}\cdots s_{i}=(1,2,\cdots, i,i+1)\,,\quad 1\leq i\leq n-1\,,
	\end{equation}
	with the convention that $g_{0}=1$.
	Define the element
	\begin{equation}\label{eqndfnofs}
	\mathfrak{s}_{n}:=\sum_{k=0}^{n-1}g_{k}=\sum_{\rho\in 1\shuffle 23\cdots n}\rho\in \mathbb{Z}[\mathfrak S_n]\,.
	\end{equation}
	\end{dfn}

Throughout this work, we often use the same notation $\mathfrak{s}$ to denote $\mathfrak{s}_{n}$,
when no confusion should arise.
			\begin{dfn}	\label{def: L_a, R_a, s_M}	
					For any $a\in \mathbb{Z}[\mathfrak S_n]$,
			denote by $L_a$/$R_a$ the left/right multiplication operator by $a$. 		
		\end{dfn}

The inversion $\iota: \mathfrak S_n\rightarrow \mathfrak S_n$ induces an anti-automorphism on $\mathbb{Z}[\mathfrak S_n]$,
and we have
\begin{eqnarray}\label{eqnconjugationofs}
R_{\iota(\fs)}=\iota\circ L_{\mathfrak{s}}\circ \iota=
\sum_{k=0}^{n-1}R_{g_{k}^{-1}}: 
\mathbb{Z}[\mathfrak S_n]&\rightarrow& \mathbb{Z}[\mathfrak S_n]\,,\\
  \tau=\tau_{1}\tau_{2}\cdots \tau_{n}&\mapsto & \sum_{k=1}^{n}\tau_{k}\tau_{1}\cdots \tau_{k-1}\tau_{k+1}\cdots \tau_{n}\,.\nonumber
\end{eqnarray}
This action has the same spectral properties as $L_{\mathfrak{s}}\in \mathrm{End}(\mathbb{Z}[\mathfrak S_n])$.

\begin{dfn}
We call $\fs$ the \emph{random-to-top shuffle} operator. 
\end{dfn}

\begin{dfn}
Let $\mathfrak{D}_{n}$ be the set of 
derangements in $\mathfrak{S}_{n}$, namely those without fixed points, and $d_{n}=|\mathfrak{D}_{n}|$.  Concretely,
\begin{equation}
d_{n}=n!\sum_{k=0}^{n} {(-1)^{k}\over k!}\,.
\end{equation}
\end{dfn}
\begin{dfn}
	Define the square free polynomial\footnote{The factor $t-n+1$ is in fact not needed since $n-1$ is not an eigenvalue of $\mathfrak{s}$ by Theorem \ref{thm: p(s)=0}. We have however chosen to keep it for simplicity of presentation.}
\begin{equation}
p(t)=t(t-1)\cdots (t-n+1)(t-n)\in \mathbb{Z}[t]\,.
\end{equation}
\end{dfn}

\begin{thm}\cite[Theorem 2.9 and 4.2]{BCR:2022}\label{thm: p(s)=0}
Let the notation be as above.
\begin{enumerate}[(i).]
	\item One has 	\begin{equation}\label{eqnsquarefreeannihilatorofs}
		p(\mathfrak{s})=0\in \mathbb{Z}[\mathfrak S_n]\,.
	\end{equation}
In particular, the operator $L_{\mathfrak{s}}\otimes \mathbb{Q}\in \mathrm{End}(\mathbb{Q}[\mathfrak S_n])$ is diagonalizable.
\item 
The eigenvalues of $L_{\mathfrak{s}}\in \mathrm{End}(\mathbb{Q}[\mathfrak S_n])$
are $0,1,2,\cdots, n-2, n$. The multiplicity $m_{j}$ of $j$
is the cardinality of the set of permutations in $\mathfrak S_n$ with exactly $j$ fixed points. That is, $m_{j}={n\choose j}d_{n-j}$. 
\end{enumerate}
\end{thm}

	\begin{rem}
	A proof sketch  of
	Theorem \ref{thm: p(s)=0} is as follows.
	Denote the $k$-shuffle operator by $X_{k}=\sum_{\rho\in 1\shuffle 2\shuffle \cdots  \shuffle k \shuffle (k+1)(k+2)\cdots n}\rho$, then  one has $X_{0}=1, X_{1}=\mathfrak{s}, X_{n+1}=0$.
	The recursive relation
	$X_{k+1}=(X_{1}-k)X_{k}$ then gives
	$p(\mathfrak{s})=X_{n+1}=0$.
	
	Now extend scalars to the field $\mathbb{Q}$.  Taking the trace of the $k$-shuffle element $X_{k}, 0\leq k\leq n$ using its summation formula above gives 
	\[
	\mathrm{Tr}(L_{X_{k}})=\dim \mathbb{Q}[\mathfrak S_n]
=n!\,.	\]
On the other hand, using the recursion, one has $X_{k}=(\mathfrak{s})_{k}:=\mathfrak{s}(\mathfrak{s}-1)\cdots ( \mathfrak{s}-k+1)$. The diagonalizability of $L_{\mathfrak{s}}$, implied by the square-freeness of $p$, then gives 
\[
\mathrm{Tr}(L_{X_{k}})=\sum_{j=0}^{n} m_{j} (j)_{k}\,.
\]
Combining, one has $\sum_{j=0}^{n} m_{j} (j)_{k}=n!$.
This gives a system satisfied by $m_{j},0\leq j\leq n$. Counting pairs consisting of a permutation  with an ordered $k$-tuple of its fixed points implies that $m_{j}={n\choose j}d_{n-j},0\leq j\leq n$ gives
a solution.
 Using the fact that the matrix $((j)_{k})_{j,k}$ is triangular with nonzero diagonal, one sees that this is the unique solution  to
the above system. 

	\end{rem}

\begin{dfn}
	Define the $j$-eigenvalue Lagrange polynomial and the corresponding operator in $\mathrm{End}(\mathbb{Q}[\mathfrak S_n])$
	\begin{equation}\label{eqnzeroeigenspaceprojector}
		p_j(t):=\prod_{0\leq	 k\leq n: k\neq j}{t-k\over j-k}\,,\quad 
		\pi_{j}:=p_j(L_{\mathfrak{s}})\in \mathrm{End}(\mathbb{Q}[\mathfrak S_n])\,,\quad 0\leq j\leq n\,.
		\end{equation}
\end{dfn}		
		\begin{cor}\label{corzeroeigenspaceprojector}
		Let the notation be as above.
		\begin{enumerate}[(i).]
		\item 
One has 
\[
	\pi_{i}	\pi_{j}=\delta_{ij}\pi_{j}\,,\quad \sum_{j=0}^{n}\pi_{j}=1\,.
\]
In particular,  $\mathbb{Q}[\mathfrak S_n]=\oplus_{j=0}^{n} \im \pi_{j}$.
\item One has $\ker (L_{\mathfrak{s}}-j)=\im \pi_{j}$ and $\im (L_{\mathfrak{s}}-j)=\im (1-\pi_{j})$.
\end{enumerate}
\end{cor}
\begin{proof}
\begin{enumerate}[(i).]
	\item
		From \eqref{eqnsquarefreeannihilatorofs}, one sees that polynomial identities modulo $p$ imply operator identities.  The desired claim then follows from the construction of the polynomials $p_{j}$ in  \eqref{eqnzeroeigenspaceprojector}.
		
		\item From \eqref{eqnzeroeigenspaceprojector}, one can check  that $ p(t)| (t-j) p_j(t)$ and thus $(L_{\mathfrak{s}}-j)\pi_{j}=0$. Conversely, suppose $v\in \ker(L_{\mathfrak{s}}-j)$. Then $\pi_{j}(v)=p_{j}(\mathfrak{s})v=p_{j}(j)v=v$. This implies $ \ker(L_{\mathfrak{s}}-j)\subseteq  \im \pi_{j}$.
		
Similarly,  a direct check shows that $(t-j)|(1-p_{j}(t))$, and thus $\im (1-\pi_{j})\subseteq \im (L_{\mathfrak{s}}-j)$. Conversely, from $\pi_{j} (L_{\mathfrak{s}}-j)= (L_{\mathfrak{s}}-j)\pi_{j}=0$, one has $\mathfrak{s}-j=(1-\pi_{j})(L_{\mathfrak{s}}-j)$ and thus $\im (L_{\mathfrak{s}}-j)\subseteq \im (1-\pi_{j})$.
\end{enumerate}
\end{proof}

	\subsection{Eigenspaces of the random-to-top shuffle operator}
	\label{seceigenspaceofshuffle}

The eigenspaces of the random-to-top shuffle operator can be computed very explicitly, as we shall explain below.
	
\begin{dfn}
For $j\in \{0,1,2,\cdots, n-2,n\}$, denote the $j$-eigenspace of $\mathfrak{s}_n\in \op{End}(\C[\fS_n])  $ by
\begin{equation}
E_{n,j}=\ker (\mathfrak{s}_n-j)\,.
\end{equation}
Hereafter by abuse of notation, we denote $L_{\fs_n}$ by $\fs_n$.
\end{dfn}
The eigenspaces $E_{n,j}$ for $j\neq 0$ can be constructed from those $E_{m,0}, m\leq n-1$, see
 \cite[Definition 4.3, Proposition 4.5, Lemma 4.8]{BCR:2022}.
We thus only focus on $E_{n,0}$.

To match the notation in the literature, we consider constructions for the operator $R_{\iota(\fs)}=\iota\circ L_{\mathfrak{s}}\circ \iota$, which yield those for $L_{\mathfrak{s}}$ after the inversion map $\iota$ by \eqref{eqnconjugationofs}.

\subsubsection{Basis of the kernel}

We now construct an explicit basis of this space using results from free Lie algebras.
It is motivated by (and is in fact a reformulation of) part of the results in \cite[Section 4-5]{RT:2011}.
This construction will be useful later in studying symmetry of the Fay operator in Section \ref{secsymmetryofFay}. The result also seems to be of independent interest, for example, in the study of homology of complex of injective words.

Throughout this part, we usually make the following identifications without explicit mention.

\begin{convention}[cf. Definition \ref{dfnPhiidentificationmap}]\label{conventioninjectivewordidentitication}
Let $V=\oplus_{i=1}^{n}\mathbb{C}x_{i}$ be the vector space with basis $x_{i}$. 
Let $I=\{i_{1},\cdots, i_{m}\}\subseteq [n]$ be a nonempty subset. We make the following identifications
\begin{eqnarray}\label{eqninjectivewordidentitication}
&&\text{length-m injective word on the alphabet}~I\nonumber\\
&\longleftrightarrow& \tau=\tau_{i_{1}}\tau_{i_{2}}\cdots \tau_{i_{m}}\in \mathfrak{S}_{I}~\text{written in one-line notation}\nonumber\\
 &\longleftrightarrow& x_{\tau_{i_{1}}}x_{\tau_{i_{2}}}\cdots x_{\tau_{i_{m}}} \in  T^{\otimes m}V\,.
\end{eqnarray}
\end{convention}

\subsubsection*{Motivation from free Lie algebras}
Let $\mathrm{Lie}(V)$ be the free Lie algebra generated by a vector space $V$ and $\mathcal{U}(\mathrm{Lie}(V))$ be its universal enveloping algebra. By the Birkhoff-Poincar\'e-Witt Theorem, one has an isomorphism of filtered vector spaces $\mathrm{PBW}: \mathcal{U}(\mathrm{Lie}(V))\xrightarrow{\cong} \mathrm{Sym}(\mathrm{Lie}(V))$ whose inverse is given by averaging.
For $\ell\geq 0$, let $\mathrm{pr}_{\ell}$ be the projection from $\mathrm{Sym}(\mathrm{Lie}(V))$ to $\mathrm{Sym}^{\ell}(\mathrm{Lie}(V))$.
By the universal property, one has an isomorphism of free associative algebras 
\begin{equation}\label{eqnPBW}
\mathfrak{U}: T^{\otimes}V\xrightarrow{\cong}  \mathcal{U}(\mathrm{Lie}(V))\,.
\end{equation}

We now consider the multi-linear part $(T^{\otimes n}V)_{[n]}$ of $T^{\otimes n}V$, equipped with the basis $x_{\sigma}:=\prod_{i=1}^{n}x_{\sigma(i)}, \sigma\in \mathfrak{S}_{n}$. 
Under the identification in Convention \ref{conventioninjectivewordidentitication}, one has the  $\mathfrak{S}_{n}$-representation isomorphism
\begin{equation}\label{eqninjectivepart}
\mathfrak{V}: \mathbb{C}[\mathfrak{S}_{n}]\xrightarrow{\cong} (T^{\otimes n}V)_{[n]}\,.
\end{equation}
Explicit bases of these two spaces can be constructed
via $\mathfrak{U}$ and $\mathrm{PBW}$ as follows.

\begin{dfn}
For a subset $I\subseteq [n], |I|=m$ and a cyclic permutation $\tau=(\tau_{i_{1}}\tau_{i_{2}}\cdots \tau_{i_{m}})\in \mathfrak{S}_{I}$ written in the standard cycle form or an injective word $\tau_{i_{1}}\tau_{i_{2}}\cdots \tau_{i_{m}}$, 
introduce the left nested bracket 
\begin{equation}\label{eqndfnDord}
\mathrm{D}_{\mathrm{ord}}\tau:=[[[\tau_{i_{1}},\tau_{i_{2}}],\tau_{i_{3}}],\cdots, \tau_{i_{m}}]\,.
\end{equation}
\end{dfn}
Expanding out the nested Lie bracket above, $\mathrm{D}_{\mathrm{ord}}\tau$ becomes a linear combination of length-$m$ injective words on the alphabet $I$, and thus 
an element in the group algebra $\mathbb{C}[ \mathfrak{S}_{I}]$ and a corresponding degree-$m$ noncommutative polynomial in the $x_{i}$ variables, via the identification in Convention \ref{conventioninjectivewordidentitication}.
It is a standard fact \cite[\S 5.6.2]{Reutenauer:93}
that the elements $\mathrm{D}_{\mathrm{ord}}\tau$, as $\tau$ ranges over
the $m$-cycles on $I$ written in the standard cycle form, form a basis of the multi-linear part
$\mathrm{Lie}(\oplus_{i\in I}\mathbb{C}x_i)_{[m]}$, which has dimension $(m-1)!$.
\begin{dfn}\label{dfnDcycmap}
Denote by $\mathfrak{S}_{n,\ell}$
the subset of permutations whose standard cycle decompositions consist of $\ell$ blocks, and introduce the operator 
\begin{eqnarray}\label{eqnDcycdefinition}
\mathrm{D}_{\mathrm{cyc}}: \mathbb{C}[\mathfrak{S}_{n,\ell}]&\rightarrow& \mathbb{C}[\mathfrak{S}_{n}]\,,\\
\sigma=\sigma_{1}\sigma_{2}\cdots\sigma_{\ell}&\mapsto &\mathrm{D}_{\mathrm{ord}}\sigma_{1}\cdot \mathrm{D}_{\mathrm{ord}}\sigma_{2}\cdots \mathrm{D}_{\mathrm{ord}} \sigma_{\ell}\,,
\nonumber
\end{eqnarray}
where $\sigma=\sigma_{1}\cdots\sigma_{\ell}$ is in the standard cycle form.
Here the concatenation product $\cdot$ is applied to multiply the words in $\mathrm{D}_{\mathrm{ord}}\sigma_{k},k=1,2,\cdots, \ell$
to a linear combination of length-$n$ injective words on $[n]$, and thus to create an element in $\mathbb{C}[\mathfrak{S}_{n}]$ via the identification in Convention \ref{conventioninjectivewordidentitication}.
\end{dfn}

Combining \eqref{eqnPBW} and \eqref{eqninjectivepart}, we have the isomorphism 
\begin{equation}\label{eqnmultilinearpartofPBW}
\mathrm{pr}_{\ell}\circ 
\mathrm{PBW}\circ \mathfrak{U}\circ \mathfrak{V}\circ
\mathrm{D}_{\mathrm{cyc}}:\mathbb{C}[\mathfrak{S}_{n,\ell}]\cong  \mathrm{Sym}^{\ell}(\mathrm{Lie}(V))_{[n]}\,.
\end{equation}
Taking the direct sum over $\ell$, this extends to an isomorphism
$\mathbb{C}[\mathfrak{S}_{n}]\rightarrow  \mathrm{Sym}(\mathrm{Lie}(V))_{[n]}$.

\subsubsection*{Combinatorics of nested Lie brackets}

The map  $\mathrm{D}_{\mathrm{cyc}}$ in 
Definition \ref{dfnDcycmap}  is in fact defined over $\mathbb{Z}$.
By abuse of notation, we use the same symbol to denote both the $\mathbb{Z}$-version and its extension
\begin{equation}
\mathrm{D}_{\mathrm{cyc}}: \mathbb{Z}[\mathfrak{S}_{n}]=\bigoplus_{\ell}\mathbb{Z}[\mathfrak{S}_{n,\ell}]\rightarrow \mathbb{Z}[\mathfrak{S}_{n}]\,.
\end{equation}

We next give a basis of the kernel of  the operator $R_{\iota(\fs)}=\iota\circ L_{\mathfrak{s}}\circ\iota$ in 
\eqref{eqnconjugationofs}, which would then yield a basis of $\ker L_\mathfrak{s}$ after the inversion map $\iota$.

Before proceeding, some preparation is needed. 
\begin{dfn}
For an injective word $w=w_{1}w_{2}\cdots w_{m}$, denote its transposed word by $w^{t}=w_{m}\cdots w_{2}w_{1}$ and the underlying set by $\mathrm{supp}(w)$.
\end{dfn}

\begin{lem}\label{lemDcycformula}
Let the notation be as above.
\begin{enumerate}[(i).]

\item Let $\sigma=\sigma_{1}\cdots \sigma_{\ell}\in \mathfrak{S}_{n}$ be in the standard cycle form, with the leftmost element of $\sigma_{k}$ denoted by $a_{k}, 1\leq k\leq \ell$.
Then 
\begin{equation}
\mathrm{D}_{\mathrm{cyc}}\sigma=\sum_{u_{k}:\, u_{k}\subseteq \sigma_{k}\setminus\{a_{k}\}}
\prod_{k=1}^{\ell} (-1)^{|u_{k}|} u_{k}^t a_{k}u_{k}^{c}\,,
\end{equation}
where $u_{k}$ is a subword of the word $\sigma_{k}\setminus\{a_{k}\}$
of length $|u_{k}|$, $u_{k}^{t}$ is its transpose, and $u_{k}^{c}$ its complement subword in $\sigma_{k}\setminus\{a_{k}\}$.
The product $\prod_{k=1}^{\ell}$ is the concatenation product ordered increasingly from $1$ to $\ell$.
\item 
The map $\mathrm{D}_{\mathrm{cyc}}: \mathbb{Z}[\mathfrak{S}_{n}]\rightarrow \mathbb{Z}[\mathfrak{S}_{n}] $
is a $\mathbb{Z}$-module isomorphism.

\end{enumerate}
\end{lem}

\begin{proof}
\begin{enumerate}[(i).]
\item 
Suppose $w=w_{1}w_{2}\cdots w_{m}$ is an injective word.
Using the fact that $\mathrm{D}_{\mathrm{ord}}$ is the convolution
product of the antipode (signed reversal) with the degree map
 \cite[Proposition~1.10 and \S~1.6.7]{Reutenauer:93}, we have  
\[
\mathrm{D}_{\mathrm{ord}}w=\sum_{v\subseteq w}(-1)^{|v|}(m-|v|)v^{t}v^{c}\,,
\]
where $v$ is a subword of length $|v|$, $v^{t}$ is the transposed word, and $v^{c}$ is the complementary subword in $w$.
Group  the subwords  into pairs $(u, w_{1}u)$, $u\subseteq w_{2}\cdots w_{m}$.
Denote by $u^{c}$ the complementary subword of  $u$ in $w_{2}\cdots w_{m}$. We obtain 
\begin{eqnarray*}
\mathrm{D}_{\mathrm{ord}}w
&=&\sum_{u\subseteq w_{2}\cdots w_{m}}
\left((-1)^{|u|}(m-|u|)u^{t} w_{1}u^{c}
+
(-1)^{|u|+1}(m-|u|-1)u^{t} w_{1}u^{c}\right)\\
&=&
\sum_{u\subseteq w_{2}\cdots w_{m}}
(-1)^{|u|} u^{t} w_{1}u^{c}\,.
\end{eqnarray*}
The desired claim then follows immediately using the definition \eqref{eqnDcycdefinition}. 
\item 
Consider the following map 
\begin{eqnarray}\label{eqnvarphimap}
\varphi:  \mathbb{Z}[\mathfrak{S}_{n}]&\rightarrow &\mathbb{Z}[\mathfrak{S}_{n}] \,,\\
\sigma=\sigma_{1}\cdots\sigma_{\ell}&\mapsto& \sum_{u_{k}:\, u_{k}= \sigma_{k}\setminus\{a_{k}\}}
\prod_{k=1}^{\ell} (-1)^{|u_{k}|} u_{k}^t a_{k}u_{k}^{c}=(-1)^{n-\ell}\sigma_{1}^{t}\cdot \sigma_{2}^{t}\cdots \sigma_{\ell}^{t}\,,\nonumber
\end{eqnarray}
where again $\sigma=\sigma_{1}\cdots\sigma_{\ell}$ is the standard cycle form.
The map $\varphi$ is a $\mathbb{Z}$-module isomorphism.
We now define an order $\prec$ on the set of length-$n$ injective words, by using the dictionary order with the words read from right to left.
It follows that 
\[ \dcyc(\sigma) = \varphi(\sigma)+ \sum_{\sigma_{1}^{t} \sigma_{2}^{t}\cdots \sigma_{\ell}^{t}\prec  w} c_{\sigma,w}w\,,\quad 
c_{\sigma,w}\in \{0,\pm 1\}\,.\]
This shows that the matrix of $\dcyc \circ \varphi^{-1}$ under the ordered basis of injective words is lower-triangular with diagonal entries $ 1$. This proves the desired claim.
\end{enumerate}
\end{proof}

 For later use, we give the transformation law between the $\mathbb{Z}$-bases $\{\mathrm{D}_{\mathrm{cyc}}\sigma\}_{ \sigma\in \mathfrak{S}_{n}}$ and $\{\rho\}_{ \rho\in \mathfrak{S}_{n}} $, which is essentially obtained by applying the M\"obius inversion based on Lemma \ref{lemDcycformula}.

\begin{dfn}\label{dfnGammarho}
For a permutation $\rho\in  \mathfrak{S}_{n}$ in its one-line notation,
define 
\begin{equation}
\Gamma_{\rho}=\{\sigma=\sigma_{1}\cdots\sigma_{\ell}\in \mathfrak{S}_{n}~|~\rho|_{\mathrm{supp}(\sigma_{k})}=\sigma_{k}^{t}\,,\quad k=1,2,\cdots, \ell\}\,,
\end{equation}
where $\sigma=\sigma_{1}\cdots\sigma_{\ell}$ is the standard cycle form.
Here $\rho|_{\mathrm{supp}(\sigma_{k})}$ means the subword of $\rho$ obtained by restricting the word $\rho$ to the set $\mathrm{supp}(\sigma_{k})$ and $\sigma_{k}^{t}$ is the word obtained by transposing the word $\sigma_{k}$.
\end{dfn}

\begin{lem}\label{lemrhointermsofDcycsigma}
	Let the notation be as above.
	Then one has 
\begin{equation}
	\rho=\sum_{\sigma: \,\sigma\in \Gamma_{\rho}}\mathrm{sgn}(\sigma)\mathrm{D}_{\mathrm{cyc}}(\sigma)\,.
\end{equation}
\end{lem}
\begin{proof}
	Denote the right hand side of the identity by $F(\rho)$ with $F(\emptyset)=1$.
We prove the relation $F(\rho)=\rho$ by induction on $n$. 
The base cases with $n=0,1$ are direct to verify.
Let $a$ be the smallest letter in $\rho$ and write $\rho=uav$.
By definition, for each $\sigma\in \Gamma_{\rho}$, the block of $\sigma$ containing $a$ (which is  the block $\sigma_{1}$ in the standard cycle form of $\sigma$) must be of the form $aw^{t}$, where $w$ is a subword of $u$. Denote by $w^{c}$ the complementary subword of $w$ in $u$.
By Lemma \ref{lemDcycformula} (i),  one has 
\begin{equation}
F(\rho)=\sum_{w\subseteq u}(-1)^{|w|}\mathrm{D}_{\mathrm{ord}}(aw^{t}) F(w^{c}v)\,.
\end{equation}
The induction hypothesis gives $F(w^{c}v)=w^{c}v$.
Note that $\mathrm{sgn}(\sigma)=(-1)^{n-\ell(\sigma)}$, where $\ell(\sigma)$ is the number of cycles in the standard cycle decomposition of $\sigma$.
Therefore, to prove the desired identity it is enough to prove 
\begin{equation}\label{eqnelementaryidentityinvolvingDord}
uav=F(uav)=\sum_{w\subseteq u}(-1)^{|w|}\mathrm{D}_{\mathrm{ord}}(aw^{t})w^{c}v\,.
\end{equation}

We now prove \eqref{eqnelementaryidentityinvolvingDord} by induction on the length $|u|$ of $u$ as follows. The base case $|u|=0$ is trivially true.
When $|u|\geq 1$, we set $u=bu'$. Group the words $w$ into pairs $w', bw'$, where $w'$ is a subword of $u'$.
Then  
\begin{eqnarray*}
&&\sum_{w\subseteq u}(-1)^{|w|}\mathrm{D}_{\mathrm{ord}}(aw^{t})w^{c}v\\
&=&\sum_{w'\subseteq u'}\left((-1)^{|w'|}\mathrm{D}_{\mathrm{ord}}(aw'^{t})b(w')^{c}v
+
(-1)^{|w'|+1}\mathrm{D}_{\mathrm{ord}}(aw'^{t}b)(w')^{c}v
\right)\\
&=&\sum_{w'\subseteq u'}(-1)^{|w'|}
\left(
\mathrm{D}_{\mathrm{ord}}(aw'^{t})b-[\mathrm{D}_{\mathrm{ord}}(aw'^{t}), b]
\right)
(w')^{c}v\\
&=&\sum_{w'\subseteq u'}(-1)^{|w'|}
b
\mathrm{D}_{\mathrm{ord}}(aw'^{t})
(w')^{c}v
\,.
\end{eqnarray*}
By the induction hypothesis, the above gives $bu'av$, and thus $uav$ as desired.
\end{proof}

\begin{ex}
Consider the $n=3$ case.
Lemma \ref{lemDcycformula} (i) reads
\begin{eqnarray*}
&&\mathrm{D}_{\mathrm{cyc}}\left((1)(2)(3)\right)=123\,,\\
&&\mathrm{D}_{\mathrm{cyc}}\left((1)(23)\right)=123-132\,,\\
&&\mathrm{D}_{\mathrm{cyc}}\left((12)(3)\right)=123-213\,,\\
&&\mathrm{D}_{\mathrm{cyc}}\left((13)(2)\right)=132-312\,,\\
&&\mathrm{D}_{\mathrm{cyc}}\left((123)\right)=123-213-312+321\,,\\
&&\mathrm{D}_{\mathrm{cyc}}\left((132)\right)=132-312-213+231\,.
\end{eqnarray*}
Definition \ref{dfnGammarho} gives 
\begin{eqnarray*}
&&\Gamma_{123}=\{(1)(2)(3)\}\,,\quad \Gamma_{132}=\{(1)(2)(3), (1)(23)\}\,,\\
&&\Gamma_{213}=\{(1)(2)(3), (12)(3)\}\,,\quad \Gamma_{231}=\{(1)(2)(3), (12)(3),(13)(2), (132)\}\,,\\
&&\Gamma_{312}=\{(1)(2)(3),   (1)(23), (13)(2) \}\,,\quad \Gamma_{321}=\{(1)(2)(3), (1)(23), (12)(3), (13)(2),  (123)\}\,.
\end{eqnarray*}
Lemma 
\ref{lemrhointermsofDcycsigma} then yields
\begin{eqnarray*}
	&&123=\mathrm{D}_{\mathrm{cyc}}\left((1)(2)(3)\right)\,,\\
	&&132=\mathrm{D}_{\mathrm{cyc}}\left((1)(2)(3)\right)-\mathrm{D}_{\mathrm{cyc}}\left((1)(23)\right)\,,\\
	&&213=\mathrm{D}_{\mathrm{cyc}}\left((1)(2)(3)\right)-\mathrm{D}_{\mathrm{cyc}}\left((1 2)(3)\right)\,,\\
		&&231=\mathrm{D}_{\mathrm{cyc}}\left((1)(2)(3)\right)-\mathrm{D}_{\mathrm{cyc}}\left((12)(3)\right)-\mathrm{D}_{\mathrm{cyc}}\left((13)(2)\right)+\mathrm{D}_{\mathrm{cyc}}\left((132)\right)\,,\\
			&&312=\mathrm{D}_{\mathrm{cyc}}\left((1)(2)(3)\right)-\mathrm{D}_{\mathrm{cyc}}\left((1)(23)\right)-\mathrm{D}_{\mathrm{cyc}}\left((13)(2)\right)\,,\\
				&&321=\mathrm{D}_{\mathrm{cyc}}\left((1)(2)(3)\right)-\mathrm{D}_{\mathrm{cyc}}\left((1)(23)\right)-\mathrm{D}_{\mathrm{cyc}}\left((12)(3)\right)-\mathrm{D}_{\mathrm{cyc}}\left((13)(2)\right)+\mathrm{D}_{\mathrm{cyc}}\left((123)\right)\,.		
\end{eqnarray*}
These identities can be verified directly based on the expressions for $\mathrm{D}_{\mathrm{cyc}}\sigma$ listed above.
\end{ex}

\subsubsection*{Basis of the kernel from nested Lie brackets}

\begin{dfn}\label{dfndifferentialoninjectivewords}
	Denote by $W_{k}$  the free Abelian group generated by length-$k$ injective words on $[n]$ for $k\geq 1$, and $W_{0}=\mathbb{Z}\{\emptyset\}$.
	Let
	$r_{k}: W_{k}\rightarrow W_{k-1}$ be the map obtained by removing the first letter, and 
	$r_{k,m}: W_{k}\rightarrow W_{k-1}$ be the component of $r_{k}$ whose removed letter is $m\in [n]$.
	
\end{dfn}

\begin{lem}\label{lemkernelofsintermsofimDcyc}
Let the notation be as above and $n\geq 2$. Then $\ker R_{\iota(\mathfrak{s})}=\mathrm{D}_{\mathrm{cyc}}({\mathbb{Z}[\mathfrak{D}_{n}]})$.
\end{lem}
\begin{proof}
Under the identification in Convention \ref{conventioninjectivewordidentitication}, we identify $\mathbb{Z}[\mathfrak S_n]$ with $W_{n}$.
According to \eqref{eqnconjugationofs}, one obtains the following map (whose signed version is the $n$th differential on the complex of injective words)
\begin{equation}
\partial_{n}:=
r_{n}\circ R_{\iota(\mathfrak{s})}: W_{n}\rightarrow W_{n-1}\,,\quad 
  \tau=\tau_{1}\tau_{2}\cdots \tau_{n}\mapsto  \sum_{k=1}^{n}\tau_{1}\cdots \tau_{k-1}\tau_{k+1}\cdots \tau_{n}\,.
\end{equation}
It is clear that $r_{n}=\sum_{m\in [n]}r_{n,m}$ and it is an isomorphism. Therefore, one has $ \ker R_{\iota(\mathfrak{s})}=\ker \partial_{n}$.
Set $\partial_{n,m}=r_{n,m}\circ R_{\iota(\mathfrak{s})}$. Considering supports of words, one has 
\begin{equation}\label{eqnkerpartialnintermsofpartialnm}
\ker\partial_{n}=\bigcap_{m=1}^{n}\ker \partial_{n,m}\,.
\end{equation}

We claim that $\mathrm{D}_{\mathrm{cyc}}({\mathbb{Z}[\mathfrak{D}_{n}]})\subseteq \ker \partial_{n}$.
By linearity  and \eqref{eqnkerpartialnintermsofpartialnm}, it suffices to prove that
\begin{equation}
\partial_{n,m}\mathrm{D}_{\mathrm{cyc}}\sigma=0\,\quad \text{for any} ~
\sigma\in \mathfrak{D}_{n}\,,m\in [n]\,.
\end{equation}
Any letter $m$ must appear in some block of $\sigma$, say $\sigma_{k_{0}}$, in its standard cycle decomposition $\sigma=\sigma_{1}\cdots\sigma_{\ell}$.
By \eqref{eqnDcycdefinition},  one has
\begin{equation}
\partial_{n,m}\mathrm{D}_{\mathrm{cyc}}\sigma
=\mathrm{D}_{\mathrm{ord}}\sigma_{1}\cdots \mathrm{D}_{\mathrm{ord}}\sigma_{k_{0}-1}\cdot 
d_{m} \mathrm{D}_{\mathrm{ord}}\sigma_{k_{0}}\cdot \mathrm{D}_{\mathrm{ord}}\sigma_{k_{0}+1}\cdots
\mathrm{D}_{\mathrm{ord}}\sigma_{\ell}\,,
\end{equation}
where $d_{m}$ is the derivation defined via $d_{m}x_{i}=\delta_{m,i}$.
Since $\sigma\in \mathfrak{D}_{n}$, one has $|\sigma_{k_{0}}|\geq 2$.
Using the nested bracket structure in \eqref{eqndfnDord}, one sees $d_{m}\mathrm{D}_{\mathrm{ord}}\sigma_{k_{0}}=0$.
This proves the claim.

Clearly $\ker\partial_{n}$ is torsion free. 
Theorem \ref{thm: p(s)=0} thus implies that $\ker\partial_{n}= \ker R_{\iota(\mathfrak{s})}$ is a free $\mathbb{Z}$-module of rank $d_{n}=|\mathfrak{D}_{n}|$.
By Lemma \ref{lemDcycformula} 
(ii), $ \mathrm{D}_{\mathrm{cyc}}({\mathbb{Z}[\mathfrak{D}_{n}]})$
 is a free $\mathbb{Z}$-module of the same rank; furthermore  
 \[
  \frac{\ker R_{\iota(\fs)}}{\dcyc(\Z[\fD_n])}\hookrightarrow \frac{\Z[\fS_n]}{\dcyc(\Z[\fD_n])}= \frac{\dcyc(\Z[\fS_n])}{\dcyc(\Z[\fD_n])} \cong \frac{\Z[\fS_n]}{\Z[\fD_n]}
	\] is torsion-free. This proves the desired isomorphism.
 \end{proof}

 \subsubsection{Derangement representation}
 \label{secgradedderangementrep}

By the Wedderburn decomposition \eqref{eqnWedderburndecomposition}, one sees that 
\begin{equation}
E_{n,j}=\ker (\mathfrak{s}_n-j)\cong \bigoplus_{\lambda\vdash n} \ker (\mathfrak{s}_n-j)|_{V_{\lambda}}\otimes V_{\lambda}^{*},
\end{equation}
which carries the right regular action by $\mathfrak{S}_{n}$ (which does not preserve the grading). Set $m_{\lambda,j}=\dim \ker (\mathfrak{s}_n-j)|_{V_{\lambda}}$, 
then 
\begin{equation}\label{eqnchofeigenspacefromWedderburn}
\mathrm{ch}(E_{n,j})= \sum_{\lambda\vdash n}m_{\lambda,j}\mathrm{ch}(V_{\lambda}^{*}) = \sum_{\lambda\vdash n}m_{\lambda,j}s_{\lambda}\,.
\end{equation}
Furthermore, let $\mathcal{D}_{n}$ be the derangement right $\mathfrak{S}_{n}$-representation \cite{DW:88, DW:93}
 whose character is \cite[Proposition~3.1(B)]{BCR:2022}
\begin{equation}\label{eqnFrobeniuschofderangement}
	\mathrm{ch}(\mathcal{D}_{n})=\sum_{k=0}^{n}(-1)^{k}\mathsf{e}_{k}\mathsf{h}_{1}^{n-k}\,,
\end{equation}
where $\mathsf{e}_{k},\mathsf{h}_{k}$ are the elementary, complete homogeneous symmetric functions, respectively.
It is shown \cite[Proposition 2.1 and Theorem 2.4]{RW:2004} and \cite[Theorem~4.2]{BCR:2022}  that  
\[
E_{n,j}\cong \mathrm{Ind}^{\mathfrak{S}_{n}}_{\mathfrak{S}_{j}\times \mathfrak{S}_{n-j}}
(1\boxtimes \mathcal{D}_{n-j})\,.
\]
In particular,  one has 
\begin{equation}\label{eqnchofeigenspacefromderangement}
\mathrm{ch}(E_{n,j})=\mathsf{h}_{j}\cdot \mathrm{ch}(\mathcal{D}_{n-j})\,.
\end{equation}

Using the graded regular representation isomorphism \eqref{eqnLusztig-Stanleydecomposition}, one in fact has
\[
E_{n,j}\cong \bigoplus_{\lambda\vdash n} \ker (\mathfrak{s}-j)|_{V_{\lambda}}\otimes M_{\lambda}\,.
\]
This gives (recall \eqref{eqnHilbertseriesinLusztig-Stanleydecomposition})
\begin{equation}\label{eqnHilbertofeigenspacefromLusztig-Stanley}
\mathrm{Hilb}(E_{n,j};q)=\sum_{\lambda\vdash n}m_{\lambda,j}f_{\lambda}(q)\,.
\end{equation}

To derive \eqref{eqnHilbertofeigenspacefromLusztig-Stanley} from \eqref{eqnchofeigenspacefromWedderburn}, one employs the fake degree operator $\mathfrak{FD}$
that assigns  the Hilbert series $f_{\lambda}(q)$ in \eqref{eqnHilbertseriesinLusztig-Stanleydecomposition} to the graded multiplicity space   $M_{\lambda}$. 
Concretely, for a homogeneous symmetric function $F$ of degree $m$, which arises from the Frobenius character of a right representation, this is realized by 
\begin{equation}
	\label{eqnfakedegreeintermsofps}
\mathfrak{FD}_{m}(F,q)= (q;q)_{m}\cdot \mathrm{ps}_{q}(F)\,,\quad (q;q)_{m}:=\prod_{i=1}^{m}(1-q^{i})\,,
\end{equation}
where $\mathrm{ps}_{q}(F)=F(1,q,q^{2},...)$ is the principal specialization.
One can check that 
\begin{equation}
	\label{eqnfakedegreeonpieces}
\mathrm{ps}_{q}(s_{\lambda})={f_{\lambda}(q)\over (q;q)_{m}}\,,\quad 
\mathrm{ps}_{q}(\mathsf{h}_{j})={1\over (q;q)_{j}}\,,\quad 
	\mathfrak{FD}_{m}(\mathrm{ch}(\mathcal{D}_{m}),q)=d_{m}(q)\,,
\end{equation}
where 
\begin{equation}
	\label{eqndnq}
d_{m}(q):=\sum_{\sigma\in \mathfrak{D}_{m}}q^{\mathrm{maj}(\sigma)}\,.
\end{equation}
By Gessel's formula \cite[Theorem 4]{Wachs:1989}, one has 
\begin{equation}
	\label{eqnWachsformula}
d_{m}(q)={(q;q)_{m}\over (1-q)^{m}}\sum_{k=0}^{m} (-1)^{k}q^{k\choose 2}\cdot \left({(q;q)_{k}\over (1-q)^{k}}\right)^{-1}\,.
\end{equation}
For later use, we also introduce the signed $q$-derangement numbers
\begin{equation}
	\label{eqnsigneddnq}
\bar{d}_{m}(q):=\sum_{\sigma\in \mathfrak{D}_{m}}\mathrm{sgn}(\sigma)q^{\mathrm{maj}(\sigma)}\,.
\end{equation}
One has a similar formula \cite[Theorem 2.4]{JZ:2025}
\begin{equation}
	\label{eqnJZformula}
\bar{d}_{m}(q)={(q;q)_{m}\over (1-q)^{m}}\sum_{k=0}^{m} (-1)^{k}q^{k\choose 2}\cdot\left({(q;q)_{k}\over (1-q)^{k}}\right)^{-1}\cdot \left({1-q\over 1+q}\right)^{\lfloor {m-k\over 2}\rfloor}\,.
\end{equation}

Combining \eqref{eqnchofeigenspacefromderangement},	\eqref{eqnfakedegreeintermsofps} and 
\eqref{eqnfakedegreeonpieces}, one has 
\begin{eqnarray*}
\mathfrak{FD}_{n}(\mathrm{ch}(E_{n,j}),q)&=&\mathfrak{FD}_{n}(\mathsf{h}_{j}\cdot \mathrm{ch}(\mathcal{D}_{n-j}),q)\\
&=&(q;q)_{n} \cdot \mathrm{ps}_{q}(\mathsf{h}_{j})\cdot
\mathrm{ps}_{q}(\mathrm{ch}(\mathcal{D}_{n-j}))\\
&=&
{(q;q)_{n}\over (q;q)_{j} (q;q)_{n-j} } d_{n-j}(q)\,.
\end{eqnarray*}
By  \eqref{eqnHilbertofeigenspacefromLusztig-Stanley}, one then has 
\begin{equation}\label{eqnHilbertofeigenspacefromLusztig-Stanleysimplified}
	\mathrm{Hilb}(E_{n,j};q)=\mathfrak{FD}_{n}(\mathrm{ch}(E_{n,j}),q)=
{(q;q)_{n}\over (q;q)_{j} (q;q)_{n-j} } d_{n-j}(q)\,.
\end{equation}

		\section{Freeness of the kernel}
		\label{secfreeness}

In this section, we first relate the linearized Fay operator via  Chevalley decomposition and base change to the random-to-top operator on the coinvariant regular representation. We then prove the freeness of the kernel  based on the spectral decomposition of the random-to-top operator.

		Define 
		\begin{equation}
		    R_{K}=K\otimes_{R^{\mathfrak S_n}}R\,.
		\end{equation}
		Using the fact that $K$ is flat over $R^{\mathfrak S_n}$ and
		applying the tensor product $K\otimes_{R^{\mathfrak S_n}}(-)$, one has from \eqref{eqnharmonicdecomposition} that
		\begin{equation}\label{eqnRKasagroupalgebra}
			R_{K}=K\otimes_{R^{\mathfrak S_n}} R\cong K\otimes_{R^{\mathfrak S_n}}  (R^{\mathfrak S_n}\otimes _{\mathbb{C}}C)\cong K\otimes_{\mathbb{C}} C\,.
		\end{equation}
		The ring $R$ embeds into $R_{K}$ as $R^{\mathfrak S_n}\otimes_{R^{\mathfrak S_n}}R$.
		
		In view of \eqref{eqncoinvariantalgebraasregularpresentation}, \eqref{eqnRKasagroupalgebra} and $[L:K]=|\mathfrak S_n|=n!$, one has an isomorphism of $n!$ dimensional $K$-algebras
		\begin{equation}\label{eqnRGisotoL}
			R_{K}\cong L\,.
		\end{equation}
		Indeed, multiplication yields a map $R_{K}\rightarrow L$
		\begin{equation}\label{eqnisobetweenRKandL}
		R_{K} =	K\otimes_{R^{\mathfrak S_n}} R\rightarrow L\,,\quad f\otimes r\mapsto rf\,.
		\end{equation}
		The inverse map can be constructed by using the norm function 
		\begin{equation}\label{eqninverseisobetweenRKandL}
			L\rightarrow 	K\otimes_{R^{\mathfrak S_n}} R \,,\quad z={r_{1}\over r_{2}}\mapsto    {1\over \prod_{\sigma\in \mathfrak{S}_{n}} \sigma(r_{2})}\otimes ( r_{1}\prod_{\substack{\sigma\in \mathfrak{S}_{n}\\\sigma\neq 1}} \sigma(r_{2}))\,.
		\end{equation}
		In what follows, we often make the identification \eqref{eqnRGisotoL} without explicit mention.

		\subsection{Random-to-top shuffle operator on $R$}
		In what follows, whenever we have a left $\mathfrak S_n$-module $M$, denote the action	of $\mathfrak{s}\in \mathbb{Z}[\mathfrak S_n]$ on $M$ by $\mathfrak{s}_{M}$.	If $N\subseteq M $ is a subspace stable under $\fs$, we use the notation $\fs_N$ to denote $\fs_M|_N.$
        
		We now consider the action of $\fs$ on the polynomial ring $R$ and the $R^{\mathfrak S_n}$-module $\ker \mathfrak{s}_{R}$. As a submodule of the Noetherian $R^{\mathfrak S_n}$-module $R$, it is also finitely generated. Furthermore, we have the following result.

 \begin{lem} \label{lemHilbertseriesofkersR}
 	Let the notation be as above.
 	\begin{enumerate}[(i).]
 		\item 
One has $\ker 	\mathfrak{s}_{R}\cong R^{\mathfrak S_n}
\otimes_{\mathbb{C}} \ker \mathfrak{s}_{R}|_{C}$. In particular, $\ker 	\mathfrak{s}_{R}$ is a free $R^{\mathfrak S_n}$-module.
\item Set $(q;q)_{n}=\prod_{i=1}^{n}(1-q^{i})$. Then one has 
 \[
 \mathrm{Hilb}(\ker  \mathfrak{s}_{R}; q)={d_{n}(q)\over (q;q)_{n}}\,.
 \]

  	\end{enumerate}
 	\end{lem}
 \begin{proof}
 		\begin{enumerate}[(i).]
 		\item 
 
 	Using \eqref{eqnharmonicdecomposition} and the $R^{\mathfrak S_n}$-linearity of $\mathfrak{s}_{R}$, one has
 	\[
 	\mathfrak{s}_{R}\cong \mathrm{id}_{R^{\mathfrak S_n}}\otimes \mathfrak{s}_{R}|_{C}\,.
 	\]
 Since $R\cong R^{\mathfrak S_n}\otimes_{\mathbb{C}} C$ is a free $R^{\mathfrak S_n}$-module, this proves the claim.
 	\item 
 	The space $C$ is the graded coinvariant regular representation.
 	By the discussions in Section  \ref{secgradedderangementrep}, we see that 
 	$\ker  \mathfrak{s}_{R}|_{C}$ is the derangement right representation
 	whose Hilbert series 
 is given in	\eqref{eqnHilbertofeigenspacefromLusztig-Stanleysimplified} with $j=0$.
 Combining the relation $\mathrm{Hilb}(R^{\mathfrak S_n};q)=(q;q)_{n}^{-1}$, we obtain the desired claim.
 	\end{enumerate}
 \end{proof}


\begin{dfn}	\label{def: R_K as S_n-representation}	
	Extend the $\mathfrak S_n$-action on $R$ to $R_{K}=K\otimes_{R^{\mathfrak S_n}}R$, with $\mathfrak S_n$ acting trivially on $K$. Set 
	\begin{equation}\label{eqndeltaRKdfn}
		\mathfrak{s}_{R_K} :=\mathrm{id}_{K}\otimes \mathfrak{s}_{R}\in \mathrm{End}_{K}(R_{K})\,.
	\end{equation}

\end{dfn}

We next study the kernel of $\mathfrak{s}$ on other $R^{\mathfrak S_n}$-lattices in $R_{K}$.
Now one does not have the graded $\mathfrak S_n$-equivariant decomposition \eqref{eqnharmonicdecomposition}  as in the $R$ case.
The idea is then to construct another regular representation $\mathbb{C}[\mathfrak S_n]$ via base change and then  relate the resulting operator to the random-to-top shuffle operator $L_{\mathfrak{s}}\in \mathrm{End}(\mathbb{C}[\mathfrak S_n])$. 
		
		\subsection{Canonical splitting and idempotent basis}

		Using the idempotent basis, one has a canonical splitting 
	\begin{equation}\label{eqnfieldidempotentbasistheorem}
		\phi: L\otimes_{K}R_{K}\xrightarrow{\cong}  L[\mathfrak S_n]\,,\quad 
		\ell\otimes z\mapsto \sum_{\rho\in \mathfrak S_n} \ell \rho(z)\rho\,.
	\end{equation}
	This is an isomorphism of $L$-algebras if one defines the multiplication on $L[\mathfrak S_n]$ coefficientwise.

\begin{lem}\label{lemidempotentbasisGaction}
	Let the notation be as above.
Then for any $g\in \mathfrak S_n$, one has $\phi\circ (\mathrm{id}_{L}\otimes L_{g})=R_{g^{-1}}\circ \phi$\,. In particular, one has 
\[
\phi\circ (\mathrm{id}_{L}\otimes \mathfrak{s}_{R_K})=(\id_L \otimes R_{\iota(\fs)})\circ \phi\,.
\]
\end{lem}
\begin{proof}

For any $g\in \mathfrak S_n$ and $\ell\otimes z\in L\otimes_{K}R_{K}$, by \eqref{eqnfieldidempotentbasistheorem} one has 
\[
\phi\circ (\mathrm{id}_{L}\otimes L_{g}) (\ell\otimes z)
=\phi  (\ell\otimes L_{g}z)
= \sum_{\rho\in \mathfrak S_n} \ell L_{\rho}L_{g}(z)\rho
=\sum_{\rho\in \mathfrak S_n} \ell L_{\rho g}(z)\rho\,.
\]
On the other hand, the action of $\id_L \otimes R_{g^{-1}}$ on $\sum_{\rho}v_{\rho}\rho\in L[\mathfrak S_n]$ reads
\[
\id_L \otimes R_{g^{-1}}(\sum_{\rho}v_{\rho}\rho)=\sum_{\rho}v_{\rho}R_{g}^{-1}(\rho)=\sum_{\rho}v_{\rho}\rho g^{-1}\,.
\]
It is now straightforward to verify that the desired intertwining relation holds.
\end{proof}

\begin{rem}\label{remionhomogeneousnormalbasisforRoverRG}
			There are other ways to obtain regular representations compatible with $C\cong \mathbb{C}[\mathfrak S_n]$ in 
			\eqref{eqncoinvariantalgebraasregularpresentation} using the normal basis theorem.
			\begin{enumerate}[(i).]
				\item 
		
						Using \eqref{eqncoinvariantalgebraasregularpresentation}, one can choose a normal basis of $C$.  The so-called $\mathfrak S_n$-equivariant harmonic lift 	
			gives a normal $R^{\mathfrak S_n}$-basis $(\sigma(\theta))_{\sigma\in \mathfrak{S}_{n}}$ of $R$, for some $\mathfrak S_n$-harmonic polynomial $\theta\in R$.
			By scalar extensions, one obtains $R_{K}\cong K[\mathfrak S_n]$ and $L\otimes_{R^{\mathfrak S_n}}R_{K}\cong L[\mathfrak S_n]$.
			However, examining the grading on $C$, it is easy to see that such a normal basis cannot be homogeneous when $n\geq 2$.
			\item 
				It is a classical fact that $L/K$ is Galois with
			$\mathrm{Gal}(L/K)=\mathfrak S_n$.
			The normal basis theorem implies that $L/K$ admits a basis  of the form $\sigma(\theta),\sigma\in \mathfrak S_n$. For example, one can take the normal basis element to be $\theta=x_{1}^{n-1}x_{2}^{n-2}\cdots x_{n-1}$.
			This gives a (non-canonical) $\mathfrak S_n$-representation isomorphism (but not as $K$-algebras)
		$L\cong K[\mathfrak S_n]$, thus an isomorphism $R_{K}\cong K[\mathfrak S_n]$  by \eqref{eqnRGisotoL}
		and an isomorphism $L\otimes_{K}R_{K}\cong L[\mathfrak S_n]$  by scalar extension.
		
		However, the image of $R\subseteq R_{K}$ under this isomorphism
		is more complicated to characterize than the one provided in \eqref{eqnfieldidempotentbasistheorem}. It contains $R^{\mathfrak S_n}[\mathfrak S_n]$ but is in general strictly larger than that by the incompatibility between homogeneity and normal basis splitting mentioned in (i).
		The realization issue and Lemma \ref{lemidempotentbasisGaction}
		will play an important role in the discussions on descending the kernel in Section \ref{secdescendingkernel} and on
		 the symmetry of Fay operator in Section \ref{secsymmetryofFay} below.
				\end{enumerate}
		\end{rem}
		
		\begin{ex}\label{excharacterizationoflatticeinRK}
			Consider the $n=2$ case. Taking the normal basis element $\theta=x_{1}$, one obtains the normal basis splitting 
			\[
			R_{K}=\bigoplus_{\sigma\in \mathfrak{S}_{2}}K\sigma (\theta)=Kx_{1}\oplus Kx_{2}\,.
			\]
			Set $s_{0}=1, s_{1}=(12)$ and $\mathsf{e}_{1}=x_{1}+x_{2}$ as before.
			Under the isomorphism $K[\mathfrak{S}_{2}] \xrightarrow{\cong}R_{K}, g\mapsto 1\otimes g(\theta) $, the image of the element $v=v_{1}s_{0}+v_{2}s_{1}\in K[\mathfrak{S}_{2}], v_{1},v_{2}\in K$ lies in $R=R^{\mathfrak S_n}\otimes_{R^{\mathfrak S_n}}R$ if and only if
			\[
			v_{1}s_{0}(\theta)+v_{2}s_{1}(\theta)=v_{1}x_{1}+v_{2}x_{2}=v_{2}\mathsf{e}_{1}+(v_{1}-v_{2})x_{1}\in R\,.
			\]
			By the direct sum structure in $R=R^{\mathfrak S_n}1\oplus R^{\mathfrak S_n}x_{1}$ and thus $R_{K}=K1\oplus Kx_{1}$, one sees that $v_{2}\mathsf{e}_1, v_{1}-v_{2} \in R^{\mathfrak S_n}$.
			It follows that the preimage of $R\subseteq R_{K}$ in $K[\fS_2]$ is
			\[
			R^{\mathfrak S_n}s_{0}\oplus R^{\mathfrak S_n}\mathsf{e}_{1}^{-1}  (s_{0}+s_{1})\supsetneq R^{\mathfrak S_n}s_{0}\oplus R^{\mathfrak S_n}s_{1} \,.
			\]
		\end{ex}

\subsection{Freeness of kernel via spectral decomposition and descent}

We next prove the freeness of the kernel of $\mathfrak{s}$ on various lattices of $R_{K}$, based on the spectral decomposition of $L_{\mathfrak{s}}$ in Theorem \ref{thm: p(s)=0}.

\begin{dfn}\label{dfnlatticeinRK}
	Let $M\subseteq R_{K}$ be a $R^{\mathfrak S_n}$-lattice in $R_{K}$, that is, $M$ is a finitely generated (by homogeneous elements) \(R^{\mathfrak S_n}\)-submodule of \(R_K\) satisfying\footnote{Since $R_{K}\cong L$ is an integral domain, $M$ is torsion free. However, $M$ is not necessarily a free $R^{\mathfrak S_n}$-module. For example, when $n=2$ with $R= R^{\mathfrak S_n}1\oplus R^{\mathfrak S_n}x_{1}$, the lattice $M=\mathfrak{m}\oplus R^{\mathfrak S_n}x_{1}$ is not free.} $M\otimes_{R^{\mathfrak S_n}}
K=R_{K}$.	Define its reduction  modulo the ideal $\mathfrak{m}\subseteq R^{\mathfrak S_n}$ by 
	\[
	\overline{M}=	M\otimes_{R^{\mathfrak S_n}} (R^{\mathfrak S_n}/\mathfrak{m}) \cong M/\mathfrak{m}M\,.
		\] 
	If
$M$
 is stable under $\mathfrak{s}_{R_K}\in \mathrm{End}_{K}(R_{K})$, denote the restriction to $M$ and its reduction modulo $\mathfrak{m}$ by
	\begin{equation}
	\mathfrak{s}_{M}=\mathfrak{s}_{R_K}|_{M}: M\rightarrow M\,,
	\quad 
	\overline{	\mathfrak{s}}_{M}=\mathfrak{s}_{M}\otimes_{R^{\mathfrak S_n}}\mathrm{id}_{R^{\mathfrak S_n}/\mathfrak{m}}: \overline{M}\rightarrow \overline{M}\,.
	\end{equation}
In particular, when $M=R$, by  the relation $R=R^{\mathfrak S_n}\otimes_{R^{\mathfrak S_n}}R\subseteq R_{K}$ and 
\eqref{eqndeltaRKdfn}, the restriction to $M$ gives $\mathfrak{s}_{R}$.
	\end{dfn}

\begin{thm}[Quillen--Suslin{\cite{Quillen:1976,Suslin:1976}}]
\label{thm:quillen-suslin}
Let $k$ be a field. Every finitely generated projective module over
$k[x_1,\ldots,x_m]$ is free. In particular, every direct summand of a
finite free $k[x_1,\ldots,x_m]$-module is free.
\end{thm}

\begin{thm}\label{thmfreenessofkernel}
Let the notation be as above. Let $M\subseteq R_{K}$ is a $R^{\mathfrak S_n}$-lattice in $R_{K}$ stable under $\mathfrak{s}_{R_K}$.
\begin{enumerate}[(i).]
	\item The module $M$ splits as $M=\oplus_{j=0}^{n}\ker (\mathfrak{s}_{M}-j)$, with $\ker (\mathfrak{s}_{M}-j)=\im p_{j}(\mathfrak{s}_{M})$ and $ \im (\mathfrak{s}_{M}-j)=\im (1-p_{j}(\mathfrak{s}_{M}))$ for any $j$.

	\item One has
	the base-change isomorphisms $	\overline{\ker(\mathfrak{s}_{M}-j)}=		\ker(\overline{	\mathfrak{s}}_{M}-j), 	\overline{\im(\mathfrak{s}_{M}-j)}=		\im(\overline{	\mathfrak{s}}_{M}-j)$.

		\item If in addition $M$ is a free $R^{\mathfrak S_n}$-module, then both $\ker (\mathfrak{s}_{M}-j), \im  (\mathfrak{s}_{M}-j)$ are free $R^{\mathfrak S_n}$-modules whose ranks are $\dim_{K}\ker(\mathfrak{s}_{R_K}-j)$ and $\dim_{K}\im (\mathfrak{s}_{R_K}-j)$, respectively.

	\item If in addition $M$ is a free $R^{\mathfrak S_n}$-module, then one has a (non-canonical) isomorphism		
	\[
	(M, \mathfrak{s}_{M})\cong (R^{\mathfrak S_n}\otimes_{\mathbb{C}}\overline{M}, \mathrm{id}_{R^{\mathfrak S_n}}\otimes	\overline{\mathfrak{s}}_{M})\,.
	\]
	
\end{enumerate}
\end{thm}
	\begin{proof}
	\begin{enumerate}[(i).]
		\item 
       Since $R_K$ is a $\fS_n$-module by Definition \ref{def: R_K as S_n-representation}, we have $p(\fs_{R_K})=0$ by Theorem \ref{thm: p(s)=0}.
		Since $M$ is a lattice in $R_K$, we have by Definition \ref{dfnlatticeinRK} that
 \begin{equation}\label{eqn:s_Mands_R_K}
     \fs_M \otimes \id_K = \fs_{R_K}.
 \end{equation}
 Since $M$ is
 torsion free, we have  an injection $M \hookrightarrow M \otimes_{R^{\mathfrak S_n}}K$. This implies $	p(\mathfrak{s}_{M})=0$.
				Applying the proof of Corollary \ref{corzeroeigenspaceprojector}  to the projector $p_{j}(\mathfrak{s}_{M})\in \mathrm{End}(M)$, one obtains the desired claim.

\item 
		By (i), one has 
$
		M=\oplus_{j} \im p_{j}(\mathfrak{s}_{M})
	$ and thus by the $R^{\mathfrak S_n}$-linearity of $\mathfrak{s}_{M}$
	\[
	\mathfrak mM=\bigoplus_{j}	\mathfrak{m} \im p_{j}(\mathfrak{s}_{M}) = \bigoplus_{j}	\mathfrak{m}  p_{j}(\mathfrak{s}_{M}) M= \bigoplus_{j}	p_{j}(\mathfrak{s}_{M})\mathfrak{m}M.
	\]
	Consequently,
	\begin{equation}
	\im p_{j}(\mathfrak{s}_{M})\cap\mathfrak mM=p_j(\mathfrak{s}_{M})(M)\cap\mathfrak mM=p_{j}(\mathfrak{s}_{M})\mathfrak{m}M=\mathfrak{m}p_{j}(\mathfrak{s}_{M})M=\mathfrak{m}\im p_{j}(\mathfrak{s}_{M}).
		\end{equation}	
	Now reduce modulo $\mathfrak m$.  This yields
	\begin{equation}\label{eqnimpjbarimbarpjrelation}
	\overline{\im	p_{j}(\mathfrak{s}_{M})}=\frac{\im	p_{j}(\mathfrak{s}_{M})}{\mathfrak{m}\im p_{j}(\mathfrak{s}_{M})}=	\frac{\im	p_{j}(\mathfrak{s}_{M})}{\im	p_{j}(\mathfrak{s}_{M})\cap \mathfrak mM}
		\cong
		\frac{\im	p_{j}(\mathfrak{s}_{M})+\mathfrak mM}{\mathfrak mM}
	=\operatorname{im}\overline{ 	p_{j}(\mathfrak{s}_{M})}\,.
\end{equation}
The polynomial identity $p(\mathfrak{s}_{M})=0$ remains valid under reduction,
	thus $\overline{ 	p_{j}(\mathfrak{s}_{M})}=p_{j}(\overline{\mathfrak{s}}_{M})$ is the
	$j$-eigenspace projector of $\overline{\mathfrak{s}}_M$. In particular, $\operatorname{im}\overline{	p_{j}(\mathfrak{s}_{M})}=\ker \overline{(\mathfrak{s}_{M}-j)}$ as in Corollary \ref{corzeroeigenspaceprojector}.
Combining these with (i), one has 
\begin{equation}\label{eqnreductionofkernelidentity}
\ker (\overline{\fs}_M - j)=  \ker \overline{(\mathfrak{s}_M-j)}
=		\operatorname{im}\overline{	p_{j}(\mathfrak{s}_{M})}
\cong \overline{	\operatorname{im} 	p_{j}(\mathfrak{s}_{M})}
=\overline{\ker (\mathfrak{s}_M-j)}\,.
\end{equation}
By (i), we have $\im (\fs_M-j) = \im (1-p_{j}(\mathfrak{s}_{M}))=\oplus_{k\neq j} \ker (\fs_M-k)$, thus
\[ \overline{ \im (\fs_M-j) } = \bigoplus_{k\neq j}\overline{ \ker (\fs_M-k)} = \bigoplus_{k\neq j} \ker (\overline{\fs}_M-k) =\im  (\overline{\fs}_M-j).  \]


		\item 
Since $M$ is free, it is projective. By (i), as direct summands of the projective module $M$, both $\ker( \mathfrak{s}_{M}-j)$ and $\im  (\mathfrak{s}_{M}-j)$ are projective. Since $R^{\mathfrak S_n}$ is a polynomial ring over $\mathbb{C}$, Theorem \ref{thm:quillen-suslin} implies that they are free $R^{\mathfrak S_n}$-modules. 
The statements on ranks follow from \eqref{eqn:s_Mands_R_K}
and the freeness.

\item 
Since direct sum commutes with $\otimes$, from (i) and (ii) one has 
\[
\overline{M}=\bigoplus_{j}\ker (\overline{\mathfrak{s}_{M}-j})\,.
\]
When $M$ is free, one has an isomorphism $M\cong R^{\mathfrak S_n}\otimes_{\mathbb{C}}\overline{M}$. This can be done, for example, by lifting a homogeneous 
basis of $\overline{M}$.
The desired isomorphism on operators then follows 
by applying the corresponding isomorphism to each eigenspace of $\fs_{M}$.
\end{enumerate}
\end{proof}
	
	\begin{rem} A few remarks regarding the spectral decomposition are in order.
		\begin{enumerate}[(i)]
			
			\item In proving  the freeness, the key is the spectral idempotent $p_{j}(\mathfrak{s}_{M})$ that makes the kernel and image of $\mathfrak{s}_{M}-j$ direct summands in  Theorem \ref{thmfreenessofkernel} (i). Theorem ~\ref{thm:quillen-suslin} then gives the freeness asserted in Theorem~\ref{thmfreenessofkernel} (iii).
			\item 
	
		Tensor product is right exact but is not left exact in general, so for an
		arbitrary $R^{\mathfrak S_n}$-endomorphism $T$ one cannot replace
		$(\ker T)\otimes_{R^{\mathfrak S_n}}(R^{\mathfrak S_n}/\mathfrak m)$ by
		$\ker(T\otimes_{R^{\mathfrak S_n}} \mathrm{id}_{R^{\mathfrak S_n}/\mathfrak m})$.	
		  The validity of Theorem \ref{thmfreenessofkernel} ii) uses the fact that the
		kernel and image of the $R^{\mathfrak S_n}$-endomorphism  are images of different idempotents and hence are split direct summands (which does not even require $M$ to be torsion free).
			\end{enumerate}
	\end{rem}

\subsection{Descending the kernel from the rational model}
\label{secdescendingkernel}

For the operator $\mathrm{id}_{L}\otimes  \mathfrak{s}_{R_K}\in \mathrm{End}_{L}(L\otimes_{K}R_{K})$ in  Definition \ref{def: R_K as S_n-representation}, by Lemma \ref{lemidempotentbasisGaction} we have 
\begin{equation}
\phi\circ (\mathrm{id}_{L}\otimes \mathfrak{s}_{R_K})=(\id_L \otimes R_{\iota(\fs)})\circ \phi\in \mathrm{Hom}_{L}(L\otimes_K R_K, L[\mathfrak S_n])\,.
\end{equation}
Lemma \ref{lemkernelofsintermsofimDcyc} then yields 
\begin{equation}\label{eqnabsisofdeltaRK}
 \ker (\mathrm{id}_{L}\otimes \mathfrak{s}_{R_K})=\phi^{-1}(L\otimes \ker R_{\iota(\fs)}) =\phi^{-1} \left(
	\bigoplus_{\sigma\in \mathfrak{D}_{n}}L\,\mathrm{D}_{\mathrm{cyc}}\sigma\right)\,.
\end{equation}
By Theorem \ref{thmfreenessofkernel}, we have
\begin{equation}\label{eqn:kernels_Ms_R_K}
     \ker(\id_L \otimes \fs_{R_K} )= L\otimes_K (K\otimes_{R^{\fS_n}} \ker \fs_M ) .
\end{equation} 
Combining \eqref{eqnabsisofdeltaRK}, \eqref{eqn:kernels_Ms_R_K} and \eqref{eqnfieldidempotentbasistheorem}, we have
\begin{equation}\label{eqndescendedbasis}
\ker (\mathfrak{s}_{M})
=\Big\{
z\in M~|~
\sum_{\rho\in \mathfrak S_n} \rho(z)\rho\in 	\bigoplus_{\sigma\in \mathfrak{D}_{n}}L\,\mathrm{D}_{\mathrm{cyc}}\sigma
\Big\}\,.
\end{equation}

Note that  the $\mathfrak S_n$-equivariant decomposition \eqref{eqnharmonicdecomposition} and the idempotent decomposition \eqref{eqnfieldidempotentbasistheorem}    induce the $L$-linear isomorphism
\begin{equation}
\psi: L\otimes_{\mathbb{C}}C \xrightarrow{\cong }L\otimes_{R^{\mathfrak S_n}}R\xrightarrow{\cong }
 L\otimes_{K}R_{K}\xrightarrow{\cong }L[\mathfrak S_n] \,.
\end{equation}
Under this isomorphism,
Lemma \ref{lemidempotentbasisGaction} implies
\begin{equation}
 \psi \circ( \mathrm{id}_{L}\otimes \mathfrak{s}_{R}|_{C})=(\mathrm{id}_{L}\otimes R_{\iota(\fs)})\circ \psi \,.
\end{equation}

\begin{rem}
 Theorem 
	\ref{thmfreenessofkernel} holds if one defines $\mathfrak{s}$ using the non-canonical normal basis splitting $R_{K}\cong K[\mathfrak S_n]$ mentioned in Remark
	\ref{remionhomogeneousnormalbasisforRoverRG} (ii). However, the characterization of the lattice $M$ inside $K[\mathfrak S_n]$ (see Example \ref{excharacterizationoflatticeinRK}) and of $\ker (\mathfrak{s}|_{M})$ is more involved than the one in \eqref{eqndescendedbasis}.
\end{rem}

			\section{Hilbert series of the kernel}
		\label{secHilbertseries}
		
In this part, we use the same symbol $\fs_n$ to denote the corresponding elements in $\End_{R^{\fS_n}} (R) $ and $ \End_K(R_K) $. We shall compute the Hilbert series of $\ker (\mathfrak{s}_{n}\circ h^{-1}|_{R})$, by constructing its  resolution via free \(R^{\mathfrak S_n}\)-modules.

		\begin{dfn}\label{dfnDkandBGGoperator}
			Define 
\begin{equation}
			t_{i}=x_{i}-x_{i+1}\,,\quad 1\leq i\leq n-1\,,\quad\quad  
			h_{k}=\prod_{i=k+1}^{n-1}t_{i}\,,\quad 0\leq k\leq n-2\,,
		\end{equation}
			with the convention  $h_{n-1}=h_{n}=1$.			
		\end{dfn}

		Lemma \ref{leminterpolationidentity} below shows that 
		$h_{k}^{-1}R$ in $R_{K}$ 	gives a family of $R^{\mathfrak S_n}$-lattices that are stable under the action $\mathfrak{s}$.
		In particular,
		Theorem 
		\ref{thmfreenessofkernel} implies that for the operator $ \mathfrak{s}_{n} \circ h_{k}^{-1}$, its kernel
		$\ker ( \mathfrak{s}_{n} \circ h_{k}^{-1})\cong h_{k}\ker \mathfrak{s}_{n}|_{h_{k}^{-1}R}$
		is a finitely generated free $R^{\mathfrak S_n}$-module in $R$.

			Restricting 
		the operator $\mathfrak{s}_{n}\in \mathrm{End}_{K}(R_{K})$ to the lattice $h_{n-1}^{-1}R$,  we obtain  
	\begin{equation}
		\mathfrak{s}_{n}|_{h_{n-1}^{-1}R}=\mathfrak{s}_{R}: R\rightarrow R\,.
\end{equation}		
	The $R^{\mathfrak S_n}$-module decomposition in Lemma \ref{lemHilbertseriesofkersR},
			or alternatively
		Theorem 
		\ref{thmfreenessofkernel} (iv), gives
		\begin{eqnarray}\label{eqnkerdeltanissimple}
			\ker \mathfrak{s}_{n}|_{R}\cong R^{\mathfrak S_n}\otimes_{\mathbb{C}}\ker \mathfrak{s}_{R}|_{C}\cong R^{\mathfrak S_n}\otimes_{\mathbb{C}}\ker \overline{\mathfrak{s}}_{R} \,.
		\end{eqnarray}
Here the space $\ker \mathfrak{s}_{R}|_{C}$ is the derangement right representation in Section  \ref{secgradedderangementrep}.

Restricting the operator $\mathfrak{s}_{n}\in \mathrm{End}_{K}(R_{K})$ to the lattice $h_{0}^{-1}R$, we obtain  the Fay operator 
		\begin{equation}\label{eqnFayoperatordefinition}
			\mathrm{Fay}:=\mathfrak{s}_{n}|_{h_{0}^{-1}R}: h_{0}^{-1}R\rightarrow R_{K}\,.
		\end{equation}
		Our goal in this part is to study the Hilbert series of its kernel.
		The idea is to construct an interpolation between this operator and the simpler  one $\mathfrak{s}_{R}\in \mathrm{End}_{R^{\mathfrak S_n}}(R)$.

		\subsection{Interpolation identities}
		\label{secinterpolationidentities}
		
		We start with some interpolation identities, which provide bridges
	between	the lattices $h^{-1}R$ and $R$.
		
		\begin{dfn}\label{dfnpartialtoptorandomshuffle}
        Define the Bernstein-Gelfand-Gelfand  divided difference operator (also known as the Demazure operator) 
		\begin{equation}
			\partial_{s_{i}}:={1-s_{i}\over x_{i}-x_{i+1}}\in \mathrm{End}_{R^{\mathfrak S_n}}(R)\,,\quad 1\leq i\leq n-1\,.
	\end{equation}
		Set 
		\begin{equation}
		\mathfrak{s}_{k}:=\sum_{i=0}^{k-1}g_{i}\,,\, 	\nabla_{k}:=\sum_{i=1}^{k}g_{i-1}\partial_{s_{i}}\,\in \mathrm{End}_{R^{\mathfrak S_n}}(R)\,, \quad 1\leq k\leq n-1 \,,
\end{equation}
			with the convention $\mathfrak{s}_{0}=\nabla_{0}=0$ and $\nabla_{n}=\nabla_{n-1}$.
			\end{dfn}

	A telescoping computation gives the following nice formulas.
	\begin{lem}\label{leminterpolationidentity}
		Let the notation be as above. 
		\begin{enumerate}[(i)]
			\item 	One has
			\begin{equation}\label{eqntelesopeidentity}
				h_{k}\mathfrak{s}_{n}h_{k}^{-1}=\mathfrak{s}_{k}+t_{k+1}(\nabla_{n}-\nabla_{k})\,,\quad 0\leq k\leq n-2\,.
			\end{equation}
		In particular,  $h_{k}\mathfrak{s}_{n}h_{k}^{-1}$ is a degree-0 homogeneous operator lying in $ \mathrm{End}_{R^{\mathfrak S_n}}(R)$.
	
		\item 	For $0\leq k\leq n-2$, one has 
	\begin{equation}
		(\nabla_{n}-\nabla_{k})h_{k}=h_{k+1}(\mathfrak{s}_{n}-\mathfrak{s}_{k})\,.
\end{equation}
			\end{enumerate}
	\end{lem}
	\begin{proof}
			\begin{enumerate}[(i)]
			\item 
		For any $r\in R$, one has 
	\begin{equation}
			h_{k}\mathfrak{s}_{n}h_{k}^{-1} r=\sum_{i=0}^{n-1} {h_{k}\over g_{i}(h_{k})} g_{i}(r)\,.
	\end{equation}

A direct computation gives
\begin{equation}
	{h_{k}\over g_{i}(h_{k})}=
\begin{cases}
1\,,\quad 	\text{if}~i<k\,,\\
{x_{k+1}-x_{k+2}\over x_{1}-x_{k+2}}\,,\quad 	\text{if}~i=k\,,\\
{(x_{k+1}-x_{k+2})(x_{i+1}-x_{i+2})\over (x_{i+1}-x_{1}) (x_{1}-x_{i+2})}=-t_{k+1} \left({1 \over x_{1}-x_{i+1}}-{1\over  x_{1}-x_{i+2}}\right)\,,\quad 	\text{if}~k+1\leq i\leq n-2\,,\\
-{(x_{k+1}-x_{k+2}) \over (x_{1}-x_{n}) }\,,\quad 	\text{if}~ i= n-1\,.
\end{cases}
\end{equation}
On the other hand, one has 
\[
g_{i-1}\partial_{s_{i}}r={g_{i-1}(r)-g_{i}(r)\over x_{1}-x_{i+1}}\,.
\]
This gives 
\begin{eqnarray*}
&&t_{k+1}\sum_{i=k+1}^{n-1}g_{i-1}\partial_{s_{i}}r\\
&=&
t_{k+1} {g_{k}(r)\over x_{1}-x_{k+2}}
+t_{k+1}\sum_{i=k+1}^{n-2}g_{i}(r)({1\over x_{1}-x_{i+2}}-{1\over x_{1}-x_{i+1}})-t_{k+1}g_{n-1}(r){1\over x_{1}-x_{n}}\,.
\end{eqnarray*}
Comparing the coefficients of $g_{i}(r)$ leads to the desired claim.
\item 
	Observe that $\mathfrak{s}_{k}$ commutes with $h_{k}$.
Therefore, one has
\[
h_{k}\mathfrak{s}_{n}h_{k}^{-1}=h_{k}\mathfrak{s}_{k}h_{k}^{-1}+h_{k}(\mathfrak{s}_{n}-\mathfrak{s}_{k})h_{k}^{-1}\,.
\]
Using (i) and the relation $h_{k}=h_{k+1}t_{k+1}$, one proves the  claim.
\end{enumerate}
	\end{proof}

		\subsection{Resolution of the kernel}
		
		We next construct a resolution of $\ker (\mathfrak{s}_{n}h_{0}^{-1}|_{R})$ via free $R^{\mathfrak S_n}$-modules.
		
\begin{dfn}
	\label{dfnantisymemtrizer}
	For $0\leq k\leq n$, let $\mathfrak{S}_{k}$ be the subgroup of $\mathfrak{S}_{n}$ that fixes the letters $k+1,\cdots, n$ in $[n]$. 
	Let $\mathsf{A}_{k}$ be the anti-symmetrizer in $\mathbb{Q}[\mathfrak{S}_{k}]$
	\begin{equation}\label{eqnantisymmetrizer}
	\mathsf{A}_{k}:={1\over k!}\sum_{\sigma\in \mathfrak{S}_{k}}\mathrm{sgn}(\sigma)\sigma\,.
	\end{equation}
	Define 	$	\mathfrak{d}_{k}:  \mathsf{A}_{k}R\rightarrow \mathsf{A}_{k+1}R$ via
			\begin{equation}\label{eqnringcomplexdintermsoftailshuffle}
		\mathfrak{d}_{k}=\mathsf{A}_{k+1}(\mathfrak{s}_{n}-\mathfrak{s}_{k})\,,\quad 0\leq k\leq n-2\,,\qquad 
		\mathfrak{d}_{n-1}=\mathsf{A}_{n}\,.
	\end{equation}
			Define 
		$d_{k}:  \mathsf{A}_{k}R\rightarrow \mathsf{A}_{k+1}R$ via
		\begin{equation}\label{eqnringcomplexdintermsoftailDemazuer}
			d_{k}=\mathsf{A}_{k+1}(\nabla_{n}-\nabla_{k})\,,\quad 0\leq k\leq n-2\,,\qquad 
			d_{n-1}=\mathsf{A}_{n}\,.
		\end{equation}
	\end{dfn}

Concretely, one has 
\[
\mathsf{A}_{k}R=\{f\in R~|\sigma f=\mathrm{sgn}(\sigma)f~\text{for any}~\sigma\in \mathfrak{S}_{k}\}\subseteq R\,.
\]	
It follows that 
\begin{equation}\label{eqnAkRasRSk}
	\mathsf{A}_{k}R=R^{\mathfrak{S}_{k}}\Delta_{k}\,,\quad 
	\Delta_{k}:=\prod_{1\leq i< j\leq k}(x_{i}-x_{j})\,,
\end{equation}
where
\begin{equation}\label{eqnRSkpresentation}
	R^{\mathfrak{S}_{k}}=\mathbb{C}[\mathsf{e}_{1}(x_{1},\cdots, x_{k}),\cdots, \mathsf{e}_{k}(x_{1},\cdots, x_{k}),x_{k+1},\cdots, x_{n}]\,,\quad 0\leq k\leq n-1\,.
\end{equation}

	\begin{lem}\label{lemAkRasafreeRGmodule}
	For each $k$, $	\mathsf{A}_{k}R$ is a finitely generated, free $R^{\mathfrak S_n}$-module, with rank $n!/k!$.
\end{lem}
\begin{proof}
	As a submodule of the  Noetherian $R^{\mathfrak S_n}$-module $R$,
	$\mathsf{A}_{k}R$ is a finitely generated $R^{\mathfrak S_n}$-module.
	Note that $\sA_k^2 = \sA_k$ and $\sA_{k}$ is $R^{\fS_k}$-linear (hence $R^{\fS_n}$-linear), so $R= \mathsf{A}_{k}R \oplus \ker \sA_k|_R $ as $R^{\fS_n}$-modules. Since $R$ is a free $R^{\mathfrak S_n}$-module, $\mathsf{A}_{k}R$ is  projective and therefore free by Theorem~\ref{thm:quillen-suslin}.
	From \eqref{eqnAkRasRSk}, we obtain the claim on its rank. 
\end{proof}

One has the following result on the resolution of $ \ker (\mathfrak{s}_{n} h_{0}^{-1}|_{R})$, whose proof is relegated to Appendix 	\ref{secresolutionofkernel} below.
\begin{thm}
	\label{thmresolutionofkerFay} Let the notation be as above.
	\begin{enumerate}[(i).]
		
		\item 
				The following sequence of graded $R^{\fS_n}$-modules is exact
	\[
0\rightarrow \ker  (\mathfrak{s}_{R})
\rightarrow \mathsf{A}_{0}R\xrightarrow{\mathfrak{d}_{0}} \mathsf{A}_{1}R\xrightarrow{\mathfrak{d}_{1}}\cdots 
\mathsf{A}_{n-1}R\xrightarrow{\mathfrak{d}_{n-1}} \mathsf{A}_{n}R\rightarrow 0\,,
\]
where each $\mathfrak{d}_{k},0\leq k\leq n-1$ has degree $0$.
		\item 

	The following sequence of graded $R^{\fS_n}$-modules is exact
	\[
	0\rightarrow \ker (\mathfrak{s}_{n} h_{0}^{-1}|_{R})
	\rightarrow \mathsf{A}_{0}R\xrightarrow{d_{0}} \mathsf{A}_{1}R\xrightarrow{d_{1}}\cdots 
	\mathsf{A}_{n-1}R\xrightarrow{d_{n-1}} \mathsf{A}_{n}R\rightarrow 0\,,
	\]		
	where each $d_{k},0\leq k\leq n-2$ has degree $-1$ while $d_{n-1}$ has degree $0$.
	\item 
		For $1\leq p\leq n-1$, one has the following short exact sequence (recall $t_p=x_p-x_{p+1}$)
	\[
	0\rightarrow \ker (h_{p}\mathfrak{s}_{n}h_{p}^{-1}|_{R})
	\xrightarrow{\cdot t_{p}} 
	\ker(	h_{p-1}\mathfrak{s}_{n}h_{p-1}^{-1}|_{R})
	\xrightarrow{/(t_{p})} 
	\ker \left(\mathfrak{s}_{p-1}: R/(t_{p})\rightarrow R/(t_{p})\right)
	\rightarrow 0\,.
	\]
		\end{enumerate}
\end{thm}

\subsection{Hilbert series}

We now discuss the Hilbert series of $\ker (\mathfrak{s}_{n}h_{0}^{-1}|_{R})$.

\begin{cor}
	\label{corHilbertseriesofFay}
	Let the notation be as above. Set $	(q;q)_{n}=\prod_{i=1}^{n}(1-q^{i})$.
	\begin{enumerate}[(i).]
		\item 
	
		One has 
			\[
		\mathrm{Hilb}( 	\ker  \mathfrak{s}_{R} ;q )
		={d_{n}(q)\over  (q;q)_{n}}\,.
		\]
\item 
	One has
	\[
\mathrm{Hilb}( 	\ker\mathrm{Fay};q )
	= q^{-n}{d_{n}(q)\over  (q;q)_{n}}\,.
	\]
		\end{enumerate}
\end{cor}

\begin{proof}
		\begin{enumerate}[(i).]
			
			\item
			This has been proved in Lemma  \ref{lemHilbertseriesofkersR} (ii). Here we give a more direct proof.
			
				By Theorem 	\ref{thmresolutionofkerFay}, one has 
			\begin{equation}\label{eqnHilbertseriesofkersRfromEuler}
			\mathrm{Hilb}(\ker  \mathfrak{s}_{R};q)
			=\sum_{k=0}^{n} (-1)^{k}	\mathrm{Hilb}(\mathsf{A}_{k}R;q )\,.
			\end{equation}
			Here we have used the fact that $\deg \mathfrak{d}_{k}=0,0\leq k\leq n-1$ by \eqref{eqnringcomplexdintermsoftailshuffle}.
		We now use the fact $\mathsf{A}_{k}R=R^{\mathfrak{S}_{k}}\Delta_{k}$ in \eqref{eqnAkRasRSk} and the presentation in \eqref{eqnRSkpresentation}  to compute the summands.
		We then have
		\[
		\mathrm{Hilb}(\mathsf{A}_{k}R;q )={q^{\deg \Delta_{k}}\over (q;q)_{k}}{1\over (1-q)^{n-k}}\,.
		\]
		It follows that 
		\[
		\mathrm{Hilb}(\ker \mathfrak{s}_{R};q)
		=\sum_{k=0}^{n} (-1)^{k}	{q^{k\choose 2}\over (q;q)_{k}}{1\over (1-q)^{n-k}}\,.
		\]
			The desired result then follows from
		Gessel's formula \eqref{eqnWachsformula}.
		\item 
		Recall that $\ker\mathrm{Fay}=h_{0}^{-1}\ker (\mathfrak{s}_{n} h_{0}^{-1}|_{R})$ and thus 
		$\mathrm{Hilb}( 	\ker\mathrm{Fay};q )=q^{-(n-1)}	\mathrm{Hilb}(\ker (\mathfrak{s}_{n} h_{0}^{-1}|_{R});q)$.
		By Theorem 	\ref{thmresolutionofkerFay}, one has 
		\[
		\mathrm{Hilb}(\ker (\mathfrak{s}_{n} h_{0}^{-1}|_{R});q)
		=\sum_{k=0}^{n-1} (-1)^{k}q^{k}	\mathrm{Hilb}(\mathsf{A}_{k}R;q )+  (-1)^{n}q^{n-1}\mathrm{Hilb}(\mathsf{A}_{n}R;q )\,,
		\]
			where the extra $q$-factors take into account the fact that $\deg d_{k}=-1,0\leq k\leq n-2$ and $\deg d_{n-1}=0$ by \eqref{eqnringcomplexdintermsoftailDemazuer}.
		As shown above, we have
			\[
			\mathrm{Hilb}(\mathsf{A}_{k}R;q )={q^{\deg \Delta_{k}}\over (q;q)_{k}}{1\over (1-q)^{n-k}}\,.
			\]
			It follows that 
			\[
			\mathrm{Hilb}(\ker (\mathfrak{s}_{n} h_{0}^{-1}|_{R});q)
			=\sum_{k=0}^{n-1} (-1)^{k}q^{k}	{q^{k\choose 2}\over (q;q)_{k}}{1\over (1-q)^{n-k}}+  (-1)^{n}q^{n-1}	{q^{n\choose 2}\over (q;q)_{n}}{1\over (1-q)^{n-n}}\,,
			\]
			
			Now set 
			\[
			f_{n,k}=(-1)^{k}	{q^{k\choose 2}\over (q;q)_{k}}{1\over (1-q)^{n-k}}\,,\quad 
			c_{k}=q^{k-1}-q^{-1}\,.
			\]
			Then 
			it is easy to check that  for $k\leq n-1$
			\begin{equation}\label{eqntelescopeidentityforHilbertFay}
				f_{n,k+1}=-{q^{k}(1-q)\over (1-q^{k+1})}f_{n,k}\,,\quad 
				(q^{k}-q^{-1})f_{n,k}=c_{k}f_{n,k}-c_{k+1}f_{n,k+1}\,.
			\end{equation}
			It follows by telescoping that 
			\begin{eqnarray*}
				\mathrm{Hilb}(\ker (\mathfrak{s}_{n} h_{0}^{-1}|_{R});q)&=&\sum_{k=0}^{n-1}q^{k} f_{n,k}+q^{n-1}f_{n,n}\\
				&=&\sum_{k=0}^{n-1}(q^{k}-q^{-1})f_{n,k}+q^{n-1}f_{n,n}+\sum_{k=0}^{n-1}q^{-1}f_{n,k}\\
				&=& -c_{n}f_{n,n}+q^{n-1}f_{n,n}+\sum_{k=0}^{n-1}q^{-1}f_{n,k}\\
				&=& \sum_{k=0}^{n}q^{-1}f_{n,k}\,.
			\end{eqnarray*}
			The desired result then follows from Gessel's formula \eqref{eqnWachsformula}.	\end{enumerate}	
            \end{proof}
\begin{rem}
The short exact sequence in Theorem	\ref{thmresolutionofkerFay} (iii)
can also be used to compute	the Hilbert series of $\ker (\mathfrak{s}_{n} h_{k}^{-1}|_{R})$, in particular, that of $\ker (\mathfrak{s}_{n} h_{0}^{-1}|_{R})$.  However, more complicated identities involving $q$-derangement numbers are needed. See  Appendix 	\ref{subsection:Hilbertseriesforotherlattices} for more discussions.
\end{rem}

\section{Symmetry of the Fay operator and parity relation}
\label{secsymmetryofFay}

In what follows we focus on the Fay operator in \eqref{eqnFayoperatordefinition} 
	\begin{equation}
	\mathrm{Fay}=\mathfrak{s}_n|_{h_{0}^{-1}R}: h_{0}^{-1}R\rightarrow h_{0}^{-1}R\,.
\end{equation}
Here we invoke Lemma \ref{leminterpolationidentity} (i) to see $\Fay$ maps $h_{0}^{-1}R$ to $h_{0}^{-1}R$. We study more closely the descent condition \eqref{eqndescendedbasis} from $ \ker(\id_L \otimes \fs_{R_K} )$ to $\ker \mathrm{Fay}$.
For notational simplicity, we  denote $h=h_{0}$ in this part.

\subsection{Hidden symmetry}

\begin{lem}\label{lemdescenddoncondition}
	Let the notation be as above.
	\begin{enumerate}[(i).]
		\item Let $r\in R$. Then $h^{-1}r\in \ker \mathrm{Fay}$ if and only if there exists a sequence $a_{\sigma}\in R_{K},\sigma\in\mathfrak{D}_{n}$ such that
	\begin{equation}\label{eqndescenddoncondition1}
\sum_{\rho\in \mathfrak{S}_{n}} \rho(h^{-1}r)\rho=\sum_{\sigma\in \mathfrak{D}_{n}}a_{\sigma}\mathrm{D}_{\mathrm{cyc}}\sigma\,.
	\end{equation}	
		\item 
		 Let $r\in R$. Then $h^{-1}r\in \ker \mathrm{Fay}$ if and only if (recall Definition \ref{dfnGammarho})
		\begin{equation}\label{eqndescenddoncondition2}
		 \sum_{\rho:\,
		 	\sigma\in \Gamma_{\rho}} \rho(h^{-1}r)=0\,,\quad 
	 	\text{for any}~\sigma\in \mathfrak{S}_{n}\setminus \mathfrak{D}_{n}\,.
		\end{equation}	
		\end{enumerate}
\end{lem}
\begin{proof}
		\begin{enumerate}[(i).]
		\item  
        This follows from 
		 \eqref{eqndescendedbasis}, by taking $M=h^{-1}R$. 
				\item By Lemma \ref{lemrhointermsofDcycsigma},
		we see that the condition \eqref{eqndescenddoncondition1} is equivalent to 
		\begin{equation} 
		\sum_{\sigma\in \mathfrak{S}_{n}}(-1)^{n-\ell(\sigma)}\mathrm{D}_{\mathrm{cyc}}(\sigma)\sum_{\rho:\,
		\sigma\in \Gamma_{\rho}} \rho(h^{-1}r) =\sum_{\sigma\in \mathfrak{D}_{n}}a_{\sigma}\mathrm{D}_{\mathrm{cyc}}(\sigma)\,.
	\end{equation}	
	By Lemma \ref{lemDcycformula} (ii), this is equivalent to \eqref{eqndescenddoncondition2}.		
\end{enumerate}
	\end{proof}

By definition and \eqref{eqndfnofs}, one has
\begin{equation}\label{eqnkerFay}
	\ker \mathrm{Fay}=\{
	h^{-1}r\in h^{-1}R~|~\sum_{i=0}^{n-1}g_{i}(h^{-1}r)=0
	\}
	=
	\{
	h^{-1}r\in h^{-1}R~|~\sum_{\rho\in 1\shuffle 23\cdots n}\rho(h^{-1}r)=0
	\}\,.
\end{equation}	
Let us compare the descriptions of the kernel given in \eqref{eqnkerFay} and \eqref{eqndescenddoncondition2}.
We give a second check of the equivalence, which as a byproduct reveals the symmetry of the Fay operator.
To achieve that, we first make the following simple observations.
\begin{enumerate}[(a).]
	
	\item For the permutation $\sigma=\sigma_{1}\sigma_{2}\cdots \sigma_{\ell}$, 
	the condition $\sigma\in \Gamma_{\rho}$ in Definition \ref{dfnGammarho} is equivalent to 
	\begin{equation}\label{eqnGammarhoequivalentdfn}
	\rho\in \sigma_{1}^{t}\shuffle \sigma_{2}^{t}\shuffle\cdots \shuffle \sigma_{\ell}^{t}\,.
	\end{equation}
	\item For any $\sigma,\sigma'$ that have the same cycle type and any $\fS_n$-representation $M$,
	one has 
	\begin{equation} \label{eqnFayonlydependsontype}
\ker(	\sum_{\rho:\,
		\sigma\in \Gamma_{\rho}} \rho 
	)|_M=\ker(	\sum_{\rho:\,
		\sigma'\in \Gamma_{\rho}} \rho
	)|_M\,.
	\end{equation}
    Indeed, 
	since
	the shuffle product $\shuffle$ is commutative, we may reorder the blocks of $\sigma,\sigma'$ so that the corresponding blocks have the same sizes.
	Then one finds a permutation $\tau\in \fS_n$ (not just an element in $\mathbb{Z}[\mathfrak{S}_{n}])$ that maps blocks of $\sigma$ to blocks of $\sigma'$.
	This gives 
	\begin{equation} \label{eqnleftGaloissymmetry}
	\sum_{\rho:\,
		\sigma'\in \Gamma_{\rho}}\rho=\tau  \sum_{\rho:\,
		\sigma\in \Gamma_{\rho}}\rho\in \mathbb{Z}[G]\,.
	\end{equation}
  	Since the left action by $\tau$ is an isomorphism, the identity \eqref{eqnFayonlydependsontype} follows.
\end{enumerate}

Now take $\sigma=(1)(23\cdots n)\in \mathfrak{S}_{n}\setminus \mathfrak{D}_{n}$ in \eqref{eqndescenddoncondition2}, then by 
\eqref{eqnFayonlydependsontype}, one has 
\[
\ker(	\sum_{\rho:\,
	\sigma\in \Gamma_{\rho}} \rho
)|_{h^{-1}R}=\ker (\sum_{\rho\in 1\shuffle 23\cdots n}\rho)|_{h^{-1}R}\,.
\]
Thus \eqref{eqndescenddoncondition2} implies $h^{-1}r \in \ker \Fay $ by \eqref{eqnkerFay}.
Conversely, for any $\sigma=\sigma_{1}\cdots\sigma_{\ell}\in \mathfrak{S}_{n}\setminus \mathfrak{D}_{n}$, there must exist a block, say $\sigma_{k_{0}}$, whose size is $1$. 
Then by \eqref{eqnGammarhoequivalentdfn} and the associativity and commutativity of $\shuffle$, one has 
\[
	\sum_{\rho:\,
	\rho\in   \shuffle_{k} \sigma_{k}^{t}}\rho
=	\sum_{\rho:\,
	\rho \in  \sigma_{k_{0}}^{t}\shuffle(\shuffle_{k\neq k_{0}} \sigma_{k}^{t})}\rho\,.
\]
Each summand $w$ in the expansion of $ \shuffle_{k\neq k_{0}} \sigma_{k}^{t}$ gives a length-$(n-1)$ injective word.
Therefore $\sigma_{k_{0}}^{t}\shuffle w$ has the same type as $1\shuffle 23\cdots n$.
Again by \eqref{eqnFayonlydependsontype}, one sees that $h^{-1}r \in \ker \Fay $ implies \eqref{eqndescenddoncondition2}.

\subsection{Parity relation}

By comparison with \eqref{eqnleftGaloissymmetry},
it is natural to ask about the existence of $ \tau,\tau'\in \mathfrak{S}_{n}$
such that 
	\begin{equation} \label{eqnrightGaloissymmetry}
	\tau \sum_{\rho \in 1\shuffle 23\cdots n}\rho= \left( \sum_{\rho \in 1\shuffle 23\cdots n}\rho\right) \tau'\,.
\end{equation}
This would then imply that $\ker \fs_{R_{K}}$ is acted on by $\tau'$.

An easy computation gives the following result.
\begin{lem}\label{lemrightGaloissymmetry}
Let the notation be as above. Then 
for $n\geq 3$, either $\tau'=\mathrm{id}, \tau=\mathrm{id}$, or $\tau'=n (n-1)\cdots 21$ and 
$\tau=1 n (n-1)\cdots 32$.
\end{lem}
\begin{proof}
It is direct to show that for  $n\geq 3$ (here the notation $k^{m}$ represents that $k$ appears $m$ times)
\begin{eqnarray*}
\big\{\rho(k)~|~ \rho \in 1\shuffle 23\cdots n\big\}
=\begin{cases}
\{1,2^{n-1}\}	\,,\quad \text{if}~k=1\,,\\
\{1,k^{k-1}, (k+1)^{n-k}\}	\,,\quad \text{if}~2\leq k\leq n-1\,,\\
\{1, n^{n-1}\}	\,,\quad \text{if}~k=n\,.
\end{cases}
\end{eqnarray*}
Examining the multiplicities in the multi-sets of the left hand side of \eqref{eqnrightGaloissymmetry}, one sees 
that $\{\tau'(i),\tau'(n+1-i)\}= \{i,n+1-i\}$, $i=1,2,\dots, n$.

If $\tau'(1)=1,\tau'(n)=n$, considering the action of \eqref{eqnrightGaloissymmetry} on $1$, we get $\tau(1)=1,\tau(2)=2$. Assume we have $\tau(1) = 1, \dots, \tau (k+1)=k+1$, $\tau'(1)=1,\dots, \tau'(k)=k$, with $k+1<n$. Consider the action of \eqref{eqnrightGaloissymmetry} on $k+1$. On left hand side, we get $\{1, (k+1)^k, \tau(k+2)^{n-k-1} \}.$ On the right hand side the two entries greater than $1$ are consecutive. 
Note that $\tau (k+2) \geq k+2 $, it must be equal to $k+2$, and $\tau'(k+1) = k+1. $ By induction, we get $\tau =\tau' = \id.  $


If $\tau'(1)=n,\tau'(n)=1$, one can similarly prove by induction that $\tau'=n (n-1)\cdots 21$ and 
$\tau=1 n (n-1)\cdots 32$.
\end{proof}

\begin{dfn} \label{dfnparityrelation}
	Denote the longest permutation in $\mathfrak{S}_{n}$ by $\widetilde{\omega}_{0}:=n (n-1)\cdots 21$. 
We say $f\in h^{-1}R$ satisfies the parity relation if (see Appendix \ref{secparityrelationappendix})
\[
f(x_{n},\cdots ,x_{1})+(-1)^{n}f(x_{1},\cdots ,x_{n})=0\,.
\]
That is, $\widetilde{\omega}_{0}(f)=(-1)^{n-1}f$.
\end{dfn}
\begin{rem}
	Interestingly, $\widetilde{\omega}_{0}=g_{n-1}\cdots g_{2}g_{1}$.
Lemma 
\ref{lemrightGaloissymmetry} then implies that $\widetilde{\omega}_{0}$ is a symmetry on $\ker \fs_{R_{K}}$.
The parity relation on $f\in R_{K}$ is a particular instance of this symmetry.
\end{rem}

We next study  the space 
\begin{equation}\label{eqnFayandparityspace}
\ker_{\mu} (\mathfrak{s}_n h^{-1}|_{R}):=
\ker (\mathfrak{s}_n h^{-1}|_{R})\cap \ker \left(\widetilde{\omega}_{0}-\mu\right)\,,\quad \mu\in \{\pm 1\}\,.
 \end{equation}	
Since $\widetilde{\omega}_{0}(h)=(-1)^{n-1}h$, Lemma \ref{lemrightGaloissymmetry} shows that 
$\ker (\mathfrak{s}_n h^{-1})$ is stable under the action of the involution $\widetilde{\omega}_{0}$ and thus one has 
\begin{equation}\label{eqnkerFaydecomposition}
\ker(\mathfrak{s}_n h^{-1}|_{R})=\bigoplus_{\mu\in \{\pm 1\}}\ker_{\mu} (\mathfrak{s}_n h^{-1}|_{R}) \,.
\end{equation}
	
\begin{prop}\label{proplineariedFayandparityfreeness}
	Let the notation be as above. 
	\begin{enumerate}[(i).]	
			\item The space $\ker_{\mu} (\mathfrak{s}_n h^{-1}|_{R})$ is a finitely generated free $R^{\mathfrak S_n}$-module.
	\item One has
\[
\mathrm{Hilb}\Big(\ker_{\mu} (\mathfrak{s}_n h^{-1}|_{R}) ;q\Big)=
{1\over 2}\Big(\mathrm{Hilb}(\ker (\mathfrak{s}_n h^{-1}|_{R});q)+\mu	\mathrm{Tr}(\widetilde{\omega}_{0}|	\ker(\mathfrak{s}_n h^{-1}|_{R});q )
\Big)\,.
\]
	\end{enumerate}

\end{prop}
\begin{proof}
		\begin{enumerate}[(i).]
		
				\item 
			The finite generation property follows from the fact that it is a submodule of the Noetherian $R^{\mathfrak S_n}$-module $h^{-1}R\cong R$.	
            By \eqref{eqnkerFaydecomposition}, $\ker_{\mu} (\mathfrak{s}_n h^{-1}|_{R})$ is a direct summand of the free $R^{\mathfrak S_n}$-module $\ker (\mathfrak{s}_n h^{-1}|_{R})$, thus projective and free by Theorem~\ref{thm:quillen-suslin}.
			\item 	
By \eqref{eqnkerFaydecomposition},
 the graded trace satisfies 
	\begin{eqnarray*}
		\mathrm{Tr}(\widetilde{\omega}_{0}|\ker  (\mathfrak{s}_n h^{-1}|_R);q )&:=&\sum_{d\geq 0}
	\mathrm{Tr}(\widetilde{\omega}_{0}|	\ker (\mathfrak{s}_n h^{-1}|_{R_d}) )q^{d}\\
	&=&\mathrm{Hilb}(\ker_{+1}  (\mathfrak{s}_n h^{-1}|_{R}); q)-\mathrm{Hilb}(\ker_{-1}  (\mathfrak{s}_n h^{-1}|_{R}); q)\,.
	\end{eqnarray*}
Combining this trace identity with the relation
\[
\mathrm{Hilb}(\ker  (\mathfrak{s}_n h^{-1}|_{R}); q)=
\mathrm{Hilb}(\ker_{+1}  (\mathfrak{s}_n h^{-1}|_{R}); q)
+\mathrm{Hilb}(\ker_{-1}  (\mathfrak{s}_n h^{-1}|_{R}); q)\,,
\]
we immediately obtain the desired claim.
		\end{enumerate}
\end{proof}

We next compute the Hilbert series of the space \eqref{eqnFayandparityspace} above. 
The idea is to construct a $\widetilde{\omega}_{0}$-equivariant version of the resolution of  $\ker(\mathfrak{s}_n h^{-1}|_{R})$ given in 
Theorem	\ref{thmresolutionofkerFay} 
 and then use the Lefschetz identity to compute $\mathrm{Tr}(\widetilde{\omega}_{0}|	\ker(\mathfrak{s}_n h^{-1}|_{R});q )$.

\begin{dfn}
	\label{dfnequivariantresolutionofkerFay}
Define $i_{k}\in \mathfrak{S}_{n}$ to be the tail version of $\widetilde{\omega}_{0}$ given by (in one-line notation) 
		\begin{equation}\label{eqnikinresolutionofkerFay}
	i_{k}=12...k\, n (n-1)...(k+2)(k+1)\,,\quad 0\leq k\leq n\,,
		\end{equation}
	and $\iota_{k}=(-1)^{k}i_{k}\in \mathbb{Z}[\mathfrak{S}_{n}]$ for $0\leq k\leq n-1$, $\iota_{n}=(-1)^{n-1}\in\Z[\fS_n]$.
\end{dfn}

\begin{lem}
	\label{lemequivariantresolutionofkerFay}	
	The complex $( \mathsf{A}_{\bullet}R, d,\iota)$ is a resolution of $(\ker (\mathfrak{s}_n h^{-1}|_{R}),\widetilde{\omega}_{0})$.
	\end{lem}
\begin{proof}
Due to Theorem	\ref{thmresolutionofkerFay}, we only need to 
	 check the equivariance, that is,
\begin{equation}\label{eqnequivarianceofdandw0}
	 d_{k}\iota_{k}=\iota_{k+1}d_{k} \,,\qquad 0\leq k\leq n-1\,,
	 \end{equation}
and $\iota_0|_{ \ker (\mathfrak{s}_n h^{-1}|_{R} )} =  \widetilde{\omega}_{0} $. The latter follows by definition. 
	Direct computations give 
	\[
	s_{i}i_{k}=i_{k}s_{n+k-i}\,,\quad 
	\partial_{s_{i}}i_{k}=-i_{k}\partial_{s_{n+k-i}}\,,\quad   k+1\leq i\leq n-1\,,
	\]
	and (recall that $\iota_{n-1}=\iota_{n}=(-1)^{n-1}$)
	\[
	g_{n+k-j-1}i_{k}=i_{k+1}g_{j-1}s_{j}\,,\quad k+1\leq j\leq n-1\,.
	\]
It follows that 
\begin{eqnarray*}
\sum_{i=k+1}^{n-1}g_{i-1}\partial_{s_{i}} i_{k}
=-\sum_{i=k+1}^{n-1}g_{i-1} i_{k}\partial_{s_{n+k-i}}
=-i_{k+1}\sum_{j=k+1}^{n-1}g_{j-1}s_{j} \partial_{s_{j}}=-i_{k+1}\sum_{j=k+1}^{n-1}g_{j-1}  \partial_{s_{j}}\,.
\end{eqnarray*}
Since $i_{k+1}$ commutes with $\mathsf{A}_{k+1}$ for $0\leq k\leq n-1$, the desired relation follows.
\end{proof}

We next compute the Hilbert series of the space $\ker_{\mu} (\mathfrak{s}_n h^{-1}|_{R})$ using Proposition \ref{proplineariedFayandparityfreeness} ii) and Lemma 	\ref{lemequivariantresolutionofkerFay} as follows.

\begin{cor}
	\label{corHilbertseriesofFayparity}
	Let the notation be as above.
	\begin{enumerate}[(i)]
		\item 
One has
	\[
	\mathrm{Tr}(\widetilde{\omega}_{0}|	\ker (\mathfrak{s}_n h^{-1}|_{R});q )
	=\sum_{k=0}^{n-1}  q^{{k+1\choose 2}}{1\over (q;q)_{k}}{1\over (1-q)^{\lceil {n-k\over 2} \rceil} }{1\over (1+q)^{\lfloor {n-k\over 2} \rfloor} }- q^{{n+1\choose 2}-1}{1\over (q;q)_{n}}\,.
	\]
	\item 
	Furthermore, one has 
	\[
		\mathrm{Tr}(\widetilde{\omega}_{0}|	\ker (\mathfrak{s}_n h^{-1}|_{R});q )
	= (-1)^{n-1}  q^{-1} {\bar{d}_{n}(q)\over (q;q)_{n}}\,.
	\]
	In particular,
	\[
	\mathrm{Hilb}\Big(\ker_{\mu} (\mathfrak{s}_n h^{-1}|_{R}) ;q\Big)=
	{q^{-1}\over (q;q)_{n}} {d_{n}(q)+(-1)^{n-1} \mu\bar{d}_{n}(q) \over 2}\,.
	\]
	
		\end{enumerate}
\end{cor}

\begin{proof}
		\begin{enumerate}[(i)]
		\item 
Applying Lemma \ref{lemequivariantresolutionofkerFay}
 and the Lefschetz identity, we obtain  
	\[
\mathrm{Tr}(\widetilde{\omega}_{0}|	\ker (\mathfrak{s}_n h^{-1}|_{R});q )
=\sum_{k=0}^{n-1} (-1)^{k}q^{k}\mathrm{Tr}(\iota_{k}|\mathsf{A}_{k}R;q )+  (-1)^{n}q^{n-1}\mathrm{Tr}(\iota_{n}|\mathsf{A}_{n}R;q )\,,
\]
where the extra $q$-factors take into account the fact that $\deg d_{k}=-1,0\leq k\leq n-2$ and $\deg d_{n-1}=0$.
	We again use the fact $\mathsf{A}_{k}R=R^{\mathfrak{S}_{k}}\Delta_{k}$ in \eqref{eqnAkRasRSk} and the presentation in \eqref{eqnRSkpresentation}  to compute the summands.
Using $i_{k}\Delta_{k}=\Delta_{k}$, we have
\[
 (-1)^{k}\mathrm{Tr}(\iota_{k}|\mathsf{A}_{k}R;q )={q^{\deg \Delta_{k}}\over (q;q)_{k}}\mathrm{Tr}(i_{k}|\mathbb{C}[x_{k+1},\cdots, x_{n}];q )\,,\quad 1\leq k\leq n-1\,.
\]
Split the vector space $\oplus_{i=k+1}^{n}\mathbb{C}x_{i}$ into the $\pm 1$-eigenspaces of $i_{k}$ and take the symmetric algebra, we obtain
\[
\mathrm{Tr}(i_{k}|\mathbb{C}[x_{k+1},\cdots, x_{n}];q )
={1\over (1-q)^{\lceil {n-k\over 2} \rceil} }{1\over (1+q)^{\lfloor {n-k\over 2} \rfloor} }
\,.
\]
For $k=n$, one has $\iota_{n}=\varepsilon_{n}:= (-1)^{n-1} $, which leads to an additional minus sign. Combining, 
we obtain the desired relation.

\item We use the telescoping argument as in  Corollary \ref{corHilbertseriesofFay} (ii).
	Set 
\[
f_{n,k}(q):={q^{k\choose 2}\over (q;q)_{k}}	{1\over (1-q)^{\lceil {n-k\over 2} \rceil} }{1\over (1+q)^{\lfloor {n-k\over 2} \rfloor} }={q^{k\choose 2}\over (q;q)_{k}}	{1\over (1-q)^{n-k} }\left({1-q\over 1+q}\right)^{\lfloor {n-k\over 2} \rfloor} \,.
\]
The relation in (i) then reads
\[
\mathrm{Tr}(\widetilde{\omega}_{0}|	\ker (\mathfrak{s}_n h^{-1}|_{R});q )
=\sum_{k=0}^{n-1}  q^{k}f_{n,k}(q)- q^{n-1} f_{n,n}\,.
\]
It is direct to see the recurrence
\[
(1-q^{k+1})\cdot f_{n,k+1}=q^{k}(1+(-1)^{n-k}q)\cdot f_{n,k} \,.
\]
It follows that
\[
q^{k}f_{n,k}=(-1)^{k}\varepsilon_{n}(q^{k}-1)q^{-1}f_{n,k}
-(-1)^{k+1}\varepsilon_{n}(q^{k+1}-1)q^{-1}f_{n,k+1}+
(-1)^{k}\varepsilon_{n} q^{-1}f_{n,k}\,.
\]
By telescoping, one obtains 
\[
\mathrm{Tr}(\widetilde{\omega}_{0}|	\ker (\mathfrak{s}_n h^{-1}|_{R});q )
= (-1)^{n-1}  q^{-1}\sum_{k=0}^{n }  (-1)^{k}f_{n,k}\,.
\]
Applying \eqref{eqnJZformula}, this gives 
\[
\mathrm{Tr}(\widetilde{\omega}_{0}|\ker (\mathfrak{s}_n h^{-1}|_{R});q )=(-1)^{n-1}  q^{-1} {\bar{d}_{n}(q)\over (q;q)_{n}}\,.
\]
The desired claim then follows by combining Corollary \ref{corHilbertseriesofFay} and 
Proposition \ref{proplineariedFayandparityfreeness} (ii).
	\end{enumerate}
\end{proof}

Instead of constructing the $\widetilde{\omega}_{0}$-equivariant resolution of $\ker(\mathfrak s_nh^{-1}|_R)$, one can also directly work out 
a resolution of 
$\ker_{\mu} (\mathfrak{s}_n h^{-1}|_{R})$
as follows.
\begin{cor}\label{eqnresolutionofkerFayparity}
Define
\[
\mathsf{A}_{k,\mu}R=\ker (\iota_{k}  -\mu)\subseteq \mathsf{A}_{k}R\,,\quad 
0\leq k\leq n\,.
\]
Then for any $k$, the space $ \mathsf{A}_{k,\mu}R$ is a graded free $R^{\mathfrak S_n}$-module.
Furthermore, 
$(\mathsf{A}_{\bullet,\mu}R,d|_{\mathsf{A}_{\bullet,\mu}R})$ is a resolution of $\ker_{\mu} (\mathfrak{s} h^{-1}|_{R})$.
\end{cor}
\begin{proof}
The proof of freeness is similar to that of  Proposition \ref{proplineariedFayandparityfreeness} (i). By \eqref{eqnequivarianceofdandw0}, we see that $(\mathsf{A}_{\bullet,\mu}R,d)$ forms a complex.
We now prove its exactness. 
Suppose $y\in \ker (d_{k}:\mathsf{A}_{k,\mu}R\rightarrow \mathsf{A}_{k+1,\mu}R)$ for $k\geq 1$, that is $y\in \mathsf{A}_{k}R$ satisfies $d_{k}y=0$ and $\iota_{k}y=\mu y$.
By $d_{k}y=0$ and 
the exactness of $(\mathsf{A}_{\bullet}R,d)$, we see that there exists $x\in \mathsf{A}_{k-1}R$ such that 
$
y=d_{k-1}x
$.
Now set 
\[
\tilde{x}={1\over 2}(x+\mu \iota_{k-1} x)\,.
\]
Then it is direct to check  $\tilde{x}\in \mathsf{A}_{k-1,\mu}R$. Furthermore by \eqref{eqnequivarianceofdandw0}  and the relation $\iota_{k}y=\mu y$, one has
\[
d_{k-1}\tilde{x}={1\over 2}(y+\mu d_{k-1}\iota_{k-1}x)={1\over 2}(y+\mu \iota_{k}d_{k-1}x)
={1\over 2}(y+\mu \iota_{k}y)=y\,.
\]
This proves the exactness at $k$ with $1\leq k\leq n$.
Similarly, one can prove the desired relation at $k=0$.
\end{proof}

\section{Restriction to hyperplane}
\label{secrestrictiontoreflectionrepresentation}

Let $W=\oplus_{i=1}^{n-1}\mathbb{C}t_{i}$ and $S=\mathrm{Sym}W$. 
One then has the decomposition into irreducible $\mathfrak S_n$-representations
\begin{equation}\label{eqnSymWassub}
	V=W\oplus \mathbb{C}\mathsf{e}_{1}\,,
\end{equation}
with $W$ given by the reflection representation of $\mathfrak S_n$.
This implies that as graded $\mathfrak S_n$-algebras
\begin{equation}\label{eqnfactorizationofR}
	R=\mathrm{Sym}{V}\cong \mathrm{Sym}W\otimes \mathrm{Sym}(\mathbb{C}\mathsf{e}_{1})
	=S \otimes \mathbb{C}[\mathsf{e}_{1}]\,.
\end{equation}
It also implies that $R$ is equipped with an extra grading  given by the degree in $\mathsf{e}_{1}$.
\begin{equation}\label{eqnSymWG}
	R^{\mathfrak S_n}=S^{\mathfrak S_n}  \otimes_{\mathbb{C}} \mathbb{C}[\mathsf{e}_{1}] \,.
\end{equation}
In particular, one has 
\begin{equation}\label{eqnHilbertseriesofSymWG}
	\mathrm{Hilb}(S^{\mathfrak S_n};q)=\mathrm{Hilb}(R^{\mathfrak S_n};q)/\mathrm{Hilb}(\mathbb{C}[\mathsf{e}_{1}];q)=(1-q)\mathrm{Hilb}(R^{\mathfrak S_n};q)\,.
\end{equation}
From \eqref{eqnfactorizationofR} and \eqref{eqnSymWG}, we see that
$R^{\mathfrak S_n}_{+}R=(\mathsf{e}_{1},S^{\mathfrak S_n}_{+} )R$. Therefore,  as graded $\mathfrak S_n$-algebras,
\[
R/R^{\mathfrak S_n}_{+}R\cong  S/S^{\mathfrak S_n}_{+}S\,.
\]
That is, the coinvariant algebra for $S=\mathrm{Sym}W$ is the same as the one for $R=\mathrm{Sym}V$.
Taking the quotient  of the graded $R^{\mathfrak S_n}$- and $\mathfrak S_n$-module isomorphism $R\cong R^{\mathfrak S_n}\otimes_{\mathbb{C}}C$ in \eqref{eqnharmonicdecomposition} by the ideal $(\mathsf{e}_{1})$, one obtains from \eqref{eqnfactorizationofR} and \eqref{eqnSymWG} that
\begin{equation}\label{eqnSCTforSymW}
	S\cong S^{\mathfrak S_n}\otimes_{\mathbb{C}}C\,.
\end{equation}

\begin{cor}\label{corformulaforHilbertseriesdeltarestriction}
	Let the notation be as above.
	\begin{enumerate}[(i).]
		
		\item 
		Lemma  \ref{lemHilbertseriesofkersR} holds with $S$ in place of $R$.
		That is, the space $\ker	\fs_n|_{S}$ is a free $ S^{\mathfrak S_n}$-module of rank $!n$ and 
		\[
		\mathrm{Hilb}\left(\ker	\fs_n|_{S};q\right)= ( 1-q){d_{n}(q)\over (q;q)_{n}}\,.
		\]
		\item 
		
		Theorem	\ref{thmfreenessofkernel}, Theorem 	\ref{thmresolutionofkerFay} and Corollary	\ref{corHilbertseriesofFay}  hold with $S$ in place of $R$ and the resulting Hilbert series multiplied by $(1-q)$. 
		In particular,
		\[
		\mathrm{Hilb}\left(	\ker (\fs_n h^{-1})|_{S};q\right)=q^{-1}( 1-q){d_{n}(q)\over (q;q)_{n}}\,.
		\]
		\item 
		Proposition \ref{proplineariedFayandparityfreeness}, Lemma 	\ref{lemequivariantresolutionofkerFay}, Corollary	\ref{corHilbertseriesofFayparity} and Corollary \ref{eqnresolutionofkerFayparity}  hold with $S$ in place of $R$ and the resulting Hilbert series multiplied by $(1-q)$. 
			In particular,
		\[
	\mathrm{Hilb}\Big(\ker_{\mu} (\fs_n h^{-1})|_{S} ;q\Big)=
	{q^{-1}(1-q)\over (q;q)_{n}} {d_{n}(q)+(-1)^{n-1} \mu\bar{d}_{n}(q) \over 2}\,.
	\]
	\end{enumerate}
\end{cor}

\begin{proof}
	\begin{enumerate}[(i).]
		\item By \eqref{eqnSCTforSymW} we see that
		Lemma \ref{lemHilbertseriesofkersR} generalizes directly to $S$. The claim on Hilbert series then follows by combining \eqref{eqnHilbertseriesofSymWG}.  
		\item 	The validity of Theorem	\ref{thmfreenessofkernel} again follows from  \eqref{eqnSCTforSymW}.

		By Lemma \ref{lemresolutionofkerd0}, applied to the $\mathbb{C}[\mathfrak{S}_{n}]$-module $M=S$, we see that 
		Theorem \ref{thmresolutionofkerFay} (i) holds.
        Since both $\partial_{s_{i}}$ and $g_{i-1}$ preserve $S$, we see that the operators $\nabla_{k},0\leq k\leq n-1$ preserve $S$ as well. The proofs of Theorem \ref{thmresolutionofkerFay} (ii), (iii), Corollary 	\ref{corHilbertseriesofFay}  then go through word by word.
		
\item Note that $\widetilde{\omega}_{0}(h)=(-1)^{n-1}h$ and that the $\mathbb{C}[\mathfrak{S}_{n}]$-module $S$ is stable under the action of $\widetilde{\omega}_{0}$. The proofs then repeat word by word.		
	\end{enumerate}
\end{proof}
\begin{rem}
	Alternatively, to prove the resolution of $\ker  (\fs_n h^{-1}|_{S})$ and its equivariant version, 
	one has the following simpler argument. 
	Observe that one has 
	\[
	\fs_n h^{-1}=\mathrm{id}_{\mathbb{C}[\mathsf{e}_{1}]}\otimes\fs_n h^{-1}|_{S}\,,\quad 
	\mathsf{A}_{k}R\cong \mathbb{C}[\mathsf{e}_{1}]\otimes_{\mathbb{C}}\mathsf{A}_{k}S\,,\quad 
	d_{k}=\mathrm{id}_{\mathbb{C}[\mathsf{e}_{1}]}\otimes d_{k}|_{S}\,.
	\]
	Thus the complex $\left(0\rightarrow \ker \fs_n h^{-1}|_R\rightarrow (\mathsf{A}_{\bullet}R, d)\right)$ coincides with 
	\[
	\mathbb{C}[\mathsf{e}_{1}]\otimes_{\mathbb{C}}
	\left(0\rightarrow \ker  (\fs_n h^{-1}|_{S} )\rightarrow
	(\mathsf{A}_{\bullet}S,  d|_{S})\right)\,.
	\]
	Since
	\[
	\mathbb{C}[\mathsf{e}_{1}]\otimes_{\mathbb{C}}H^{k}(\mathsf{A}_{\bullet}S,  d|_{S})=
	H^{k}(\mathsf{A}_{\bullet}R,  d)=0\,,\quad k\geq 1\,,
	\]
	and the functor $ \mathbb{C}[\mathsf{e}_{1}]\otimes_{\mathbb{C}}$ is faithful, we see that the complex $(\mathsf{A}_{\bullet}S,  d|_{S})$ is a resolution of $\ker  (\fs_n h_{0}^{-1}|_{S})$. The reasoning is similar for its $\widetilde{\omega}_{0}$-equivariant version.
	
\end{rem}

\section{Combining the linearized shuffle relation}
\label{seccombininglinearizedshuffle}

In this section, let $H=\mathfrak{S}_{N}$, with $N=n-1$. To distinguish elements in $\mathfrak S_n$ and $H$, we will write $\;\widetilde{}\;$ when referring to an element in $\mathfrak S_n$. For example, $\widetilde{\omega}_{0}= n (n-1)\cdots 21\in \mathfrak S_n, $ while $ \omega_0= N (N-1)\cdots 21\in H. $ Similarly, $\widetilde{g}_{i-1}= (12\dots i) \in \mathfrak S_n, \widetilde{\fs}_n = \sum_{i=1}^n \widetilde{g}_{i-1} \in \Z[\mathfrak S_n]. $

Consider the left action of $H$ on $S=\mathrm{Sym}W=\mathbb{C}[t_{1},\cdots, t_{N}]$ and $\widehat{S}:=\C[[t_1,\dots,t_N]] $ induced by permutation of variables.

\begin{dfn}
	\label{dfnHactionontm}
Define a left action of $H$ on $\N^N$ by
\begin{equation}\label{eqnHactiononm}  
	 \sigma \cdot m := (m_{\sigma^{-1}(1)}, m_{\sigma^{-1}(2)},\dots, m_{\sigma^{-1}(N)} ),\quad \sigma\in H, m \in \N^N .
	 \end{equation}
 Define also a right action of $H$ on $\C^{\mathbb{N}^{N}} $ by
\begin{equation}\label{eqnHactiononZm}  
	 \{Z_{m}\}_{m\in \mathbb{N}^{N}}\bullet \sigma := \{Z_{\sigma\cdot m} \}_{m\in \mathbb{N}^{N}}.  
		 \end{equation}
 \end{dfn}

Denote by $12\cdots r\shuffle (r+1)\cdots N\subseteq H$ the set of permutations satisfying 
\[
\sigma^{-1}(1)<\cdots \sigma^{-1}(r)\,,\quad 
\sigma^{-1}(r+1)<\cdots \sigma^{-1}(N)\,.
\]
Denote
\[
\mathrm{sh}_{r}:=\sum_{\sigma\in 12\cdots r\shuffle (r+1)\cdots N}\sigma^{-1}\in \C[H] \,,\quad 1\leq r\leq N\,.
\]
The linearized shuffle relation, obtained from the shuffle
product formula \cite[Equation~(1.5.6)]{Chen:1977}
modulo products, is the following relation
on the sequence $\{Z_m\}_{m\in\mathbb N^N}$:
\begin{equation}\label{eqnlinearizedshufflerelation}
	Z_{m}\bullet \mathrm{sh}_{r}=0\,,\quad 1\leq r\leq N-1\,.
\end{equation}
More explicitly,
\[
\sum_{\sigma\in 12\cdots r\shuffle (r+1)\cdots N}Z_{(m_{\sigma(1)},\cdots , m_{\sigma(N)})}=0\,,\quad 1\leq r\leq N-1\,.
\]

Similar to the linearized Fay relation, the linearized shuffle relation can be described on the generating series as follows.
For a  monomial of the form 
\[
t^{m}:=\prod_{i=1}^{N}t_{i}^{m_{i}}\,,
\] 
one has 
\begin{equation}
\sigma\cdot  t^{m}=\prod_{i}t_{\sigma(i)}^{m_{i}}=\prod_{i}t_{i}^{m_{\sigma^{-1}(i)}}=t^{\sigma\cdot m}\,.
\end{equation}
Consider the following generating series (see \eqref{eqndefinitionofgeneratingseriesofZm} in Appendix \ref{sec:fay-identity} for the origin of the factor $h$)
\begin{equation}
	hZ:=\sum_{m\in \mathbb{N}^{N}}Z_{m}t^{m}\in \widehat{S} \,.
\end{equation}
Viewing $\C[[t]]\cong  \C^{\mathbb{N}^{N}}  $, one has the induced right action of $H$ on $\C[[t]]$ via \eqref{eqnHactiononZm}. Under this action,
\[
(hZ)\bullet \sigma^{-1}
=\sum_{m}Z_{\sigma^{-1}\cdot m}t^{m}
=\sum_{m}Z_{m}t^{\sigma\cdot m}=\sigma\cdot (hZ)\,.
\]

It is well known that the linearized shuffle relation can be studied conveniently using the language of free Lie algebras.
Recall that  
the free associative algebra $\cu$ on the alphabet $\{X_{k}\}_{k\geq 0}$ is the 
 universal enveloping algebra of $\mathcal{L}=\mathrm{Lie}(\oplus_{k\geq 0}\mathbb{C}X_{k})$, 
 equipped with the grading by the length of words in the alphabet $\{X_{k}\}_{k\geq 0}$.
Let $\mathcal{L}_{N}=\mathcal{L}\cap \mathcal{U}_{N}$, and $\widehat{\mathcal{U}}=\mathbb{C}\llangle \{X_{k}\}_{k\geq 0}\rrangle$  be the space of noncommutative formal power series given as the usual completion of $\mathcal{U}$.
Consider the vector space isomorphism 
\begin{equation}\label{eqnidentificationtononcommutativeformalpowerseries}
	\Phi_{N}: \mathbb{C}[[t_{1},\cdots, t_{N}]]\xrightarrow{\cong} \widehat{\mathcal{U}}_{N}\,,\quad 
t^{m}\mapsto X_{m_{1}}\cdots X_{m_{N}}\,.
\end{equation}

One can now transport the left and right $H$-actions via $\Phi_{N}$ to $\widehat{\mathcal{U}}_{N}$.
By Ree's shuffle characterization and the Dynkin--Specht--Wever
criterion \cite[Theorems~2.2 and~2.3]{Ree:1958},
the linearized shuffle relation
\eqref{eqnlinearizedshufflerelation} is equivalent to
\begin{equation}\label{eqnDSWrelationonY}
(\gamma-1)\Phi_{N}(hZ)=0\,,
\end{equation}
where 
\[
\gamma:={1\over N}(1-g_{N-1})(1-g_{N-2})\cdots (1-g_{1})
\]
is the normalized Dynkin--Specht--Wever operator satisfying 
\begin{equation}
\gamma^{2}=\gamma\,.
\end{equation}
This gives the following classical result regarding the corresponding operator $\gamma\in \mathrm{End}_{S^{H}}(S)$.
\begin{lem}
	\label{lemfactsonlinearizedshuffle}
	Let the notation be as above.
\begin{enumerate}[(i)]
    \item One has \[\Hilb (\cl_N ; q) =  {1\over N}\sum_{k|N}{\mu(k)\over (1-q^{k})^{N\over k}}\,,\]
where \(\mu\) is the classical M\"obius function.
    \item One has \[
\mathrm{Hilb}(\ker (\gamma-1);q )=\mathrm{Hilb}(\gamma(S) ;q)={1\over N}\sum_{k|N}{\mu(k)\over (1-q^{k})^{N\over k}}\,.
\]
\end{enumerate}
\end{lem}
\begin{proof}
    \begin{enumerate}[(i)]
        \item This follows from \cite[Theorem~8.3]{Reutenauer:93}.
        \item This follows from (i) and that $\ker (\gamma-1)= \gamma(S)=\Phi_{N}^{-1}(\mathcal{L}_{N})$.
    \end{enumerate}
\end{proof}

The next step is to study the joint kernel of linearized Fay, parity, and linearized shuffle, based on the results on the kernel space of linearized Fay given in Corollary
\ref{corformulaforHilbertseriesdeltarestriction}
and linearized shuffle given in Lemma \ref{lemfactsonlinearizedshuffle} above.

We are unable to obtain the Hilbert series for general $n$ so far, and 
shall return to this problem in a future investigation.
In what follows, we provide some preliminary discussions and examples.

\begin{dfn}
	\label{dfnjointkernelspace}
	Let the notation be as above.
	Define 
	\begin{equation}
	K_{n}:=
	\ker \left((\gamma-1)\circ h^{-1}|_{S}\right)\cap 
	\ker\left(\tilde{\mathfrak{s}}_{n}h^{-1}|_{S}\right)\,.
	\end{equation}
\end{dfn}

Note that $h$ is $H$-invariant, so $(\gamma-1)\circ h^{-1} = h^{-1} \circ (\gamma-1) $, and hence 
\begin{equation}
\ker \left((\gamma-1)\circ h^{-1}|_{S}\right) =  \ker \left(h^{-1} \circ (\gamma-1) |_{S}\right) =  \ker (\gamma-1).  
\end{equation}
This gives 
\begin{equation}
K_{n}=
	\ker (\gamma-1)\cap 
	\ker\left(\tilde{\mathfrak{s}}_{n}h^{-1}|_{S}\right)\,.
\end{equation}

Recall that $\omega_{0}=N(N-1)\cdots 21$ acts on $\Phi_{N}(S)$ as the transpose operator.
Using the description of a basis of $\mathcal{L}_{N}= \gamma \mathcal{U}_{N}=\Phi_{N}(\gamma S)$ in terms of nested Lie brackets, 
an easy induction shows that 
\begin{equation}\label{eqnautomaticparitygamma}
	\omega_{0}|_{\gamma S} =(-1)^{N-1}|_{\gamma S}\,.
\end{equation}
\begin{rem}
	There is another useful viewpoint that makes the property \eqref{eqnautomaticparitygamma} manifest. 
	Define the elements
	\[
	\beta_{k}=1+(-1)^{k-1}k (k-1)\cdots 21 (k+1)\cdots N\,\in \C[\fS_N] ,\quad 2\leq k\leq N\,.
	\]
	It is a standard fact that 
	\begin{equation}\label{eqnfactorizationofgamma}
		N\gamma=\beta_{N}\beta_{N-1}\cdots \beta_{2}\,.
	\end{equation}
	One has $\beta_{N}=1+(-1)^{N-1}\omega_{0}$
    and $(1+(-1)^{N}\omega_{0})\beta_{N}=0$.
    For an element $x\in \im \gamma$, one then has 
    	$x\in \im \beta_{N}$ and thus   
	\[
	(1+(-1)^{N}\omega_{0})x=0
    \,.
	\]
\end{rem}

Recall the parity relation in Definition
\ref{dfnparityrelation} that 
\[
(\widetilde{\omega}_{0}-1)(hZ)=0\,.
\]
Observe that 
\[
\widetilde{\omega}_{0}(t_{1},\cdots, t_{N})=(-t_{N},\cdots ,-t_{1})\,.
\]
It is direct to see that the parity relation is equivalent to 
\begin{equation}\label{eqnparityonhZintermsofomega0}
(\omega_{0}-(-1)^{d})(hZ)=0\,,
\end{equation} 
where $d$ is the degree operator.

Comparing  \eqref{eqnautomaticparitygamma} with \eqref{eqnparityonhZintermsofomega0}, 	we see that imposing the parity relation on $K_{n}$ selects the degree parity $ d \equiv (N-1)\!\!\!\mod 2$ part of $K_{n}$.
This allows us to focus on $K_{n}$ only.

Note that	$\mathfrak S_n$ acts through type $A$ reflection representation, while $H=\mathfrak{S}_{n-1}$ permutes the simple-root coordinates. 
These two actions do not commute, making the intersection of the kernel spaces in $K_{n}$ difficult to tackle.
For example, although one has the canonical splitting 
\[
S\cong \ker \gamma\oplus \im \gamma\,,
\]
this splitting does not descend to the space 
$\ker (\tilde{\mathfrak{s}}_{n}h^{-1}|_{S})$ since it is not $\gamma$-stable in general (it does hold for $n=2,3$).
For example, when $n=4$, one has 
\begin{equation}\label{eqnkernelFayisnotgammastable}
t_{2}\in \ker\left(\tilde{\mathfrak{s}}_{n}h^{-1}|_{S}\right)\,,\quad 
\gamma t_{2}\notin \ker\left(\tilde{\mathfrak{s}}_{n}h^{-1}|_{S}\right)\,.
\end{equation}
\begin{rem}\label{remSGSHstructure}
	If the image of $H$ in $\mathrm{GL}(W)$ were contained in that of $\mathfrak S_n$, then $S^{H}$ would be a free $S^{\mathfrak S_n}$-module. 
	Indeed, the Chevalley–Shephard–Todd theorem implies that $S$ is free as both $S^{\mathfrak S_n}$-module and $S^{H}$-module. Thus $S^{H}$ is a direct summand of the finite free $S^{\mathfrak S_n}$-module $S$.
	Thus $S^{H}$ is a finitely generated projective $S^{\mathfrak S_n}$-module.
	Since $S^{\mathfrak S_n}$ is a polynomial ring, Theorem~\ref{thm:quillen-suslin} implies that $S^{H}$ is a free $S^{\mathfrak S_n}$-module. 
		However, this is not the case here: the image of $H$ in $\mathrm{GL}(W)$ is not a subgroup of that of $\mathfrak S_n$.
	 One can show that $S^{\mathfrak S_n}\cap S^{H}=S^{\langle \mathfrak S_n, H\rangle}=\mathbb{C}$ 
     for $n\geq 4$.
\end{rem}

\subsection{Examples}

We end with a few examples to demonstrate the aforementioned strategy in computing the Hilbert series.

\subsubsection{$n=2$ case}
Consider the case $n=2$.
Then 
\[
S=\mathbb{C}[t_{1}]\,,\quad 
\gamma S=S=\mathbb{C}[t_{1}]\,.
\]
We have
\[
h\tilde{\mathfrak{s}}_{n}h^{-1}|_{S}=t_{1}(1+\tilde{g}_{1})t_{1}^{-1}: S\rightarrow S\,,\quad 
\sum_{i\geq 0}a_{i}t_{1}^{i}\mapsto 2\sum_{j\geq 0}a_{2j+1}t_{1}^{2j+1}\,.
\]
Therefore,
\[
K_{n}=
\ker (h\tilde{\mathfrak{s}}_{n}h^{-1}|_{S})=\mathbb{C}[t_{1}^{2}]\,.
\]
The parity relation \eqref{eqnparityonhZintermsofomega0} gives the trivial relation  on $K_{n}$.
Thus the desired Hilbert series is $1/(1-q^{2})$.

\subsubsection{$n=3$ case}

Consider the case $n=3$.
Then 
\[
S=\mathbb{C}[t_{1},t_{2}]=\mathrm{Sym}W\,,\quad W=\mathbb{C}t_{1}\oplus \mathbb{C}t_{2}\,.
\]
We shall prove the following result.
\begin{lem}\label{lemHilbertseriesn=3}
One has 
\begin{equation}
	\mathrm{Hilb}(\ker (h\tilde{\mathfrak{s}}_{n}h^{-1}|_{S})\cap \ker (\gamma-1);q)
	={q+q^{3}\over (1-q^{2})(1-q^{6})}\,.
\end{equation}
\end{lem}
The coefficients of this series agree with the dimension
formula for the length-two Fay--shuffle space in
\cite[Theorem~4.11]{Matthes:2017}.
A related calculation of its polynomial part appears in
\cite[Section~13.3, Equation~(13.15)]{Brown:2017}.

We establish the result in Lemma \ref{lemHilbertseriesn=3} in the following steps.

\subsubsection*{Step 1: kernel of linearized shuffle}
One has $\gamma={1\over 2}(1-g_{1})$ where $g_{1}=(12)$ is an involution. This gives 
\[
W=\ker (\gamma-1)|_W\oplus \ker \gamma|_W=\ker (g_{1}+1)|_W\oplus \ker (g_{1}-1)|_W=\mathbb{C}u\oplus \mathbb{C}v\,,\quad u:=t_{1}-t_{2}\,, v:=t_{1}+t_{2}\,,
\]
and thus 
\begin{equation}\label{eqnkernelshufflen=3}
	\ker (\gamma-1)=\ker (g_{1}+1)=u\mathbb{C}[u^2, v]\,.
\end{equation}
The Hilbert series is 
\[
\mathrm{Hilb}(\ker (\gamma-1);q)={q\over (1-q)(1-q^{2})}\,.
\]

\subsubsection*{Step 2: kernel of linearized Fay}
From $R^{\mathfrak S_n}\cong \mathbb{C}[\mathsf{e}_{1}(x)]\otimes S^{\mathfrak S_n}$ we see that
\[
\mathrm{Hilb}(S^{\mathfrak S_n};q)=(1-q)\mathrm{Hilb}(R^{\mathfrak S_n};q)={1\over (1-q^{2})(1-q^{3})}\,.
\] 
Choose elements from $S^{\mathfrak S_n}$
\[
q_{2}:=-3\mathsf{e}_{2}(x)|_{\mathsf{e}_{1}(x)=0}=t_{1}^{2}+t_{1}t_{2}+t_{2}^{2}\,,\quad 
q_{3}:=27\mathsf{e}_{3}(x)|_{\mathsf{e}_{1}(x)=0}=(t_{1}-t_{2})(t_{1}+2t_{2})(2t_{1}+t_{2})\,.
\]
Then by the Hilbert series result above, we have
\[
S^{\mathfrak S_n}=\mathbb{C}[q_{2},q_{3}]\,.
\]

From Corollary \ref{corformulaforHilbertseriesdeltarestriction} (ii) we also have (note that $d_{3}(q)=q+q^{2}$)
\[
\mathrm{Hilb}(\ker(\tilde{\mathfrak{s}}_{n}h^{-1}|_{S});q)=q^{-1}\mathrm{Hilb}(S^{\mathfrak S_n};q) d_{n}(q)={1+q\over (1-q^{2})(1-q^{3})}\,.
\]
It is easy to check that $x_{2}|_{\mathsf{e}_{1}(x)=0}={1\over 3}(t_{2}-t_{1})$ and thus $ u=(\mathrm{e}_{1}(x)-3x_{2})|_{\mathsf{e}_{1}(x)=0}$ lie in $ \ker (\tilde{\mathfrak{s}}_{n}h^{-1}|_{S})$, thus 
the free $S^{\mathfrak S_n}$-module $\ker (\tilde{\mathfrak{s}}_{n}h^{-1}|_{S})$ contains 
\[
S^{\mathfrak S_n}\oplus u S^{\mathfrak S_n}\,.
\]
The Hilbert series result then implies that one must have 
\begin{equation}\label{eqnkernelFayn=3}
	\ker (\tilde{\mathfrak{s}}_{n}h^{-1}|_{S})=S^{\mathfrak S_n}\oplus u S^{\mathfrak S_n}=\mathbb{C}[q_{2},q_{3}]\oplus u \mathbb{C}[q_{2},q_{3}]\,.
\end{equation}

\subsubsection*{Step 3: intersection of kernels}
We now consider the intersection of \eqref{eqnkernelshufflen=3} and \eqref{eqnkernelFayn=3}.
One can check directly that 
\[
g_{1}q_{2}=q_{2}\,,\quad g_{1}q_{3}=-q_{3}\,,\quad 
g_{1}u=-u\,.
\]
Therefore, 
\[
\ker (\tilde{\mathfrak{s}}_{n}h^{-1}|_{S})\cap \ker (\gamma-1)=
\ker (\tilde{\mathfrak{s}}_{n}h^{-1}|_{S})\cap \ker (g_{1}+1)
=\mathrm{span}\{q_{2}^{a}q_{3}^{2b+1}\,,u q_{2}^{a}q_{3}^{2b}~|~a,b\in \mathbb{N}\}\,.
\]
That is,
\begin{equation}
	K_{n}
    =u\mathbb{C}[q_{2},q_{3}^{2}]\oplus 
	q_{3}\mathbb{C}[q_{2},q_{3}^{2}]\,.
\end{equation}
Here we have used the fact that $q_{2},q_{3}$ are algebraically independent, which implies that 
$u\mathbb{C}[q_{2},q_{3}^{2}]\cap q_{3}\mathbb{C}[q_{2},q_{3}^{2}]=\{0\}$ since otherwise $u\in \mathrm{Frac}(S^{\mathfrak S_n})$ which contradicts the fact that $u$ is not $\mathfrak S_n$-invariant.

The parity relation \eqref{eqnparityonhZintermsofomega0} gives the trivial relation  on $K_{n}$.
Therefore, we obtain 
\begin{equation}
\mathrm{Hilb}(\ker (\tilde{\mathfrak{s}}_{n}h^{-1}|_{S})\cap \ker (\gamma-1);q)
={q+q^{3}\over (1-q^{2})(1-q^{6})}\,.
\end{equation}

\begin{rem}

From this example, one can see that the kernel $K_{n}$ is not an $S^{\mathfrak S_n}$-module. 
For example, $u\in K_{n}$ but $q_{3}u\notin K_{n}$.
For the above two cases with $n=2,3$, the space 
$\ker (h\tilde{\mathfrak{s}}_{n}h^{-1}|_{S})$ is $\gamma$-stable.
This is not true in general as mentioned earlier in \eqref{eqnkernelFayisnotgammastable}.
\end{rem}

\subsubsection{$n=4$ case}
\label{secn=4example}

For the $n=4$ case, the Hilbert series has only even degrees once we invoke the parity relation \eqref{eqnparityonhZintermsofomega0}. 
For a graded space $K\subseteq S$, denote by $K_{\mathrm{even}}$ its subspace consisting of even degree elements.
We shall prove the following result. 
\begin{lem}\label{lemHilbertseriesFayparityshufflen=4}
	One has 
	\begin{equation}\label{eqnHilbertseriesFayparityshuffle}
		\mathrm{Hilb}\big((\ker (\tilde{\mathfrak s}_nh^{-1}|_S)\cap \ker (\gamma-1))_{\mathrm{even}};q\big)={2q^2+q^{4}\over (1-q^{2})(1-q^{4})(1-q^{6})} \,.
	\end{equation}
	\end{lem}


The proof of Lemma \ref{lemHilbertseriesFayparityshufflen=4} is organized as follows.
\subsubsection*{Step 1: kernel of linearized shuffle}
In this case, the Dynkin--Specht--Wever operator is 
\[
\gamma={1\over 3}(1-g_{2})(1-g_{1})\,.
\]
By Lemma \ref{lemfactsonlinearizedshuffle}, one has 
\[
\mathrm{Hilb}(\ker (\gamma-1);q )={q\over (1-q)^{2}(1-q^{3})}={q+q^{2}\over (1-q)(1-q^{2})(1-q^{3})}\,.
\]
In fact, a group algebra computation shows that 
\begin{equation}\label{eqnimgammaasintersectionofkernel}
	\ker (\gamma-1)=\ker ((13)-1)\cap \ker (1+g_{2}+g_{2}^{2})\,.
\end{equation}
Define 
\begin{equation}
u_{1}=t_{1}-2t_{2}+t_{3}\,,\quad u_{2}=t_{1}t_{2}+t_{2}t_{3}-2t_{3}t_{1}\,.
\end{equation}
One can check that $u_1,u_2\in \ker (\gamma-1)$, and $u_1,u_2$ are 
$S^{H}$-independent lifts of elements in the coinvariant algebra $S/S^{H}_{+}S$ as can be seen by using the Artin basis.
It follows that 
\[
S^{H}u_{1}\oplus S^{H}u_{2}\subseteq\ker (\gamma-1)\,.
\]
Note that $S^{H}=\mathbb{C}[\mathsf{e}_{1}(t),\mathsf{e}_{2}(t),\mathsf{e}_{3}(t)]$. The computation of the Hilbert series of the above inclusion implies that 
\begin{equation}\label{eqnimgammaN=3}
\ker (\gamma-1)=S^{H}u_{1}\oplus S^{H}u_{2} 
\,.
\end{equation}

\subsubsection*{Step 2: kernel of linearized Fay and parity}
From Corollary \ref{corformulaforHilbertseriesdeltarestriction} (ii), we also have (here $d_{4}(q)=q+2q^{2}+2q^{3}+2q^{4}+q^{5}+q^{6}$)
\[
\mathrm{Hilb}(\ker \tilde{\mathfrak{s}}_{n}h^{-1}|_S;q)=q^{-1}\mathrm{Hilb}(S^{\mathfrak S_n};q) d_{n}(q)={q^{-1}d_{4}(q)\over (1-q^{2})(1-q^{3})(1-q^{4})}\,.
\]
As mentioned in \eqref{eqnSymWG}  and \eqref{eqnSCTforSymW}, 
$S^{\mathfrak S_n}=R^{\mathfrak S_n}|_{\mathsf{e}_{1}(x)=0}$ and 
a free $S^{\mathfrak S_n}$-basis of $\ker(\tilde{\mathfrak{s}}_{n}h^{-1}|_S)$ is obtained by taking the 
quotient of a free $R^{\mathfrak S_n}$-basis of $\ker (\tilde{\mathfrak{s}}_{n}h^{-1}|_{R})$.
Explicitly, such a basis can be given by 
\begin{equation}\label{eqngeneratorsofkerFayn=4}
1\,, t_{2}\,, t_{1}-t_{3}\,, t_{1}t_{3}+t_{2}^{2}\,, t_{1}t_{2}+t_{2}t_{3}-2t_{3}t_{1},t_{1}^{2}t_{2}\,,t_{2}t_{3}^{2},t_{1}^{2}t_{2}(t_{1}+2t_{2}+t_{3})\,, t_{1}^{4}t_{2}\,.
\end{equation}

Observe that $\widetilde{\omega}_{0}|_W=-\omega_{0}|_W$, it
induces the operator $(-1)^d \omega_0 $ on $S$ as in \eqref{eqnparityonhZintermsofomega0}
which we also denote by $-\mathrm{id}\cdot \omega_{0}$.
The subspace satisfying the  parity relation $(\widetilde{\omega}_{0}-(-1)^{n-1})h^{-1}f=0$ with $f\in S$ becomes  
\[
(\ker \tilde{\mathfrak{s}}_{n}h^{-1}|_S)^{\widetilde{\omega}_{0}}
=(\ker \tilde{\mathfrak{s}}_{n}h^{-1}|_S)^{-\mathrm{id}\cdot \omega_{0}}\,.
\]
Using the generators in \eqref{eqngeneratorsofkerFayn=4} for the coinvariant algebra, one
can find a $\omega_{0}$-equivariant set of generators of $\ker (\tilde{\mathfrak{s}}_{n}h^{-1}|_S)$ by averaging procedure
\[
1\,, t_{2}\,, t_{1}-t_{3}\,, t_{1}t_{3}+t_{2}^{2},t_{1}t_{2}+t_{2}t_{3}-2t_{3}t_{1}\,,
t_{1}^{2}t_{2}+t_{3}^{2}t_{2}\,, t_{1}^{2}t_{2}-t_{3}^{2}t_{2}, t_{2}(t_{1}+t_{3}+2t_{2})(t_{1}^{2}+t_{3}^{2})\,,t_{2}(t_{1}^{4}+t_{3}^{4})\,.
\]
This gives the graded trace
\[
\mathrm{Tr}\left(-\mathrm{id}\cdot \omega_{0} | \ker (\tilde{\mathfrak{s}}_{n}h^{-1}|_S);q\right)={1+2q^{2}+q^{4}-q^{5}\over (1-q^{2})(1-q^{3})(1-q^{4})}\,.
\]
Therefore, one obtains
\begin{eqnarray*}
    \mathrm{Hilb} \left((\ker \tilde{\mathfrak{s}}_{n}h^{-1}|_S)^{\langle -\mathrm{id}\cdot \omega_{0} \rangle };q\right) 
&=&{1\over 2}
\Big(\mathrm{Hilb}(\ker \tilde{\mathfrak{s}}_{n}h^{-1}|_S;q)+\mathrm{Tr}\big(-\mathrm{id}\cdot \omega_{0} | (\ker \tilde{\mathfrak{s}}_{n}h^{-1}|_S);q\big)
\Big)\,\\
&=& {1\over (1-q)(1-q^2)^2}\,.
\end{eqnarray*}
The space $(\ker \tilde{\mathfrak{s}}_{n}h^{-1}|_{S})^{\langle -\mathrm{id}\cdot \omega_{0} \rangle }$ is a free module over $S^{\mathfrak S_n}=\mathbb{C}[q_{2},q_{4},q_{3} ]$, where 
$q_{2}=-8\mathrm{e}_{2}(x)|_{\mathrm{e}_{1}(x)=0},q_{3}=8\mathrm{e}_{3}(x)|_{\mathrm{e}_{1}(x)=0},q_{4}=256\mathrm{e}_{4}(x)|_{\mathrm{e}_{1}(x)=0}$ are generators of $S^{\mathfrak S_n}$. 
Explicitly,
\begin{eqnarray}\label{eqnqigeneratorsn=4}
q_{2}&=&3t_{1}^{2}+4t_{1}t_{2}+2t_{1}t_{3}+4t_{2}^{2}+4t_{2}t_{3}+3t_{3}^{2}
\,,\nonumber\\
q_{3}&=&(t_{1}+t_{3})(t_{1}-t_{3})(t_{1}+2t_{2}+t_{3})\,,\nonumber\\
q_{4}&=&(3t_{1}+2t_{2}+t_{3})(-t_{1}+2t_{2}+t_{3})(-t_{1}-2t_{2}+t_{3})(-t_{1}-2t_{2}-3t_{3})\,.
\end{eqnarray}
A basis of the free $S^{\mathfrak S_n}$-module $(\ker \tilde{\mathfrak{s}}_{n}h^{-1}|_{S})^{\langle -\mathrm{id}\cdot \omega_{0} \rangle }$ is
\begin{eqnarray}
    \label{eqnbasisofkertildeomega0}
&&m_{0}=1\,, \quad 
m_{1}=t_1-t_3\,, \quad 
m_{2,1}=t_1t_3+t_2^2\,, \quad 
m_{2,2}=t_{1}t_{2}+t_{2}t_{3}-2t_{3}t_{1}\,, \nonumber\\
&&m_{3}=t_{1}^{2}t_{2}-t_{3}^{2}t_{2}\,, \quad 
m_{4}=t_{2}(t_{1}+t_{3}+2t_{2})(t_{1}^{2}+t_{3}^{2}) \,.
 \end{eqnarray}
Imposing the relation $(13)-1=0$ from \eqref{eqnimgammaasintersectionofkernel} leads to 
\begin{eqnarray}\label{eqnHilbFayparity}
&&    \mathrm{Hilb} \left((\ker \tilde{\mathfrak{s}}_{n}h^{-1}|_S)^{\langle -\mathrm{id}\cdot \omega_{0} , -\mathrm{id} \rangle };q\right)\nonumber \\
&=&\frac{1}{2}\mathrm{Hilb} \big((\ker \tilde{\mathfrak{s}}_{n}h^{-1}|_S)^{\langle -\mathrm{id}\cdot \omega_{0}\rangle };q\big) +{1\over 2} \mathrm{Hilb} \big((\ker \tilde{\mathfrak{s}}_{n}h^{-1}|_S)^{\langle  -\mathrm{id}\cdot \omega_{0}\rangle };-q \big)\nonumber\\
&=&{1\over (1-q^{2})^{3}}=\frac{1+2q^2+2q^4+q^6}{(1-q^2)(1-q^4)(1-q^6)}\,.
\end{eqnarray}

The Hilbert series computation above shows that the space $(\ker \tilde{\mathfrak{s}}_{n}h^{-1}|_{S})^{\langle -\mathrm{id}\cdot \omega_{0}, -\mathrm{id} \rangle }$ is a free module over $S^{\langle \mathfrak S_n, -\mathrm{id} \rangle}=\mathbb{C}[q_{2},q_{4},q_{3}^{2}]$, generated by 
\begin{equation}\label{eqnpresentationofkernelFayparity}
m_{0}\,,\quad m_{2,1}\,,\quad m_{2,2}\,,\quad m_{4}\,,\quad q_{3}m_{1}\,,\quad q_{3}m_{3}
\,.
\end{equation}
For later use, we take the following basis 
\begin{eqnarray}\label{eqnnewgeneratorsofkern=4}
    f_{1}&=& m_{0}\,,\nonumber\\
    f_{2}&=& {q_{2}\over 3}m_{0}-{4\over 3} m_{2,1}-{4\over 3} m_{2,2}\,,\nonumber\\
  f_{3}&=& {2q_{2}\over 3}m_{0}-{8\over 3} m_{2,1}-{2\over 3} m_{2,2}\,,\nonumber\\
    f_{4}&=& {q_{2}^2-q_{4}\over 4}m_{0} -4 m_{4}-q_{3}m_{1}\,,\nonumber\\
      f_{5}&=& q_{3}m_{1}\,,\nonumber\\
            f_{6}&=& q_{3}^2 m_{0}-2q_{3}m_{3}\,.
\end{eqnarray}

\subsubsection*{Step 3: intersection of kernels}
We now write 
\begin{eqnarray*}
K_{n,\mathrm{even}}&=&
\ker \left(1+g_{2}+g_{2}^{2}, \omega_{0}-1,-\mathrm{id}\cdot \omega_{0}-1\mid \ker \tilde{\mathfrak{s}}_{n}h^{-1}|_S  \right)\\
&=&\ker \left(1+g_{2}+g_{2}^{2}\mid (\ker \tilde{\mathfrak{s}}_{n}h^{-1}|_S)^{\langle \omega_{0}, -\mathrm{id} \rangle } \right)\,.
\end{eqnarray*}
Consider the Reynolds averaging operator on $H$
\[
\mathcal{R}:={1\over |H|}\sum_{g\in H}g={1\over 6}(1+g_{2}+g_{2}^{2}+\omega_{0}+g_{2}\omega_{0}+g_{2}^{2}\omega_{0})\,.
\]
In general $\mathcal{R}$ is not $S^{\langle \mathfrak S_n, -\mathrm{id}\rangle}$-linear.
When restricted on the space $(\ker \tilde{\mathfrak{s}}_{n}h^{-1}|_S)^{\langle \omega_{0}\rangle } $, the Reynolds operator reduces to 
\begin{equation}\label{eqnRdfn}
\mathcal{R}={1\over 3}(1+g_{2}+g_{2}^{2})\,.
\end{equation}
It follows that one has the following exact sequence 
\begin{equation}\label{eq: exact sequence of K_n,even}
    0\rightarrow K_{n,\mathrm{even}}\rightarrow (\ker \tilde{\mathfrak{s}}_{n}h^{-1}|_S)^{\langle \omega_{0},-\mathrm{id}\rangle } 
\xrightarrow{\mathcal{R}} \im \mathcal{R}\rightarrow 0\,,
\end{equation}
where $\im \cR:=\cR( (\ker \tilde{\mathfrak{s}}_{n}h^{-1})^{\langle \omega_{0},-\mathrm{id}\rangle } )\subseteq S^{H}$.
Compared to the $n=2,3$ cases studied earlier, the present $n=4$ case is
much more complicated, mainly due to the incompatibility (cf. Remark \ref{remSGSHstructure}) between the operator $\cR$ and the $
S^{\langle\mathfrak S_n,-\mathrm{id}\rangle}
$-module structure of the domain of $\mathcal{R}$.

Set 
\begin{equation}\label{eqndfnabcn=4}
a=t_{1}+t_{2}\,,\quad  b=t_{2}+t_{3}\,,\quad c=t_{1}+t_{3}\,.
\end{equation}
Let $A=a^2+b^2+c^2,B=a^2b^2+b^2c^2+c^2a^2,C=a^2b^2c^2$ be the elementary symmetric functions in $a^{2},b^{2},c^{2}$. 
By computing the Jacobian, one sees that $A,B,C$ are algebraically independent.
Set also
\begin{equation}
\Lambda=\mathbb{C}[A,B,C]=\C[a^2,b^2,c^2]^H\subseteq S^{H}\,,
\end{equation} then 
\[
\mathrm{Hilb}(\Lambda;q)={1\over (1-q^{2})(1-q^{4})(1-q^{6})}\,.
\]
The classical theory of invariants implies 
\begin{equation}\label{eqnTpresentationn=4}
\mathcal{M}:= \mathbb{C}[a^{2},b^{2},c^{2}]^{\langle \omega_{0}\rangle}= \Lambda\oplus  \Lambda c^2\oplus  \Lambda c^4
\,,
\end{equation}
where $\omega_{0}$ acts by $(a^{2}, b^{2},c^{2})\mapsto (b^{2}, a^{2},c^{2})$.

From \eqref{eqndfnabcn=4}, it is straightforward to check that  
\begin{equation}\label{eqnbasedringofkerneln=4}
S^{\langle \mathfrak S_n, -\mathrm{id}\rangle}\subseteq  \mathcal{M}= \mathbb{C}[a^{2},b^{2},c^{2}]^{\langle \omega_{0}\rangle}
\,.
\end{equation}
The $S^{\langle \mathfrak S_n, -\mathrm{id}\rangle}$-basis of $(\ker \tilde{\mathfrak{s}}_{n}h^{-1}|_S)^{\langle \omega_{0},-\mathrm{id}\rangle } $
in \eqref{eqnnewgeneratorsofkern=4} now read 
\begin{eqnarray}\label{eqnnewpresentationofkernelFayparity}
f_{1}&=&1\,, \nonumber\\
f_{2}&=&c^{2}\,,\nonumber\\
f_{3}&=& (a-b)^{2}+c(a+b)\,,\nonumber\\
f_{4}&=&c^{2}f_{3}
\,,\nonumber\\
f_{5}&=&(a-b)^{2}\cdot c(a+b)\,,\nonumber\\
f_{6}&=&c^{2}f_{5}\,.
\end{eqnarray}

Using \eqref{eqnTpresentationn=4} and that $\cR$ is $\Lambda$-linear,
it is straightforward to check that
\begin{equation}\label{eqnkerRstructuren=4}
\ker \mathcal{R}|_{\mathcal{M}}=\Lambda (c^{2}-{A\over 3})\oplus \Lambda (c^{4}-{A^{2}-2B\over 3}) \,,\quad 
\mathcal{M}=\Lambda\oplus \ker \mathcal{R}|_{\mathcal{M}}\,.
\end{equation}
For $f\in \mathbb{C}[a^{2},b^{2},c^{2}]$, define 
$\theta f$ via
\begin{equation}\label{eqnthetadfn}
(\theta f)(a,b,c):=ab f(a^{2},b^{2},c^{2})+bcf(b^{2},c^{2},a^{2})+caf(c^{2},a^{2},b^{2})\,.
\end{equation}
This map $\theta$ is injective since the three summands have three distinct exponent-parity patterns in $a,b,c$. By construction, $\theta$ is $\Lambda$-linear. 
Set
\begin{equation}\label{eqnMstructuren=4}
M=\Lambda\oplus 
\theta \ker \mathcal{R}|_{\mathcal{M}}\,.
\end{equation}
The first summand is even in every variable, while the second consists of terms odd in exactly two variables, so this sum is indeed a direct sum.
By \eqref{eqnkerRstructuren=4} and the fact that $\theta$ is injective, one sees that 
the module $M$ is free over $\Lambda$ with $3$ generators in degree $0,4,6$.
Thus one has
\begin{equation}
\mathrm{Hilb}(M;q)={1+q^{4}+q^{6}\over (1-q^{2})(1-q^{4})(1-q^{6})}\,.
\end{equation}

A direct computation using the generators in \eqref{eqnnewpresentationofkernelFayparity}
gives $\im\mathcal{R}\subseteq M$. 
Indeed, by \eqref{eqnnewpresentationofkernelFayparity}, any element $f\in  (\ker \tilde{\mathfrak{s}}_{n}h^{-1}|_S)^{\langle \omega_{0},-\mathrm{id}\rangle } $ takes the form
\[
f=\sum_{i}\lambda_{i}f_{i}\,,\quad \lambda_{i}\in S^{\langle \mathfrak S_n, -\mathrm{id}\rangle}\,.
\]
Decompose $f=f_{+}+f_{-}$ into two parts that are even and odd in variables respectively, we obtain  
\begin{eqnarray}\label{eq:f+f-}
f_{+}&=&(\lambda_{1}+c^{2}\lambda_{2})+(a^{2}+b^{2})(\lambda_{3}+c^{2}\lambda_{4})
\,,
\quad\nonumber\\
f_{-}&=&(-2ab+ac+bc)(\lambda_{3}+c^{2}\lambda_{4})+(a^{2}-b^{2})(ac-bc)(\lambda_{5}+c^{2}\lambda_{6})\,.
\end{eqnarray}
One has $f_+ \in  \mathbb{C}[a^{2},b^{2},c^{2}]$ and hence $\cR f_+\in \mathbb{C}[a^{2},b^{2},c^{2}]^{H}=\Lambda$. 
Write $f_{-}=bch_{1}+cah_{2}+abh_{3}$, where $h_{i}\in \mathbb{C}[a^{2},b^{2},c^{2}],i=1,2,3$. By \eqref{eq:f+f-} one can check $h_{1}+h_{2}+h_{3}=0$.
Set
$
v=g_{2}^{2}h_{1}+g_{2}h_{2}+h_{3}
$. One has $\omega_0 f_- = f_-$, with $\omega_0(h_1)=h_2,\omega_0(h_2)=h_1 ,\omega_0(h_3)=h_3 $. It follows that $\omega_0 v = \omega_0 g_{2}^{2}h_{1}+\omega_0 g_{2}h_{2}+\omega_0 h_{3} = g_2 \omega_0 h_1 + g_2^2 \omega_0 h_2 + \omega_0 h_3 = v $, and thus $v\in \cm = \mathbb{C}[a^{2},b^{2},c^{2}]^{\langle \omega_{0}\rangle}$. Using the definitions of $\cR$ and $\theta$ given in \eqref{eqnRdfn} and \eqref{eqnthetadfn}, one can show $\mathcal{R}f_{-}=\frac{1}{3}\theta(v)$.
A direct computation gives $\cR v = \cR(h_1+h_2+h_3) = 0$, hence $v\in \ker \mathcal{R}|_{\mathcal{M}}$.
This shows that $\mathcal{R}f_{-}\in \theta \ker \mathcal{R}|_{\mathcal{M}}$. Together with the relation $\mathcal{R}f_{+}\in \Lambda$, this proves the desired inclusion via \eqref{eqnMstructuren=4}. 

The auxiliary Lemma \ref{lemauxiliarylemman=4}, proved in Appendix \ref{secauximiliarylemmaappendix}, shows that in fact
\begin{equation}
\im\mathcal{R}= M\,,
\end{equation} and thus 
\begin{equation}\label{eqnHilbertseriesofimofReynolds}
\mathrm{Hilb}(\im \mathcal{R};q)={1+q^{4}+q^{6}\over (1-q^{2})(1-q^{4})(1-q^{6})}\,.
\end{equation}
Combining  \eqref{eqnHilbFayparity}, \eqref{eq: exact sequence of K_n,even} with \eqref{eqnHilbertseriesofimofReynolds}, 
we obtain the desired result \eqref{eqnHilbertseriesFayparityshuffle}.

\begin{appendices}
	
	\section{Fay relation and parity relation}\label{sec:fay-identity}

	We discuss the linearized Fay relation and parity relation satisfied by the generating series of $A$-cycle eMZVs.
	\subsection{Linearized Fay relation}
	\label{secFayrelationappendix}
	
	Let $S_{c}(z)={\theta(z+c)/( \theta(z)\theta(c))}$ be the Kronecker theta function,
	where $\theta$ is the normalized odd theta function such that $\theta'(0)=1$.
	This function has the parity relation 
		\begin{equation}\label{eqnparityofScz}
		S_{-c}(-z)=-S_{c}(z)\,.
	\end{equation}
	By the automorphy of $\theta$, one also has 
	\begin{equation}\label{eqnperiodicityofScz}
	S_{c}(1-z)=S_{c}(-z)\,.
	\end{equation}
	 Fay's trisecant identity gives
	 \begin{equation}\label{eqnFaytrisecent}
	 S_{a}(x)S_{b}(y)=S_{a}(x-y)S_{a+b}(y)+S_{b}(y-x)S_{a+b}(x)\,.
	 \end{equation}
	Hereafter we regard the parameters $a,b$ as commuting formal parameters.

 Fay's trisecant identity has a generalization to multiple variables.
 Higher length Fay relations for elliptic iterated integrals
are developed in
\cite[Section~2.2.2]{Brodel:2015}
and \cite[Section~2.2]{Brodel:2016}.
 Our presentation of the Fay operator is different from the ones in loc. cit, and takes the same form as those in \cite[Section 4.2-4.3]{Lochak:2021} and \cite[Definition 1.1]{Schneps:2023}.
 
 In what follows, for self-containedness we give a quick derivation of the Fay relation.
We set $t_{i},i=1,2,\cdots, N$ to be commuting formal parameters.
	Denote $t_{[k]}=t_{1}+t_{2}+\cdots+t_{k}$.
	By induction using \eqref{eqnFaytrisecent}, one sees that 
	\begin{eqnarray}\label{eqnFayrelationonforms}
		\prod_{i=1}^{N}S_{t_{i}}(z_{i})
		&=&\left(S_{t_{1}}(z_{1}-z_{2})S_{t_{1}+t_{2}}(z_{2})
		+S_{t_{2}}(z_{2}-z_{1})S_{t_{1}+t_{2}}(z_{1})\right)\prod_{i\geq 3}^{N}S_{t_{i}}(z_{i})\nonumber\\
		&=&S_{t_{1}}(z_{1}-z_{2})S_{t_{1}+t_{2}}(z_{2})\prod_{i\geq 3}^{N}S_{t_{i}}(z_{i})\nonumber\\
		&&
		+S_{t_{2}}(z_{2}-z_{1})(S_{t_{[2]}}(z_{1}-z_{3})S_{t_{[3]}}(z_{3})+S_{t_{3}}(z_{3}-z_{1}) S_{t_{[3]}}(z_{1}) )\prod_{i\geq 4}^{N}S_{t_{i}}(z_{i})\nonumber\\
		&=&
		S_{t_{1}}(z_{1}-z_{2})S_{t_{[2]}}(z_{2})\prod_{i\geq 3}^{N}S_{t_{i}}(z_{i})\nonumber\\
		&&+
		\sum_{k=2}^{N-1}
		S_{t_{2}}(z_{2}-z_{1})\cdots S_{t_{k}}(z_{k}-z_{1}) S_{t_{[k]}}(z_{1}-z_{k+1})
		S_{t_{[k+1]}}(z_{k+1})\prod_{i\geq k+2}^{N}S_{t_{i}}(z_{i})\nonumber\\
		&&+
		S_{t_{2}}(z_{2}-z_{1})\cdots S_{t_{N}}(z_{N}-z_{1}) S_{t_{[N]}}(z_{1})\,.
	\end{eqnarray}

Set 
\begin{equation}\label{eqnSczexpansionappendix}
S_{c}(z)=\sum_{m\geq 0}c^{m-1}e_{m}(z)\,.
\end{equation}
The $A$-cycle eMZVs on the elliptic curve are defined as iterated integrals 
of the differentials $e_{m}(z)dz,m\geq 0$, see \cite[Equation~(2.22)]{Brodel:2015}. 
The above relations \eqref{eqnFayrelationonforms}  on functions give rise to relations 
on the $A$-cycle eMZVs.
To be more precise, parametrize the $A$-cycle by $z\in [0,1]$. 
Note that the simplex $\Delta_{N}=\{0<z_{1}<\cdots<z_{N}<1\}$
can be parametrized by 
\begin{equation}
\Omega_{N,k}:\,
0<z_{2}-z_{1}<\cdots<z_{k}-z_{1}<z_{k+1}-z_{1}<z_{k+1}<\cdots<z_{N}<1\,,\quad 1\leq k\leq N-1\,,
\end{equation}
or 
\begin{equation}
\Omega_{N,N}:\,
0<z_{2}-z_{1}<\cdots<z_{k}-z_{1}<z_{k+1}-z_{1}<\cdots<z_{N}-z_{1}<1-z_{1}<1\,.
\end{equation}
We use the convention that  $\Omega_{N,0}=\Delta_{N}$.

Define the generating series of $A$-cycle eMZV's as
\begin{equation}\label{eqndefinitionofgeneratingseriesofZm}
Z(t_{1},\cdots, t_{N}):=\int_{\Delta_{N}} \prod_{i}S_{t_{i}}(z_{i})
=\sum_{m_{1},\cdots, m_{N}\geq 0}\prod_{i=1}^{N}t_{i}^{m_{i}-1}\int_{\Delta_{N}} \prod_{i=1}^{N}e_{m_{i}}(z_{i})\,.
\end{equation}
Integrating \eqref{eqnFayrelationonforms} on the parametrized simplices $\Omega_{k}$
and using the relations \eqref{eqnparityofScz} and \eqref{eqnperiodicityofScz},
	we are led to the following functional relation between the generating series
	\begin{equation}\label{eqngeneratingseriesofZm}
		Z(t_{1},\cdots, t_{N})=-\sum_{k=1}^{N-1}Z(t_{2},\cdots, t_{k}, -t_{[k]}, t_{[k+1]}, t_{k+2},\cdots, t_{N}) - Z(t_2,\cdots, t_N,-t_{[N]}) \,.
	\end{equation}
Strictly speaking, the integrations over simplices need regularizations since the integrands
can have poles on the boundaries of the integration domains.
After regularization, the relation \eqref{eqngeneratingseriesofZm} is satisfied modulo $A$-cycle eMZVs of lower depths and their products.
See
\cite[Sections~2.1--2.2]{Brodel:2016} and
\cite[Definition~1.1 and Section~2.1]{Schneps:2023} for details.
Therefore, the relation \eqref{eqngeneratingseriesofZm} is only the linearization of the corrected version due to regularizations, which is the main focus of the present work.

Introducing the auxiliary variables $x_{i},i=1,2,\cdots, n:=N+1$, such that 
	\begin{equation}
t_{i}=x_{i}-x_{i+1}\,,\quad i=1,2,\cdots, N\,.
	\end{equation}
Let the group $\mathfrak{S}_{n}$ act on $\oplus_{i=1}^{n}\mathbb{C}x_{i}$ by permuting variables $\sigma x_{i}=x_{\sigma (i)}, \sigma\in \mathfrak{S}_{n}$.
Then the action of 
$\tilde{g}_{k}=(12\cdots k (k+1)),0\leq k\leq N$ induces one on $\oplus_{i=1}^{N}\mathbb{C}t_{i}$
\begin{eqnarray}
\tilde{g}_{0}&:=&1\,,\nonumber\\
\tilde{g}_{k}(t_{1},\cdots, t_{N-1}, t_{N})&=&(t_{2},\cdots, t_{k}, -t_{[k]}, t_{[k+1]}, t_{k+2},\cdots, t_{N})\,,\quad 1\leq k\leq N-1\,,\nonumber\\
\tilde{g}_{N}(t_{1},\cdots, t_{N-1}, t_{N})&=&(t_{2},\cdots, t_{N},-t_{[N]})\,.
	\end{eqnarray}
The relation \eqref{eqngeneratingseriesofZm} then becomes 
	\begin{equation}\label{eqnlinarizedFayasrandomtotopshuffle}
\sum_{k=0}^{N}\tilde{g}_{k}	Z(t_{1},\cdots, t_{N})=0 \,,\quad N\geq 2\,.
	\end{equation}

	\subsection{Parity relation}
\label{secparityrelationappendix}

For $A$-cycle eMZVs, one has the extra relation that follows from the ordinary inversion relation and the  parity relation \eqref{eqnparityofScz}.
Applying the relations \eqref{eqnparityofScz} and \eqref{eqnperiodicityofScz} to \eqref{eqndefinitionofgeneratingseriesofZm}, we obtain 
\begin{equation} \label{eqnparityappendix}
	Z(-t_{N},\cdots, -t_{1})=(-1)^{N}	Z(t_{1},\cdots, t_{N})\,.
\end{equation}
		Furthermore, the linearized shuffle relations on the $A$-cycle eMZVs
  give rise to relations on the generating series $Z$.
	
	\section{Resolution of the kernel of Fay operator}
	\label{secresolutionofkernel}
	
	In this part, we give a self-contained construction of a resolution of the kernel of the Fay operator.
	
	\subsection{Group algebra model of augmented complex of injective words}
	\begin{dfn}\label{dfnrightidealmodelWell}	
		Denote by $W_{\ell}$ the $\C$-vector space spanned by length $\ell$ injective words on $[n]$, for $0\leq \ell\leq n$.	Denote by $w_{\ell,*}$ the special word $(n-\ell+1)\cdots n$.
				Equip $W_{\ell}$ with the right $\mathfrak{S}_{n}$-action via 
	\begin{equation}
		w=w_{1}\cdots w_{\ell}\mapsto w\cdot\sigma:=\sigma^{-1}(w_{1})\sigma^{-1}(w_{2})\cdots \sigma^{-1}(w_{\ell})\,,\quad \sigma\in \mathfrak{S}_{n}\,.
	\end{equation}		
		For $w=w_{1}\cdots w_{\ell}\in W_{\ell}$, define $\delta_{\ell}:W_{\ell}\rightarrow W_{\ell-1}$ via 
	\begin{equation}
		\delta_{\ell}(w)=\sum_{j=1}^{\ell}(-1)^{j-1}w_{1}\cdots \check{w}_{j}\cdots w_{\ell}\,,
	\end{equation}
		where the notation $\check{w}_{j}$ stands for the omission of $w_{j}$ in the word. Note that $\delta_\ell$ is $\fS_n$-equivariant.
	\end{dfn}
	
It is direct to check that $(W_{\bullet},\delta)$ forms a complex, corresponding to  
the augmented \emph{complex of injective words}. One has the following result regarding its homology.
	\begin{thm}\label{thmhomologyofcomplexofinjectivewords}
		Let the notation be as above. Then the homology of the complex $(W_{\bullet},\delta)$ vanishes, except for $H_{n}(W_{\bullet},\delta)$ which has dimension given by the derangement number $d_{n}$.
	\end{thm}
    The vanishing statement is due to Farmer
\cite[Theorem~5]{F:1978}.
Bj\"orner and Wachs proved the stronger shellability result
\cite[Theorem~6.1(i)]{BW:1983},
which implies that the associated geometric realization is homotopy
equivalent to a wedge of $(n-1)$-spheres.
See also \cite[Theorem~1]{Kerz:2005} and
\cite[Theorem~3]{Gan:2017} for concise proofs of the vanishing.
The rank of the top homology is $d_n$ by
\cite[Proposition~2.1]{RW:2004}  using the $\mathfrak{S}_{n}$-module structure on the complex.
A refinement by the number of cycles is given in
\cite[Theorem~2.3]{HH:2004}.

		\begin{dfn}\label{dfnrightidealmodelCk}				
			Set $\mathfrak{C}_{k}=\mathsf{A}_{k}\mathbb{C}[\fS_{n}]
			\cong \mathrm{Ind}_{\mathfrak{S}_{k}}^{\mathfrak{S}_{n}}(\mathrm{sgn}_{k})$ for $0\leq k\leq n$, where $\mathsf{A}_{k}$ is the anti-symmetrizer in $\mathbb{Q}[\mathfrak{S}_{k}]$ and $\mathrm{sgn}_{k}$ is the sign representation of $\fS_{k}$.
					Define $\mathfrak{d}_{k}: \mathfrak{C}_{k}\rightarrow \mathfrak{C}_{k+1}$ to be the right $\mathbb{C}[\fS_{n}]$-module morphism
			\begin{equation}\label{eqnmathfrakdkdfn}
				\mathfrak{d}_{k}=\mathsf{A}_{k+1}\circ \sum_{i=k+1}^{n}g_{i-1}\,,\quad 0\leq k\leq n-2\,,\qquad 	\mathfrak{d}_{n-1}=\mathsf{A}_{n}\,.
		\end{equation}
				Here $s_{i}:=(i,i+1),g_{i}:=s_{1}s_{2}\cdots s_{i}$.
				\end{dfn}
			\begin{dfn}	\label{dfnPhiidentificationmap}	
				 For any word $w=w_{1}\cdots w_{\ell}\in W_{\ell}$, denote by $\sigma_{w}\in \mathfrak{S}_{n}$ any element such that $w_{\ell,*} \cdot \sigma_w=w$.
For each $w=w_{1}\cdots w_{\ell}\in W_{\ell}$, define 
\begin{equation}\label{eqnmathfrakWelldfn}
\mathfrak{W}_{\ell}: W_{\ell}\rightarrow \mathfrak{C}_{n-\ell}\,,\quad 
w\mapsto e_{w}:=\mathrm{sgn}(\sigma_{w}) \mathsf{A}_{n-\ell} \sigma_{w}\,,
\end{equation}
and then extend it by linearity.
	\end{dfn}

	\begin{lem}
		\label{leminjectivewordsidentification}
        The following statements hold.
		\begin{enumerate}[(i).]
			\item 
		For any $\ell$, the map $\mathfrak{W}_{\ell}$ is a bijection of vector spaces.
		\item The map $\mathfrak{W}_{\ell}$ is $\mathfrak{S}_{n}$-equivariant in the sense that $\mathfrak{W}_{\ell}(w\cdot \sigma)=\mathrm{sgn}(\sigma)\mathfrak{W}_{\ell}(w)\cdot \sigma$,
		where the action $\cdot \sigma$ on the right hand side is induced by the right $\mathfrak{S}_{n}$-action 
		on $\mathbb{C}[\mathfrak{S}_{n}]$.
		\item One has $\mathfrak{d}_{n-\ell}\mathfrak{W}_{\ell}= (-1)^{n-\ell} \mathfrak{W}_{\ell-1}\delta_{\ell}$ for $2\leq \ell\leq n$, and $\mathfrak{d}_{n-1}\mathfrak{W}_{1}=   \mathfrak{W}_{0}\delta_{1}$.
				\end{enumerate}
		\end{lem}
	\begin{proof}
				\begin{enumerate}[(i).]
			\item 
		In what follows, set $k=n-\ell$.
		We first show that $\mathfrak{W}_{\ell}$ is well defined. Indeed, suppose $\sigma_{w},\sigma'_{w}$ are two elements in $\mathfrak{S}_{n}$ satisfying $w_{\ell,*}\cdot \sigma_{w} =w=w_{\ell,*}\cdot \sigma_{w}'$.
		Then $\sigma_{w}'=\tau \sigma_{w}$ for some $\tau\in \mathfrak{S}_{k}$.
		Then 
		\[
		\mathrm{sgn}(\sigma_{w}') \mathsf{A}_{n-\ell} \sigma'_{w}
		=	\mathrm{sgn}(\tau \sigma_{w} ) \mathsf{A}_{n-\ell} \tau\sigma_{w}=
			\mathrm{sgn}(\tau \sigma_{w} )	\mathrm{sgn}(\tau  ) \mathsf{A}_{n-\ell} \sigma_{w}
			=
				\mathrm{sgn}( \sigma_{w} )	 \mathsf{A}_{n-\ell} \sigma_{w}\,.
		\]
		Clearly, $\fW_{\ell}$ is surjective: the preimage of the basis element $\mathsf{A}_{k} \sigma $ can be taken to be $(\sgn \sigma) w_{\ell,*}\cdot \sigma_{w}$.
		Both $W_{\ell}$ and $ \mathfrak{C}_{k}$ have the same dimension $n!/(n-\ell)!$. It follows that $\fW_{\ell}$ is a bijection.
		\item It suffices to show that $e_{w\cdot \sigma}=\mathrm{sgn}(\sigma)e_{w}\cdot \sigma$, which can be checked directly.
		\item 
	Again set $k=n-\ell$.
					For $1\leq k\leq n-2$, one has 
			\[
			g_{k+j-1}=g_{k-1}s_{k} s_{k+1}s_{k+2}\cdots s_{k+j-1}\,.
			\]
			Since $g_{k-1}s_{k}=g_{k}\in \mathfrak{S}_{k+1}$ has sign $(-1)^{k}$, one has 			
			\begin{eqnarray}\label{eqnAgArelation}
			\mathsf{A}_{k+1} g_{k+j-1}	\mathsf{A}_{k}
			&=&
				\mathsf{A}_{k+1} g_{k-1}s_{k}	\mathsf{A}_{k} s_{k+1}s_{k+2}\cdots s_{k+j-1}\nonumber\\
			&=&	(-1)^{k}\mathsf{A}_{k+1} \mathsf{A}_{k} s_{k+1}s_{k+2}\cdots s_{k+j-1}\nonumber\\
				&=&	(-1)^{k}\mathsf{A}_{k+1}  s_{k+1}s_{k+2}\cdots s_{k+j-1}\,.
			\end{eqnarray}
			The same relation also holds for $k=0$ trivially.
			
				Pick the special word $w_{\ell,*}=(k+1)\cdots n\in W_{\ell}$, with $ \sigma_{w_{\ell,*}}=1$ and thus $e_{w_{\ell,*}}=\mathsf{A}_{k}$.
				Then by the definition in \eqref{eqnmathfrakWelldfn}, 
				\[
			\fW_{\ell-1}^{-1}\mathfrak{d}_{k} \fW_{\ell} w_{\ell,*}=\fW_{\ell-1}^{-1}\mathfrak{d}_{k}e_{w_{\ell,*}}
				=\mathfrak{W}_{\ell-1}^{-1}	\mathsf{A}_{k+1} \sum_{i=k}^{n-1}g_{i}	\mathsf{A}_{k}
					=\mathfrak{W}_{\ell-1}^{-1}	 \sum_{i=k}^{n-1} \mathsf{A}_{k+1} g_{i}	\mathsf{A}_{k}\,.
 				\]
				Re-indexing via $i=k+j-1$, this gives 
		\[
			\fW_{\ell-1}^{-1}\mathfrak{d}_{k} \fW_{\ell} w_{\ell,*}=\mathfrak{W}_{\ell-1}^{-1}	 \sum_{j=1}^{n-k} \mathsf{A}_{k+1} g_{k+j-1}	\mathsf{A}_{k}\,.
		\]
		Applying \eqref{eqnAgArelation}, this simplifies into 
		\[
	\fW_{\ell-1}^{-1}\mathfrak{d}_{k} \fW_{\ell} w_{\ell,*}=\mathfrak{W}_{\ell-1}^{-1}	 \sum_{j=1}^{\ell}	(-1)^{k}\mathsf{A}_{k+1}  s_{k+1}s_{k+2}\cdots s_{k+j-1}\,.
		\]
		By Definition \ref{dfnPhiidentificationmap} and (ii),	this leads to 
			\begin{eqnarray*}
	\fW_{\ell-1}^{-1}\mathfrak{d}_{k} \fW_{\ell} w_{\ell,*}&=&	 \sum_{j=1}^{\ell}	(-1)^{k} 
		\cdot 
		\mathrm{sgn}(		s_{k+1}s_{k+2}\cdots s_{k+j-1})\cdot 
		\left(s_{k+1}s_{k+2}\cdots s_{k+j-1}\right)^{-1}(w_{\ell-1,*})\\
		&=&	 	(-1)^{k} \sum_{j=1}^{\ell}
				(-1)^{j-1}\cdot 
		(k+1)\cdots \check{(k+j)}\cdots n\\
        &=&(-1)^{k} \delta_{\ell}w_{\ell,*}\,.
		\end{eqnarray*}
Using (ii) and $\fS_n$-equivariance of $\delta_\ell$, this relation holds for any word.
This proves the identity for $2\leq \ell\leq n$.

The relation for the $\ell=1$ case follows from  \eqref{eqnmathfrakdkdfn}, \eqref{eqnmathfrakWelldfn} and (ii) similarly. 
	\end{enumerate}
				\end{proof}

						The results in Theorem \ref{thmhomologyofcomplexofinjectivewords} translate directly to the complex $	(\mathfrak{C}_{\bullet},\mathfrak{d})$ via the map $\mathfrak{W}=\{\mathfrak{W}_{\ell}\}_{\ell}$ in Definition \ref{dfnPhiidentificationmap}.

\subsection{Passing to modules over group algebra}

							Recall the notation
							\begin{equation}
							\mathfrak{s}_{k}=\sum_{i=1}^{k}g_{i-1}\,,\quad 
							\nabla_{k}=\sum_{i=1}^{k}g_{i-1}\partial_{s_{i}}\,,
							\quad 
							h_{k}=\prod_{i=k+1}^{n-1}t_{i}\,,
						\end{equation}
							with the convention that $\mathfrak{s}_{0}=\nabla_{0}=0, \nabla_{n}=\nabla_{n-1}, h_{n-1}=h_{n}=1$.
							The differentials $\mathfrak{d}_{k}$ on the complex $(\mathsf{A}_{\bullet}\mathbb{C}[\mathfrak{S}_{n}],\mathfrak{d})$ introduced earlier then read
							\begin{equation}\label{eqngroupalgebradintermsoftailshuffle}
								\mathfrak{d}_{k}=\mathsf{A}_{k+1}(\mathfrak{s}_{n}-\mathfrak{s}_{k})\,,\quad 0\leq k\leq n-2\,,\qquad 
								\mathfrak{d}_{n-1}=\mathsf{A}_{n}\,.
							\end{equation}
							Note that $\fd_0=\fs_n.$

									Suppose $M$ is a left $\mathbb{C}[\mathfrak{S}_{n}]$-module.
						Clearly one has a canonical isomorphism 
						\begin{equation}\label{eqncanonicaisomorphismAkM}
							\mathsf{A}_{k}\mathbb{C}[\mathfrak{S}_{n}]\otimes_{\mathbb{C}[\mathfrak{S}_{n}]}M
							\cong 	\mathsf{A}_{k}M\,,\quad 
							(\mathsf{A}_{k}b)\otimes v\mapsto 	\mathsf{A}_{k}bv\,,\quad A_k\otimes w \mapsfrom w\, .
						\end{equation}

			         \begin{rem}
						If we equip $\mathsf{A}_{k}\mathbb{C}[\mathfrak{S}_{n}] \cong \mathrm{Ind}_{\mathfrak{S}_{k}}^{\mathfrak{S}_{n}}(\mathrm{sgn}_{k})$ with a left $\mathbb{C}[\mathfrak{S}_{n}]$-module structure via inversion, then from \eqref{eqncanonicaisomorphismAkM} and Frobenius reciprocity one has 
						$							\mathsf{A}_{k}M=\mathrm{Hom}_{\mathbb{C}[\mathfrak{S}_{n}]}(\mathrm{Ind}_{\mathfrak{S}_{k}}^{\mathfrak{S}_{n}}\mathrm{sgn}_{k}, M)$.
					\end{rem}

		\begin{dfn}
	\label{dfnCkmodeltensorrepresentation}
			Suppose $M$ is a left $\mathbb{C}[\mathfrak{S}_{n}]$-module.
			Define 
			$
			\mathfrak{d}_{k}: 	\mathsf{A}_{k}M\rightarrow 	\mathsf{A}_{k+1}M$ as in \eqref{eqngroupalgebradintermsoftailshuffle}. 
		\end{dfn}

	\begin{lem}\label{lemresolutionofkerd0}
	For any left $\mathbb{C}[\mathfrak{S}_{n}]$-module $M$, the following sequence is exact
	\begin{equation}\label{eqnAkMcomplex}
	0\rightarrow \ker \mathfrak{d}_{0}
	\rightarrow \mathsf{A}_{0}M\xrightarrow{\mathfrak{d}_{0}} \mathsf{A}_{1}M\xrightarrow{\mathfrak{d}_{1}}\cdots 
	 \mathsf{A}_{n-1}M\xrightarrow{\mathfrak{d}_{n-1}} \mathsf{A}_{n}M\rightarrow 0\,.
	\end{equation}
	\end{lem}					
\begin{proof}
	Note that every short exact sequence of $\mathbb{C}[\mathfrak{S}_{n}]$-modules splits: simply averaging a linear section $s$ gives 
	\[
\tilde{s}(v)={1\over n!}\sum_{\sigma\in \mathfrak{S}_{n}} s(v\sigma^{-1})\cdot \sigma\,.
	\]
	Equivalently, $\mathbb{C}[\mathfrak{S}_{n}]$ is semisimple by Maschke’s theorem.
	Therefore, tensor product preserves exactness.
	Now applying Theorem  \ref{thmhomologyofcomplexofinjectivewords} and tensoring $(\mathfrak{C}_{\bullet},\mathfrak{d})$ by the left $\mathbb{C}[\mathfrak{S}_{n}]$-module $M$ gives the desired claim.	
	\end{proof}

Hereafter we take $M$ to be $R=\mathbb{C}[x_{1},\cdots ,x_{n}]$.
Recall that $\dim_{\mathbb{C}}\mathsf{A}_{k}\mathbb{C}[\mathfrak{S}_{n}]=[\mathfrak{S}_{n}:\mathfrak{S}_{k}]\cdot
\dim_{\mathbb{C}}(\mathrm{sgn}_{k})
=n!/k!$.
By the classical fact $R\cong R^{\mathfrak S_n}\otimes_{\mathbb{C}}\mathbb{C}[\mathfrak{S}_{n}]$
and \eqref{eqncanonicaisomorphismAkM}, we see that 
\begin{equation}\label{eqnrankAkR}
\mathrm{rank}_{R^{\mathfrak S_n}}(\mathsf{A}_{k}R)=n!/k!\,.
\end{equation}

\subsection{Interpolation for resolution}

Our goal in this part is to construct a resolution of $\ker \mathrm{Fay}$.
The rest of this section is devoted to proving Theorem 	\ref{thmresolutionofkerFay}.
		The idea is to construct an interpolation $(\mathsf{A}_{\bullet}R, D^{(p)}),0\leq p\leq n-1$  from the complex $(\mathsf{A}_{\bullet}R,\mathfrak{d})$ to a desired one $(\mathsf{A}_{\bullet}R,d)$ in Theorem \ref{thmresolutionofkerFay}. The construction is motivated by the identities in Lemma \ref{leminterpolationidentity}.
	
\begin{dfn}
	\label{dfninterpolationcomplex}
		
	For $0\leq p\leq n-1$, define $D_{k}^{(p)}: \mathsf{A}_{k}R\rightarrow \mathsf{A}_{k+1}R$ by 
	\begin{equation}
D_{k}^{(p)}=
	\begin{cases}
		\mathsf{A}_{k+1}(	h_{p}\mathfrak{s}_{n}h_{p}^{-1}-\mathfrak{s}_{k})\,,\quad  k\in [0,p-1]\,,\\
	\mathsf{A}_{k+1}(\nabla_{n}-\nabla_{k})\,,\quad  k\in [p,n-2]\,,\\
	\mathsf{A}_{n}\,,\quad  k=n-1\,.
	\end{cases}
	\end{equation}
	In particular, when $p=0$, one has 
	$(	\mathsf{A}_{\bullet}R, D^{(0)})=(	\mathsf{A}_{\bullet}R, d)$ by \eqref{eqnringcomplexdintermsoftailDemazuer}; when $p=n-1$, 
	one has $(	\mathsf{A}_{\bullet}R, D^{(n-1)})=(	\mathsf{A}_{\bullet}R, \mathfrak{d})$ by \eqref{eqngroupalgebradintermsoftailshuffle}.
\end{dfn}
\begin{lem}\label{leminterpolationisacomplex}
	For each $0\leq p\leq n-1$,
	the data $(\mathsf{A}_{\bullet}R,D^{(p)})$ forms a complex.
\end{lem}
\begin{proof}
Denote $h_{k}^{(p)}:=h_{\max\{k,p\}}$.
We claim that for any $0\leq k\leq n-1$, one has 
\begin{equation}\label{eqnDpisomorphictogroupalgebramodel}
D_{k}^{(p)}h_{k}^{(p)}	
=h_{k+1}^{(p)}\mathfrak{d}_{k}\,.
\end{equation}
Indeed, when $k=n-1$, since $h_{n-1}^{(p)}=h_{n}^{(p)}=1$ and $D_{n-1}^{(p)}=\mathfrak{d}_{n-1}=\mathsf{A}_{n}$, one has 
\[D_{n-1}^{(p)}h_{n-1}^{(p)}=\mathsf{A}_{n}=h_{n-1}^{(p)}\mathfrak{d}_{n-1}\,.
\]
When $p\leq k\leq n-2$, using Lemma \ref{leminterpolationidentity}, one has 
\[
D_{k}^{(p)}h_{k}^{(p)}=	\mathsf{A}_{k+1}(\nabla_{n}-\nabla_{k})h_{k}
=h_{k+1}	\mathsf{A}_{k+1}(	 \mathfrak{s}_{n} -\mathfrak{s}_{k}) 
=h_{k+1}^{(p)}\mathfrak{d}_{k}\,.
\]
When $k\leq p-1$, one has that $h_{p}$ commutes with $\mathfrak{s}_{k}, \mathsf{A}_{k+1}$ and thus 
\begin{equation*}
D_{k}^{(p)}h_{k}^{(p)}=		\mathsf{A}_{k+1}(	h_{p}\mathfrak{s}_{n}h_{p}^{-1}-\mathfrak{s}_{k}) h_{p}
=	\mathsf{A}_{k+1}(	h_{p}\mathfrak{s}_{n}-\mathfrak{s}_{k}h_{p})
=h_{k+1}^{(p)}\mathfrak{d}_{k}\,.
\end{equation*}

	To prove $D_{k+1}^{(p)}D_{k}^{(p)}=0$ it suffices to prove the statement after the base change via $\otimes_{R^{\mathfrak S_n}}L$ since $R,L$ are torsion free. The relation \eqref{eqnDpisomorphictogroupalgebramodel}
implies that  after the base change, the data is isomorphic to  $(\mathsf{A}_{\bullet}R,\mathfrak{d})$ via the morphism $\{h_{k}^{(p)}\}_{k}$.
The desired claim then follows from Lemma \ref{lemresolutionofkerd0} immediately.
\end{proof}
\begin{rem}
The localization functor $\otimes_{R^{\mathfrak S_n}}L$ above can be used to verify $(D^{(p)})^{2}=0$, but not the exactness since localization can kill torsion cohomology.
\end{rem}

\begin{dfn}
	\label{dfnquotientcomplex}
	For $1\leq p\leq n-1$, define a collection of maps
$
	\mu^{(p)}=\{\mu^{(p)}_{k}: 	\mathsf{A}_{k}R\rightarrow 	\mathsf{A}_{k}R\}_{k\geq 0}
	$
	via 
	\[
	\mu^{(p)}_{k}=\begin{cases}
	t_{p}\,,\quad k\leq p-1\,,\\
	1\,,\quad k\geq p\,.
\end{cases}
\]
Define also the quotient of $	\mathsf{A}_{k}R$

	\[
	Q^{(p-1)}_{k}=\begin{cases}
		\mathsf{A}_{k}R/t_{p}	\mathsf{A}_{k}R\,,\quad k\leq p-1\,,\\
	0\,,\quad k\geq p\,.
	\end{cases}
	\]
	
\end{dfn}
\begin{lem}\label{lemquotientcomplex}	Let the notation be as above.
	\begin{enumerate}[(i).]
		\item 
	For each $1\leq p\leq n-1$,
	the following is a short exact sequence
\begin{equation}\label{eqnSESofcomplexes}
	0\rightarrow (\mathsf{A}_{\bullet}R,D^{(p)})\xrightarrow{\mu^{(p)}} (\mathsf{A}_{\bullet}R,D^{(p-1)})
	\rightarrow (Q^{(p-1)}_{\bullet} , \underline{D}^{(p-1)})\rightarrow 0\,,
	\end{equation}
	where $\underline{D}^{(p-1)}$ denotes the differential induced by $D^{(p-1)}$ on the quotient $Q^{(p-1)}_{\bullet}$ of $\mathsf{A}_{\bullet}R$.
	\item 
For each $1\leq p\leq n-1$, the complex $(Q^{(p-1)}_{\bullet} , \underline{D}^{(p-1)})$ is isomorphic to the complex 
	$(\mathsf{A}_{\bullet}\underline{R}_{p} , \mathfrak{d})$, where $\underline{R}_{p}:=R/(t_{p})$ is regarded as an $\fS_{p-1}$-representation and $(\mathsf{A}_{\bullet}\underline{R}_{p} , \mathfrak{d})$ is the $p$-term complex introduced in Definition	\ref{dfnCkmodeltensorrepresentation}. In particular, one has $H^{k}(Q^{(p-1)}_{\bullet} , \underline{D}^{(p-1)})=0$ except for
	$H^{0}(Q^{(p-1)}_{\bullet} , \underline{D}^{(p-1)})=\ker \mathfrak{s}_{p-1}$.
		\end{enumerate}
\end{lem}
\begin{proof}
		\begin{enumerate}[(i).]
		\item 
        We need to show that 
\[
\mu^{(p)}_{k+1}D^{(p)}_{k}=D^{(p-1)}_{k}\mu^{(p)}_{k}\,,\quad 0\leq k\leq n-1\,.
\]
For $k\geq p$, it reads $D^{(p)}_{k}=D^{(p-1)}_{k}$ and holds true by Definition 	\ref{dfninterpolationcomplex}.
For $k\leq p-2$, it reads
\[
t_{p}	\mathsf{A}_{k+1}(	h_{p}\mathfrak{s}_{n}h_{p}^{-1}-\mathfrak{s}_{k})
=	\mathsf{A}_{k+1}(	h_{p-1}\mathfrak{s}_{n}h_{p-1}^{-1}-\mathfrak{s}_{k})t_{p}\,.
\]
This follows from the relations $h_{p-1}=h_{p}t_{p}$ and that $t_{p}$ commutes with $\mathfrak{s}_{k},\mathsf{A}_{k+1}$.
For $k=p-1$, it reads 
\[
\mathsf{A}_{k+1}(	h_{p}\mathfrak{s}_{n}h_{p}^{-1}-\mathfrak{s}_{k})
=	\mathsf{A}_{k+1}(\nabla_{n}-\nabla_{k})t_{p}\,.
\]
This follows from \eqref{eqntelesopeidentity} and that $h_p$ commutes with $\fs_k$.

Since $R$ is an integral domain we see that $\mu^{(p)}$ is injective. Exactness at the other terms is automatic.
\item
When $p=1$ the statements are trivially true, thus we only need to consider the case $p\geq 2$.
	Note that $\mathfrak{S}_{k}$ fixes $t_{p}$ when $k\leq p-1$. 
Thus by Definition \ref{dfnquotientcomplex}, the nonzero entries are 
\[
Q^{(p-1)}_{k}
=	\mathsf{A}_{k}R/	t_{p}\mathsf{A}_{k}R
=
\mathsf{A}_{k}R/	\mathsf{A}_{k}t_{p} R\cong \mathsf{A}_{k}\underline{R}_{p} \,,\quad 
k\leq p-1\,.
\]
The nonzero 
differentials are
\[
\underline{D}^{(p-1)}_{k}=	\mathsf{A}_{k+1}(	h_{p-1}\mathfrak{s}_{n}h_{p-1}^{-1}-\mathfrak{s}_{k})\,,\quad k\leq p-2\,.
\]
The relation \eqref{eqntelesopeidentity} implies that 
\[
h_{p-1}\mathfrak{s}_{n}h_{p-1}^{-1}=\mathfrak{s}_{p-1}+t_{p}(\nabla_{n}-\nabla_{p-1})\,.
\]
Thus 
$\underline{D}^{(p-1)}_{k}=	\mathsf{A}_{k+1}(	\mathfrak{s}_{p-1}-\mathfrak{s}_{k})$ for $k\leq p-2$.
In particular, the terminal differential, with $k=p-2$, is 
\[
\underline{D}^{(p-1)}_{p-2}=
\mathsf{A}_{p-1}g_{p-2}=\mathrm{sgn}(g_{p-2})\mathsf{A}_{p-1}=(-1)^{p-2}\mathsf{A}_{p-1}\,.
\]
We now construct the morphism $f:(Q^{(p-1)}_{\bullet} , \underline{D}^{(p-1)})\rightarrow (\mathsf{A}_{\bullet}\underline{R}_{p} , \mathfrak{d})$, such that $f_{k}=\mathrm{id}$ when $0\leq k\leq p-2$ and $f_{p-1}=(-1)^{p-2}$.
This then provides the desired isomorphism.
The claim on cohomology follows from Lemma \ref{lemresolutionofkerd0}.
	\end{enumerate}
\end{proof}

\subsection{Proof of Theorem \ref{thmresolutionofkerFay}}
We now give the proof of Theorem \ref{thmresolutionofkerFay}.
\begin{proof}
	\begin{enumerate}[(i).]
		\item This is Lemma \ref{lemresolutionofkerd0}, applied to $M=R$.
		\item
	By Definition	\ref{dfninterpolationcomplex} and Lemma \ref{lemresolutionofkerd0}, we have 
	\[
	H^{k}(\mathsf{A}_{\bullet}R,D^{(n-1)})=0\,,\quad k\geq 1\,.
	\]
		Taking the cohomology long exact sequence associated to the short exact sequence in \eqref{eqnSESofcomplexes}, we see by induction that 
		\begin{equation}\label{eqnvanishingofallDphighercohomology}
	H^{k}(\mathsf{A}_{\bullet}R,D^{(p)})=0\,,\quad k\geq 1\,,\quad 0\leq p\leq n-1\,.
	\end{equation}
	Now for $p=0$, one has $D^{(p)}_{0}=\nabla_{n}$ by Definition 	\ref{dfninterpolationcomplex} and thus $D^{(p)}_{0}=t_{1}^{-1}h_{0}\mathfrak{s}_{n}h_{0}^{-1}$ by
	\eqref{eqntelesopeidentity}.
	The result then follows from the fact that $L$ is a field and thus 
	$\ker D^{(p)}_{0}=\ker (\mathfrak{s}_{n}h_{0}^{-1})$.
	\item Note that for $1\leq p\leq n-1$, one has 
	$D^{(p)}_{0}=	h_{p}\mathfrak{s}_{n}h_{p}^{-1}$.
	The result then follows from
	taking the $H^{0}$-cohomology of \eqref{eqnSESofcomplexes} and  \eqref{eqnvanishingofallDphighercohomology}. 
	 	\end{enumerate}
\end{proof}

\subsection{Hilbert series for other lattices}\label{subsection:Hilbertseriesforotherlattices}

As a byproduct of the resolutions for 
$\ker (\mathfrak{s}_nh_{k}^{-1}|_{R})$ given in Theorem \ref{thmresolutionofkerFay} (iii), we can obtain its Hilbert series easily as follows.

\begin{cor}
	\label{corHilbertseriesofDk}
	Let the notation be as above.
	Then for $0\leq k\leq n-1$,  one has 
	\begin{equation}\label{eqnHilbertseriesforDk}
		\mathrm{Hilb}(	\ker (\mathfrak{s}_n|_{h_{k}^{-1}R});q)= 	\mathrm{Hilb}(\ker \mathfrak{s}_n|_{R} ;q)+\sum_{\ell=k}^{n-2}
		\mathrm{Hilb}(\ker \mathfrak{s}_{\ell}|_{\mathbb{C}[x_{1},x_{2},\cdots, x_{\ell}]};q){q^{-(n-\ell-1 )}\over (1-q)^{n-\ell-1}} \,.
	\end{equation}
	
\end{cor}

\begin{proof}
	Since $h_{k}$ is not a zero divisor in the integral domain $R$,
	one has the isomorphism $	\ker (\fs_n|_{h_{k}^{-1}R})	\cong  h_{k}^{-1} \ker (h_{k}\fs_nh_{k}^{-1}|_{R})$  for $0\leq k\leq n-1$, and thus
	\begin{equation}\label{eqnHilbertseriesdeltafromDk}
		\mathrm{Hilb}\left(\ker (\fs_n|_{h_{k}^{-1}R});q\right)=q^{-(n-1-k)}	\mathrm{Hilb}(\ker (h_{k}\fs_nh_{k}^{-1}|_{R});q)\,.
	\end{equation}
	By Theorem 	\ref{thmresolutionofkerFay} (iii), one has 
	\begin{equation}\label{eqnHilbertseriesfromSES}
	\mathrm{Hilb}(\ker (h_{k}\fs_nh_{k}^{-1}|_{R});q)=q\cdot \mathrm{Hilb}(\ker (h_{k+1}\fs_nh_{k+1}^{-1}|_{R});q)+
		\mathrm{Hilb}(\ker \underline{\mathfrak{s}}_{k};q)\,,\quad 0\leq k\leq n-2\,,
	\end{equation}
	where $ \underline{\mathfrak{s}}_{k}:R/(t_{k+1})\rightarrow R/(t_{k+1})$.
	Note that
	\[
	R/(t_{k+1})\cong \mathbb{C}[x_{1},x_{2},\cdots, x_{k}]\otimes_{\mathbb{C}}\mathbb{C}[x_{k+2},\cdots, x_{n}]\,.
	\]
	and $\underline{\mathfrak{s}}_{k}$ acts on the second factor trivially.
	It follows that 
	\begin{equation}\label{eqnHilbertseriesfromtruncateddelta}
		\mathrm{Hilb}(\ker \underline{\mathfrak{s}}_{k};q)=
		\mathrm{Hilb}(\ker \mathfrak{s}_{k}|_{\mathbb{C}[x_{1},x_{2},\cdots, x_{k}]};q)\cdot {1\over (1-q)^{n-k-1}}\,.
	\end{equation}
	Combining \eqref{eqnHilbertseriesfromSES} and \eqref{eqnHilbertseriesfromtruncateddelta}, iteration gives 
	\begin{eqnarray*}
		&&\mathrm{Hilb}(\ker (h_{k}\mathfrak{s}_n h_{k}^{-1}|_{R});q)\\&=&
        q^{n-k-1}\cdot 	\mathrm{Hilb}(\ker h_{n-1}\mathfrak{s}_n h_{n-1}^{-1} |_{R};q)+\sum_{\ell=k}^{n-2}
		\mathrm{Hilb}(\ker \mathfrak{s}_{\ell}|_{\mathbb{C}[x_{1},x_{2},\cdots, x_{\ell}]};q){q^{\ell-k}\over (1-q)^{n-\ell-1}} \,.
	\end{eqnarray*}
	Using \eqref{eqnHilbertseriesdeltafromDk}, one arrives at the desired identity.	
\end{proof}

We next simplify the formula for the Hilbert series in Corollary	\ref{corHilbertseriesofDk},  using properties of $q$-derangement  numbers \cite{Wachs:1989, Munarini:2020}.

\begin{cor}\label{corformulaforHilbertseriesdelta}
	Let the notation be as above. Set $	(q;q)_{n}=\prod_{i=1}^{n}(1-q^{i})$.
	Then for $0\leq k\leq n-1$,	one has 
	 \begin{equation}
   \operatorname{Hilb}\!\left(
       \ker(\mathfrak s_n|_ {h_k^{-1}R});q\right)
   =q^{-n}\left[
       \frac{d_n(q)}{(q;q)_n}
       -\frac{1-q^{k+1}}{(1-q)^{n-k-1}}
        \frac{d_{k+1}(q)}{(q;q)_{k+1}}
   \right].
   \end{equation}
	In particular, one has $	\mathrm{Hilb}\left(	\ker (\mathfrak{s}_n|_{h_{0}^{-1}R});q\right)=q^{-n}	\mathrm{Hilb}(\ker \mathfrak{s}_n|_{R};q)=q^{-n}{d_{n}(q)\over (q;q)_{n}}$.
\end{cor}
\begin{proof}		
	From Lemma \ref{lemHilbertseriesofkersR} or Corollary 	\ref{corHilbertseriesofFay} (i), one has 
	\[	
\mathrm{Hilb}(\ker \mathfrak{s}_{\ell}|_{\mathbb{C}[x_{1},x_{2},\cdots, x_{\ell}]};q)
	={d_{\ell}(q)\over (q;q)_{\ell}}\,.
	\]
	The relation for the $k=n-1$ case then follows from   \eqref{eqnHilbertseriesforDk}
	directly.	
	When $k\leq n-2$, by Corollary \ref{corHilbertseriesofDk}, one has 
	\begin{equation}\label{eqnHilbertseriesforDkintermsofeta}
		\mathrm{Hilb}(	\ker (\mathfrak{s}_n|_{h_{k}^{-1}R});q)= {d_{n}(q)\over (q;q)_{n}}+\sum_{\ell=k}^{n-2}
		{d_{\ell}(q)\over (q;q)_{\ell}}{q^{-(n-\ell-1 )}\over (1-q)^{n-\ell-1}} \,.
	\end{equation}
	Recall from \cite[Theorem 13]{Munarini:2020} that 
	\begin{eqnarray*}
		&&	{d_{m+r+2}(q)\over (q;q)_{m+r+2}}(1-q)^{m+r+1}(1-q^{m+r+2})\\
		&	=&{d_{m+1}(q)\over (q;q)_{m+1}}(1-q)^{m}(1-q^{m+1})+\sum_{\ell=0}^{r}q^{m+\ell+1}(1-q)^{m+\ell}
		{d_{m+\ell}(q)\over (q;q)_{m+\ell}}\,.
	\end{eqnarray*}
	Simplifying \eqref{eqnHilbertseriesforDkintermsofeta} using this identity with $m=k,r=n-2-k$, we obtain the desired formula for $\mathrm{Hilb}(	\ker (\mathfrak{s}_n|_{h_{k}^{-1}R});q)$.
	Observe that $d_{m}(q)=0$ for $m=1$. This reduces the Hilbert series for the $k=0$ case to the desired one, as already given in Corollary 	\ref{corHilbertseriesofFay} (ii).
\end{proof}

\section{Proof of an auxiliary lemma}
\label{secauximiliarylemmaappendix}

We now prove the following auxiliary lemma, which is used in the computation of the Hilbert series in Section \ref{secn=4example}.
The main idea is to choose suitable integral models and reduce the proof of surjectivity in all degrees to a finite
calculation. After that one extends scalars to $\mathbb{Q}$ and then to $\mathbb{C}$.

\begin{lem}\label{lemauxiliarylemman=4}
    The map $\cR: (\ker \tilde{\mathfrak{s}}_{n}h^{-1}|_S)^{\langle \omega_{0},-\mathrm{id}\rangle } \to M  $ is surjective.
\end{lem}
\begin{proof}
We follow the notation of Section~\ref{secn=4example}, with $n=4$.
The six generators in \eqref{eqnnewgeneratorsofkern=4} or \eqref{eqnnewpresentationofkernelFayparity} and the Reynolds operator $\cR$ are defined over $\mathbb{Q}$.
Set
\begin{equation}
T_{\mathbb{Q}}=\mathbb{Q}[q_2,q_4,q_3^2]\subseteq S^{\mathfrak{S}_{4}}\,,\quad 
V_{\mathbb{Q}}=\oplus_{i=1}^{6}T_{\mathbb{Q}} f_{i}\,.
\end{equation}
Set also 
\begin{equation}
 \Lambda_{\mathbb{Q}}=\mathbb{Q}[A,B,C]\subseteq S^{\mathfrak{S}_{3}}\,,\quad  M_{\mathbb{Q}}=\Lambda_{\mathbb{Q}}\oplus
 \Lambda_{\mathbb{Q}}\theta (c^{2}-{A\over 3})\oplus
 \Lambda_{\mathbb{Q}}\theta (c^{4}-{A^{2}-2B\over 3})\,.
\end{equation}
The scalar extensions of $V_{\mathbb{Q}}$ and $M_{\mathbb{Q}}$ to
$\mathbb{C}$ are the source $(\ker \tilde{\mathfrak{s}}_{n}h^{-1}|_S)^{\langle \omega_{0},-\mathrm{id}\rangle } $ and target $M$ of the map $\mathcal{R}$. Note that $M_\Q\subseteq  S^{\fS_3}_{\even}$ because $\theta(f) = 3\cR(abf) $ is $\fS_3$-invariant whenever $f$ is $\omega_0$-invariant.

Recall from
\eqref{eqnbasedringofkerneln=4} that
\[
 T_{\mathbb{Q}}\subseteq
\mathcal{M}_{\mathbb{Q}}:=\Lambda_{\mathbb{Q}}\oplus \Lambda_{\mathbb{Q}}c^2\oplus \Lambda_{\mathbb{Q}}c^4.
\]
The same argument as in the $\mathbb{C}$ case shows that 
$\cR(V_{\mathbb{Q}})\subseteq M_{\mathbb{Q}}$.
For the reverse inclusion, we choose integral models over
$\OO=\mathbb{Z}_{(2)}$ with $\OO/2\OO=\mathbb{F}_2$, and then reduce surjectivity in all degrees to a finite
calculation modulo $4$. The details are as follows. \\

We first choose an integral model of the target $M_{\mathbb{Q}}$ whose reduction embeds
in $\mathbb{F}_2[t_1,t_2,t_3]$. In terms of the elementary symmetric polynomials
$\se_i(t)=\mathsf{e}_i(t_1,t_2,t_3)$, set
\begin{eqnarray*}
& \alpha=\se_1(t)^2-\se_2(t),\qquad
 \beta=\se_1(t)\se_3(t)\,,\\
& h_4=3\se_2(t)^2+\alpha\se_2(t)\,,\quad
 h_6=3\se_2(t)^3-(\alpha^2+7\beta)\se_2(t)\,.
\end{eqnarray*}
It is straightforward to check 
the identities
\begin{eqnarray*}
 &A=2\alpha\,,\qquad B=\alpha^2+4\beta\,,\qquad
 C=(\se_1(t)\se_2(t)-\se_3(t))^2\,,\\
&\theta(c^{2}-{A\over 3})=\frac{2}{3}(h_4-3\beta-\alpha^2)\,,\\
&\theta (c^{4}-{A^{2}-2B\over 3})
 =-\frac{4}{3}h_6+3C-\frac{4}{3}\alpha\beta-\frac{4}{3}\alpha^3-\alpha \theta(c^{2}-{A\over 3})\,.
\end{eqnarray*}
Put $\Lambda_{\OO}=\OO[\alpha,\beta,C], M_{\OO}=\Lambda_{\OO}\oplus\Lambda_{\OO}h_4\oplus\Lambda_{\OO}h_6$.
Then one has 
$\Lambda_{\OO}\otimes_{\OO}\mathbb{Q}=\Lambda_{\mathbb{Q}}$,
$M_{\OO}\otimes_{\OO}\mathbb{Q}=M_{\mathbb{Q}}\,,$ and $M_\OO \subseteq \OO[t_1,t_2,t_3].$

We now show that the inclusion $M_{\OO}\subseteq \OO[t_1,t_2,t_3]$ is saturated, that is, one has
\begin{equation}\label{eq:reynolds-integral-saturation}
 M_{\OO}=M_{\mathbb{Q}}\cap\OO[t_1,t_2,t_3]\,.
\end{equation}
To see this, consider the ring of symmetric
polynomials of even total degree,
\begin{equation}
E_{\OO}:=\OO[t_1,t_2,t_3]^{\mathfrak{S}_3}_{\mathrm{even}}
 =\OO[\se_1(t)^2,\se_2(t),\se_1(t)\se_3(t),\se_3(t)^2]\,.
\end{equation}
Its generators satisfy the single relation $\se_1(t)\se_3(t))^2-\se_1(t)^2\se_3(t)^2=0.$
Substituting
\[
 \se_1(t)^2=\alpha+\se_2(t),\quad
 \se_1(t)\se_3(t)=\beta,\quad
 \se_3(t)^2=C-(\alpha+\se_2(t))\se_2(t)^2+2\beta\se_2(t)\,,
\]
one obtains the presentation
\begin{equation}\label{eq:reynolds-integral-quartic}
 E_{\OO}\cong\Lambda_{\OO}[\se_2(t)]\big/\bigl(
\se_2(t)^4+2\alpha\se_2(t)^3+(\alpha^2-2\beta)\se_2(t)^2-(2\alpha\beta+C)\se_2(t)+\beta^2-\alpha C\bigr)\,.
\end{equation}
These substitutions are reversible. Since the quartic relation above is monic in $\se_2(t)$,
the elements $1,\se_2(t),\se_2(t)^2,\se_2(t)^3$ form a
$\Lambda_{\OO}$-basis of $E_{\OO}$.
The change to $1,\se_2(t),h_4,h_6$ has determinant $9$, which is a unit in
$\OO$. Hence
\begin{equation}\label{eqnEOdecomposition}
E_{\OO}=M_{\OO}\oplus\Lambda_{\OO}\se_2(t)\,.
\end{equation}
Suppose 
 $f\in \OO[t_1,t_2,t_3]\cap M_{\mathbb{Q}}$, then $f\in E_{\OO}=\OO[t_1,t_2,t_3]^{\mathfrak{S}_3}_{\mathrm{even}}$ 
and its coefficient along
$\se_2(t)$ in the decomposition \eqref{eqnEOdecomposition} vanishes after tensoring with
$\mathbb{Q}$. This shows that $f\in M_{\OO}$, proving the saturation \eqref{eq:reynolds-integral-saturation}.

Consequently, if $f\in M_{\OO}$ is divisible by $2$ in $\OO[t_1,t_2,t_3]$, then $f/2$ belongs both to $M_{\mathbb{Q}}$ and to
$\OO[t_1,t_2,t_3]$, and thus belongs to $M_{\OO}$. It follows that
\begin{equation}
M_{\OO}\cap2\OO[t_1,t_2,t_3]=2M_{\OO}\,,\qquad
 \overline M:=M_{\OO}/2M_{\OO}\hookrightarrow \mathbb{F}_2 [t_1,t_2,t_3]\,.
\end{equation}
Furthermore, 
the module $\overline M$ is free over
$\overline\Lambda:=\Lambda_{\OO}/2\Lambda_{\OO}$ with basis
$1,\overline h_4,\overline h_6$.
Since $\Lambda_{\OO}\cdot1$ is a direct summand of $M_{\OO}$, the 
injection $ \overline M \hookrightarrow \mathbb{F}_2 [t_1,t_2,t_3]$ identifies $\overline\Lambda$ with the polynomial subring
$\mathbb{F}_2[\overline\alpha,\overline\beta,\overline C]$ of $\mathbb{F}_2[t_1,t_2,t_3]$.

We next choose an integral submodule of the source $V_{\mathbb{Q}}$.
Recall from \eqref{eqnqigeneratorsn=4} and \eqref{eqndfnabcn=4} that
\[
q_{2}=2(a^2+b^2)+c^2\,,\quad 
q_{4}=(c^2-4a^2)(c^2-4b^2)\,,\quad 
q_{3}^{2}=c^2(a^2-b^2)^2\,.
\]
Introduce the quantities
\begin{eqnarray}
&P=t_1t_3\,, \quad
 Q=t_2(t_1+t_2+t_3)\,,\nonumber\\
&p_{2}=q_{2}\,,\quad   p_{4}=P^2+PQ+Q^2\,,\quad p_{6}=(P-Q)(2P+Q)(P+2Q)\,.
\end{eqnarray}
It follows that 
\[
 64p_{4}=q_{2}^2+3q_{4},\qquad 256p_{6}=q_{2}^3-9q_{2}q_{4}-108q_{3}^{2}\,.
\]
Solving for $q_2,q_4,q_3^2$ from these identities implies $T_{\mathbb{Q}}=\mathbb{Q}[p_{2},p_{4},p_{6}]$.
We thus put 
\begin{equation}
T_{\OO}=\OO[p_{2},p_{4},p_{6}]\subseteq \OO[t_{1},t_{2},t_{3}]\,.
\end{equation}

Instead of working with the generators in \eqref{eqnnewgeneratorsofkern=4}, we take 
\begin{equation}\label{eqndfnKn=4appendix}
V_{\OO}=\bigoplus_{i=1}^{6}T_{\mathcal{O}}\varepsilon_{i}\subseteq \OO[t_{1},t_{2},t_{3}]\,,
\end{equation}
with 
\begin{eqnarray*}
\varepsilon_{1}&=&1\,,\\ \varepsilon_{2}&=&t_1t_3+t_2^2\,,\\
\varepsilon_{3}&=&t_1t_2+t_2t_3-2t_1t_3\,,\\
\varepsilon_{4}&=&2t_1^3t_3+t_1^2t_2t_3-2t_1t_2^3-2t_1t_2^2t_3
            +t_1t_2t_3^2+2t_1t_3^3-2t_2^3t_3\,,\\
\varepsilon_{5}&=&-t_1^3t_3+t_1t_2^3-t_1t_3^3+t_2^3t_3\,,\\
\varepsilon_{6}&=&t_1t_2t_3(t_1^3-2t_2^3+t_3^3)\,.
\end{eqnarray*}
These generators are related to the generators in  \eqref{eqnnewgeneratorsofkern=4} by 
\begin{eqnarray*}
\varepsilon_{1}
&=& f_{1}\,,\\
4\varepsilon_{2}
&=& q_{2}f_{1}+f_{2}-2f_{3}\,,\\
2\varepsilon_{3}
&=& -2f_{2}+f_{3}\,,\\
8\varepsilon_{4}
&=& (q_{2}^{2}-16p_{4})f_{1}
    +2q_{2}f_{2}-2q_{2}f_{3}-f_{4}-f_{5}\,,\\
24\varepsilon_{5}
&=& (16p_{4}-q_{2}^{2})f_{1}
    -6q_{2}f_{2}+3q_{2}f_{3}+6f_{4}-3f_{5}\,,\\
288\varepsilon_{6}
&=& (5q_{2}^{3}-144q_{2}p_{4}-128p_{6})f_{1}+(144p_{4}-27q_{2}^{2})f_{2}+(48p_{4}-3q_{2}^{2})f_{3}+45q_{2}f_{4}-27q_{2}f_{5}-27f_{6}\,.
\end{eqnarray*}
This shows that $V_{\OO}\subseteq V_{\mathbb{Q}}=\oplus_{i=1}^{6}T_{\mathbb{Q}} f_{i}$ and $V_\OO \otimes_{\OO} \Q = V_\Q. $ Thus
\begin{equation}\label{eqnRKcontainment}
\mathcal{R}(V_{\OO})\subseteq \mathcal{R}(V_{\mathbb{Q}})\subseteq M_{\mathbb{Q}}\,.
\end{equation}

All elements of $V_{\OO}$ are fixed by $\omega_{0}=(13): (t_{1},t_{2},t_{3})\rightarrow (t_{3},t_{2},t_{1}) $, so their
Reynolds averages are computed by
\[
\cR(f)=\frac{f(t_1,t_2,t_3)+f(t_2,t_3,t_1)+f(t_3,t_1,t_2)}{3}\,.
\]
Since $3$ is invertible in $\OO$, these averages lie in $\OO[t_1,t_2,t_3]$. Combining
\eqref{eqnRKcontainment} with the saturation relation \eqref{eq:reynolds-integral-saturation}
therefore gives 
\begin{equation}\label{eqnRKcontainmentintegral}
\cR(V_{\OO})\subseteq M_{\OO}\,.
\end{equation}
Our aim is to establish a stronger integral statement
\begin{equation}\label{eqn2MRKrelation}
2M_{\OO}\subseteq\cR(V_{\OO})\,.
\end{equation}

To propagate the calculation to all degrees, we use polynomials modulo
$2$ that admit lifts in both coefficient rings $T_{\OO}=\OO[p_{2},p_{4},p_{6}]\subseteq S^{\mathfrak{S}_{4}}, \Lambda_{\OO}=\OO[\alpha,\beta,C]\subseteq S^{\mathfrak{S}_{3}}$. In $\mathbb{F}_2[t_1,t_2,t_3]$,
we have
 \begin{eqnarray}\label{eq:reynolds-common-reductions}
\delta_4&=&\alpha^2+\beta=q_{2}^2+p_{4}\,,\nonumber \\
\delta_6&=&C+\alpha\beta=q_{2}p_{4}+p_{6}\,, \nonumber \\ 
 \delta_{14}&=&\beta^2C
 =q_{2}^7+(q_{2}^2+p_{4})^2q_{2}^3+(q_{2}p_{4}+p_{6})^2q_{2}\,.
\end{eqnarray}
Denote the above lifts in $T_{\OO}$
and $\Lambda_{\OO}$ by $d_j^T, d_j^\Lambda$, respectively, for
$j=4,6,14$. By the construction that they agree in $\mathbb{F}_2[t_1,t_2,t_3]$, we see that 
their difference is divisible by $2$ and thus
\begin{equation}\label{eqndifferenceofdjsquared}
 (d_j^\Lambda)^2-(d_j^T)^2\in4\OO[t_1,t_2,t_3]\,.
\end{equation}

Define
\begin{equation}\label{eqndfnofLn=4appendix}
 L=\{y\in M_{\OO}:2y\in\cR(V_{\OO})\},\qquad
 \overline L=(L+2M_{\OO})/2M_{\OO}\subseteq\overline M\,.
\end{equation}
We claim that $\overline L$ is stable under multiplication by
$\delta_4^2,\delta_6^2,\delta_{14}^2$.
Indeed, take $y\in L$ and choose $x\in V_{\OO}$ with $\cR(x)=2y$.
For $j\in \{4,6,14\}$, put $\lambda=(d_j^\Lambda)^2$ and
$\tau=(d_j^T)^2$. 
Since $V_{\OO}$ is a $T_{\OO}$-module by \eqref{eqndfnKn=4appendix}, one has
$\tau x\in V_{\OO}$.
Since $\mathcal{R}$ is $S^{\mathfrak{S}_{3}}$-linear and $\lambda\in \Lambda_{\OO}\subseteq S^{\mathfrak{S}_{3}}$, one has 
$\cR(\lambda x)=\lambda\cR(x)$. 
Set
$ y':=\cR(\tau x)/2\in M_{\mathbb{Q}}$, then by \eqref{eqndifferenceofdjsquared} one has 
\[
 y'-\lambda y=\frac{\cR((\tau-\lambda)x)}{2}\in2\OO[t_1,t_2,t_3]\,.
\]
Applying the saturation relation \eqref{eq:reynolds-integral-saturation} to $y'$, one sees that 
$y'\in M_{\OO}$.
By the construction that $2y'=\cR(\tau x)\in \cR(V_{\OO})$, we obtain $y'\in L$.
It follows that $\delta_j^2\overline y=\overline{y'}\in \overline{L}$, as desired.

The stability result reduces the problem to a finite calculation as follows.
Put
\begin{equation}
 \mathfrak a=(\delta_4^2,\delta_6^2,\delta_{14}^2)\overline\Lambda\,,
 \qquad \mathcal Q=\overline M/\mathfrak a\overline M\,.
\end{equation}
One has $\mathfrak a=(\beta^2+\alpha^4,\ C^2+\alpha^6,\ \alpha^{14})$ by \eqref{eq:reynolds-common-reductions}. Since $\Lambda_{\OO}=\OO[\alpha,\beta,C]$,
one has 
\[
 \overline\Lambda/\mathfrak a\cong
 \mathbb{F}_2[\alpha,\beta,C]/(\beta^2+\alpha^4,\ C^2+\alpha^6,\ \alpha^{14})\,.
\]
One has $\mathcal Q = (\overline{\Lambda}/\mathfrak a) \oplus (\overline{\Lambda}/\mathfrak a)h_4 \oplus (\overline{\Lambda}/\mathfrak a)h_6  $, thus an $\mathbb F_2 $-basis of $\mathcal Q$ consists of
\[
 \alpha^i\beta^jC^k h\,, \qquad
 0\leq i<14\,,\quad 0\leq j,k<2,\quad h\in\{1,h_4,h_6\}\,.
\]
Hereafter the bars on reduced polynomials are suppressed.
In particular, $\dim_{\mathbb{F}_2}\mathcal Q=168$, and its highest nonzero degree is
$26+4+6+6=42$.

We now verify that the image of $\overline L$ spans $\mathcal Q$.
The following describes the finite calculation explicitly. For each even
$d\leq42$, expand the vectors
\[
 \cR(p_{2}^ip_{4}^jp_{6}^k \varepsilon),\qquad
 \varepsilon\in\{\varepsilon_{i}\,,1\leq i\leq 6\},\qquad
 2i+4j+6k+\deg \varepsilon=d\,, 
\]
in the basis
\[
 \mathcal B_d=\{\alpha^i\beta^jC^k h:~
 i,j,k\geq0\,,\quad  h\in\{1,h_4,h_6\}\,,\quad  2i+4j+6k+\deg h=d\}
\]
of $(M_{\OO})_d$, and reduce the coordinates modulo $4$.
Note that $\cR(p_{2}^ip_{4}^jp_{6}^k \varepsilon_\ell)\in M_\OO $ by \eqref{eqnRKcontainmentintegral}. 

In both lists, order the factors $\varepsilon$ or $h$ as displayed. For each factor, order the nonnegative exponents first by increasing $k$ and then
by increasing $j$. The degree determines $i$. 
Eliminate each coordinate row against the previous pivot rows in the
order they were constructed, working modulo $4$.
If an odd entry remains, use the first such entry as pivot, scale it
to $1$, and obtain the row. Its reduction modulo $2$ lies in
$\overline L$ since $\cR(V_{\OO})\subseteq L$ by \eqref{eqndfnofLn=4appendix}. If all entries are even, divide the row by $2$
and reduce modulo $2$ instead. This also produces an element $\overline{l}$ of
$\overline L$ since the row operations lift to $\OO$-linear
combinations in $\cR(V_{\OO})$ and an even coordinate vector $2l$ has its half $l$ in $M_{\OO}$.
Knowing the original coordinates modulo $4$ determines $\overline{l}$ modulo $2$.

Project these rows to $\mathcal Q$ by replacing
$\alpha^i\beta^jC^k h$ with
$\alpha^{i'}\beta^{j\bmod2}C^{k\bmod2}h$, where
$i'=i+4\lfloor j/2\rfloor+6\lfloor k/2\rfloor$, and discarding the term
if $i'\geq14$. Expansion of the polynomials $\cR(p_{2}^ip_{4}^jp_{6}^k f)$ followed by these
row operations gives the ranks over $\mathbb{F}_{2}$ in the table below.
\begin{center}
 \begin{tabular}{rrr@{\qquad\qquad}rrr}
 \toprule
 $d$&$\dim_k\mathcal Q_d$&rank&$d$&$\dim_k\mathcal Q_d$&rank\\
 \midrule
 0&1&1&22&12&12\\
 2&1&1&24&12&12\\
 4&3&3&26&12&12\\
 6&5&5&28&11&11\\
 8&6&6&30&11&11\\
 10&9&9&32&9&9\\
 12&10&10&34&7&7\\
 14&11&11&36&6&6\\
 16&12&12&38&3&3\\
 18&12&12&40&2&2\\
 20&12&12&42&1&1\\
 \bottomrule
 \end{tabular}
\end{center}
Every row used in this calculation comes from $\overline L$, and in
each degree its projected rank equals $\dim_{\mathbb{F}_{2}}\mathcal Q_d$.
The ranks sum to $168$, so $\overline L\to\mathcal Q$ is surjective.

It remains to pass from this finite calculation to all degrees.
Surjectivity of $\overline L\to\mathcal Q$ means that
\[
 \overline M=\overline L+
 \delta_4^2\overline M+\delta_6^2\overline M+\delta_{14}^2\overline M\,.
\]
The three generators $ \delta_j^2,j=4,6,14$ have positive degrees $8,12,28$, respectively, and
preserve $\overline L$ as shown below \eqref{eqndfnofLn=4appendix}. In degree $d$, the last three summands involve
only multiples of elements of degrees strictly less than $d$. Induction
on $d$ therefore gives $\overline L=\overline M$. For each \(d\), the equality \(\overline L=\overline M\) gives \((M_{\mathcal O})_d=L_d+2(M_{\mathcal O})_d\). Since \((M_{\mathcal O})_d/L_d\) is a finitely generated \(\mathcal O\)-module, Nakayama’s lemma implies \(L_d=(M_{\mathcal O})_d\), and hence \(L=M_{\mathcal O}\).
By the definition of $L$ in \eqref{eqndfnofLn=4appendix}, this proves the desired relation 
$2M_{\OO}\subseteq\cR(V_{\OO})$ in \eqref{eqn2MRKrelation}. 

Since $V_{\OO}\subseteq V_{\mathbb{Q}}$,
tensoring with $\mathbb{Q}$ yields
$M_{\mathbb{Q}}\subseteq\cR(V_{\mathbb{Q}})$.
Extending scalars to $\mathbb{C}$ finally proves the desired surjectivity.
\end{proof}

\end{appendices}

\bibliographystyle{amsalpha}

\providecommand{\bysame}{\leavevmode\hbox to3em{\hrulefill}\thinspace}
\providecommand{\MR}{\relax\ifhmode\unskip\space\fi MR }
\providecommand{\MRhref}[2]{%
  \href{http://www.ams.org/mathscinet-getitem?mr=#1}{#2}
}
\providecommand{\href}[2]{#2}

\bigskip{}

\noindent{\small School of Mathematics and Physics, University of Science and Technology Beijing, Beijing 100083, P. R. China}

\noindent{\small Email: \tt caojin@ustb.edu.cn}
\medskip{}

\noindent{\small Qiuzhen College, Tsinghua University, Beijing 100084, P. R. China}

\noindent{\small Email: \tt liyizhou21@mails.tsinghua.edu.cn}
\medskip{}
\noindent{\small Yau Mathematical Sciences Center, Tsinghua University, Beijing 100084, P. R. China}

\noindent{\small Email: \tt jzhou2018@mail.tsinghua.edu.cn}

\end{document}